\documentclass[11pt,letterpaper]{article}
\usepackage[T1]{fontenc}
\usepackage{lmodern}
\usepackage[margin=1.03in,includefoot,footskip=20pt]{geometry}
\usepackage{amsmath,amssymb,amsthm,mathtools}
\usepackage[expansion=false,protrusion=false]{microtype}
\usepackage{xcolor,graphicx,caption,titlesec,booktabs}
\definecolor{navy}{HTML}{102E41}
\definecolor{pine}{HTML}{006C65}
\definecolor{slate}{HTML}{415767}
\definecolor{copper}{HTML}{9A4819}
\definecolor{mist}{HTML}{E7F2F0}
\definecolor{hair}{HTML}{B4CCC9}
\usepackage[unicode,hidelinks,
pdfauthor={Dmitry Zhigalov},pdftitle={Spectral alignment and a variational characterization of the catenoid-helicoid family},
pdfsubject={Minimal surfaces, cofactor operators and rotational symmetry}]{hyperref}
\ifdefined\pdfglyphtounicode
\pdfglyphtounicode{bracketleftbig}{005B}
\pdfglyphtounicode{bracketrightbig}{005D}
\pdfglyphtounicode{integraldisplay}{222B}
\pdfglyphtounicode{integraltext}{222B}
\pdfglyphtounicode{summationdisplay}{2211}
\pdfglyphtounicode{summationtext}{2211}
\pdfglyphtounicode{vextendsingle}{007C}
\pdfglyphtounicode{hatwide}{0302}
\pdfglyphtounicode{radicalbig}{221A}
\pdfglyphtounicode{parenleftbig}{0028}
\pdfglyphtounicode{parenrightbig}{0029}
\pdfglyphtounicode{parenleftBig}{0028}
\pdfglyphtounicode{parenrightBig}{0029}
\pdfglyphtounicode{parenleftbigg}{0028}
\pdfglyphtounicode{parenrightbigg}{0029}
\pdfglyphtounicode{parenleftBigg}{0028}
\pdfglyphtounicode{parenrightBigg}{0029}
\fi
\titleformat{\section}{\normalfont\large\bfseries}{\thesection.}{.55em}{}
\titleformat{\subsection}{\normalfont\normalsize\bfseries}{\thesubsection.}{.5em}{}
\titlespacing*{\section}{0pt}{11pt plus 2pt}{7pt}
\titlespacing*{\subsection}{0pt}{10pt plus 2pt}{5pt}
\newenvironment{illustration}[1][10pt]{%
  \def\figureskip{#1}%
  \par\addvspace{\figureskip}\noindent\begin{minipage}{\linewidth}\centering
}{\end{minipage}\par\addvspace{\dimexpr\figureskip-1pt\relax}}
\newtheoremstyle{result}{7pt}{6pt}{\itshape}{}{\bfseries}{.}{.45em}{}
\newtheoremstyle{explain}{7pt}{6pt}{}{}{\bfseries}{.}{.45em}{}
\theoremstyle{result}
\newtheorem{mainthm}{Theorem}

\newtheorem{thm}{Theorem}[section]
\newtheorem{prop}[thm]{Proposition}
\newtheorem{lem}[thm]{Lemma}
\newtheorem{cor}[thm]{Corollary}
\theoremstyle{explain}
\newtheorem{defn}[thm]{Definition}
\newtheorem{ex}[thm]{Example}
\newtheorem{rem}[thm]{Remark}
\numberwithin{equation}{section}
\newcommand{\R}{\mathbb R}
\newcommand{\C}{\mathbb C}
\newcommand{\Z}{\mathbb Z}
\newcommand{\E}{\mathcal E}
\newcommand{\M}{\mathcal M}
\newcommand{\A}{\mathcal A}
\newcommand{\U}{\mathcal U}
\newcommand{\J}{\mathcal J}
\newcommand{\T}{\mathcal T}
\newcommand{\ii}{\mathrm i}
\newcommand{\dd}{\mathrm d}
\newcommand{\da}{\,\dd x\,\dd y}
\newcommand{\ag}{\,\dd A_g}
\newcommand{\II}{\mathrm{II}}
\newcommand{\avg}[1]{\left\langle #1\right\rangle}
\newcommand{\nm}[1]{\left\lVert#1\right\rVert}
\newcommand{\ax}{\mathbf e_3}
\newcommand{\arx}[1]{\href{https://arxiv.org/abs/#1}{arXiv:#1}}
\DeclareMathOperator{\sech}{sech}
\DeclareMathOperator{\tr}{tr}
\DeclareMathOperator{\diag}{diag}

\DeclareMathOperator{\dist}{dist}
\newcommand{\cc}{\C^\times}
\newcommand{\nf}[1]{\lVert #1\rVert_{\mathrm F}}
\newcommand{\nextleaf}{\clearpage}
\definecolor{positive}{HTML}{EB5C1A}
\definecolor{negative}{HTML}{5432AF}
\definecolor{lineorange}{HTML}{DA541B}
\definecolor{lineviolet}{HTML}{6541AA}
\definecolor{lineteal}{HTML}{007970}
\definecolor{lineblue}{HTML}{225F9A}
\definecolor{linegold}{HTML}{FFB632}
\definecolor{palegreen}{HTML}{C6E9E0}
\definecolor{paleapricot}{HTML}{F9D7BB}
\definecolor{binorange}{HTML}{E99C56}
\definecolor{darkteal}{HTML}{007F76}
\definecolor{darkred}{HTML}{BC4E21}
\definecolor{midblue}{HTML}{425EAF}
\definecolor{midpurple}{HTML}{80439C}
\definecolor{nullcell}{HTML}{E5EDEB}
\definecolor{midmint}{HTML}{24C9B0}
\newcommand{\legendrow}[1]{\par\vspace{3pt}{\fontsize{10}{12}\selectfont\sffamily\color{slate}\centering #1\par}}
\newcommand{\legline}[2]{\mbox{\textcolor{#1}{\rule[1.65pt]{14pt}{2.4pt}}\hspace{4pt}#2}}
\newcommand{\legdot}[2]{\mbox{\textcolor{#1}{\rule{6.5pt}{6.5pt}}\hspace{3pt}#2}}
\newcommand{\legdash}[2]{\mbox{\textcolor{#1}{\rule[1.65pt]{4.5pt}{2pt}\kern1.5pt\rule[1.65pt]{4.5pt}{2pt}\kern1.5pt\rule[1.65pt]{4.5pt}{2pt}}\hspace{4pt}#2}}
\newcommand{\principalkey}{\legendrow{\legline{positive}{$P$ \enspace Positive principal curvature $k_+>0$}\qquad
\legline{negative}{$Q$ \enspace Negative principal curvature $k_-<0$}}}
\newcommand{\arraykey}{\legendrow{\legdot{darkteal}{Positive real}\quad\legdot{darkred}{Negative real}\quad
\legdot{midblue}{$+\mathrm i$}\quad\legdot{midpurple}{$-\mathrm i$}\quad\legdot{nullcell}{Zero}\quad\legline{linegold}{Upper right block}}}
\newcommand{\densityscale}{\mbox{\textcolor[HTML]{000003}{\rule{2.450pt}{5.6pt}}\kern-1.1pt%
\textcolor[HTML]{010007}{\rule{2.450pt}{5.6pt}}\kern-1.1pt%
\textcolor[HTML]{02020F}{\rule{2.450pt}{5.6pt}}\kern-1.1pt%
\textcolor[HTML]{040415}{\rule{2.450pt}{5.6pt}}\kern-1.1pt%
\textcolor[HTML]{08061D}{\rule{2.450pt}{5.6pt}}\kern-1.1pt%
\textcolor[HTML]{0C0926}{\rule{2.450pt}{5.6pt}}\kern-1.1pt%
\textcolor[HTML]{0F0B2C}{\rule{2.450pt}{5.6pt}}\kern-1.1pt%
\textcolor[HTML]{140D35}{\rule{2.450pt}{5.6pt}}\kern-1.1pt%
\textcolor[HTML]{170F3C}{\rule{2.450pt}{5.6pt}}\kern-1.1pt%
\textcolor[HTML]{1C1046}{\rule{2.450pt}{5.6pt}}\kern-1.1pt%
\textcolor[HTML]{221150}{\rule{2.450pt}{5.6pt}}\kern-1.1pt%
\textcolor[HTML]{261157}{\rule{2.450pt}{5.6pt}}\kern-1.1pt%
\textcolor[HTML]{2D1060}{\rule{2.450pt}{5.6pt}}\kern-1.1pt%
\textcolor[HTML]{321067}{\rule{2.450pt}{5.6pt}}\kern-1.1pt%
\textcolor[HTML]{390F6E}{\rule{2.450pt}{5.6pt}}\kern-1.1pt%
\textcolor[HTML]{400F73}{\rule{2.450pt}{5.6pt}}\kern-1.1pt%
\textcolor[HTML]{450F76}{\rule{2.450pt}{5.6pt}}\kern-1.1pt%
\textcolor[HTML]{4B1079}{\rule{2.450pt}{5.6pt}}\kern-1.1pt%
\textcolor[HTML]{50127B}{\rule{2.450pt}{5.6pt}}\kern-1.1pt%
\textcolor[HTML]{57147D}{\rule{2.450pt}{5.6pt}}\kern-1.1pt%
\textcolor[HTML]{5D177E}{\rule{2.450pt}{5.6pt}}\kern-1.1pt%
\textcolor[HTML]{61187F}{\rule{2.450pt}{5.6pt}}\kern-1.1pt%
\textcolor[HTML]{681B80}{\rule{2.450pt}{5.6pt}}\kern-1.1pt%
\textcolor[HTML]{6C1D80}{\rule{2.450pt}{5.6pt}}\kern-1.1pt%
\textcolor[HTML]{731F81}{\rule{2.450pt}{5.6pt}}\kern-1.1pt%
\textcolor[HTML]{792281}{\rule{2.450pt}{5.6pt}}\kern-1.1pt%
\textcolor[HTML]{7E2481}{\rule{2.450pt}{5.6pt}}\kern-1.1pt%
\textcolor[HTML]{842681}{\rule{2.450pt}{5.6pt}}\kern-1.1pt%
\textcolor[HTML]{892881}{\rule{2.450pt}{5.6pt}}\kern-1.1pt%
\textcolor[HTML]{8F2A80}{\rule{2.450pt}{5.6pt}}\kern-1.1pt%
\textcolor[HTML]{952C80}{\rule{2.450pt}{5.6pt}}\kern-1.1pt%
\textcolor[HTML]{9A2D7F}{\rule{2.450pt}{5.6pt}}\kern-1.1pt%
\textcolor[HTML]{A12F7E}{\rule{2.450pt}{5.6pt}}\kern-1.1pt%
\textcolor[HTML]{A6317D}{\rule{2.450pt}{5.6pt}}\kern-1.1pt%
\textcolor[HTML]{AC337B}{\rule{2.450pt}{5.6pt}}\kern-1.1pt%
\textcolor[HTML]{B3357A}{\rule{2.450pt}{5.6pt}}\kern-1.1pt%
\textcolor[HTML]{B83778}{\rule{2.450pt}{5.6pt}}\kern-1.1pt%
\textcolor[HTML]{BE3976}{\rule{2.450pt}{5.6pt}}\kern-1.1pt%
\textcolor[HTML]{C53C74}{\rule{2.450pt}{5.6pt}}\kern-1.1pt%
\textcolor[HTML]{CA3E72}{\rule{2.450pt}{5.6pt}}\kern-1.1pt%
\textcolor[HTML]{D0416F}{\rule{2.450pt}{5.6pt}}\kern-1.1pt%
\textcolor[HTML]{D4436D}{\rule{2.450pt}{5.6pt}}\kern-1.1pt%
\textcolor[HTML]{DA4769}{\rule{2.450pt}{5.6pt}}\kern-1.1pt%
\textcolor[HTML]{E04B66}{\rule{2.450pt}{5.6pt}}\kern-1.1pt%
\textcolor[HTML]{E44E64}{\rule{2.450pt}{5.6pt}}\kern-1.1pt%
\textcolor[HTML]{E85461}{\rule{2.450pt}{5.6pt}}\kern-1.1pt%
\textcolor[HTML]{EC585F}{\rule{2.450pt}{5.6pt}}\kern-1.1pt%
\textcolor[HTML]{EF5E5D}{\rule{2.450pt}{5.6pt}}\kern-1.1pt%
\textcolor[HTML]{F3655C}{\rule{2.450pt}{5.6pt}}\kern-1.1pt%
\textcolor[HTML]{F56A5B}{\rule{2.450pt}{5.6pt}}\kern-1.1pt%
\textcolor[HTML]{F7715B}{\rule{2.450pt}{5.6pt}}\kern-1.1pt%
\textcolor[HTML]{F8775C}{\rule{2.450pt}{5.6pt}}\kern-1.1pt%
\textcolor[HTML]{FA7F5E}{\rule{2.450pt}{5.6pt}}\kern-1.1pt%
\textcolor[HTML]{FB8660}{\rule{2.450pt}{5.6pt}}\kern-1.1pt%
\textcolor[HTML]{FC8C63}{\rule{2.450pt}{5.6pt}}\kern-1.1pt%
\textcolor[HTML]{FC9366}{\rule{2.450pt}{5.6pt}}\kern-1.1pt%
\textcolor[HTML]{FD9969}{\rule{2.450pt}{5.6pt}}\kern-1.1pt%
\textcolor[HTML]{FDA16E}{\rule{2.450pt}{5.6pt}}\kern-1.1pt%
\textcolor[HTML]{FEA873}{\rule{2.450pt}{5.6pt}}\kern-1.1pt%
\textcolor[HTML]{FEAE76}{\rule{2.450pt}{5.6pt}}\kern-1.1pt%
\textcolor[HTML]{FEB57C}{\rule{2.450pt}{5.6pt}}\kern-1.1pt%
\textcolor[HTML]{FEBB80}{\rule{2.450pt}{5.6pt}}\kern-1.1pt%
\textcolor[HTML]{FEC286}{\rule{2.450pt}{5.6pt}}\kern-1.1pt%
\textcolor[HTML]{FEC98D}{\rule{2.450pt}{5.6pt}}\kern-1.1pt%
\textcolor[HTML]{FDCF92}{\rule{2.450pt}{5.6pt}}\kern-1.1pt%
\textcolor[HTML]{FDD698}{\rule{2.450pt}{5.6pt}}\kern-1.1pt%
\textcolor[HTML]{FDDC9D}{\rule{2.450pt}{5.6pt}}\kern-1.1pt%
\textcolor[HTML]{FCE3A5}{\rule{2.450pt}{5.6pt}}\kern-1.1pt%
\textcolor[HTML]{FCEAAC}{\rule{2.450pt}{5.6pt}}\kern-1.1pt%
\textcolor[HTML]{FCF0B1}{\rule{2.450pt}{5.6pt}}\kern-1.1pt%
\textcolor[HTML]{FBF7B9}{\rule{2.450pt}{5.6pt}}\kern-1.1pt%
\textcolor[HTML]{FBFCBF}{\rule{2.450pt}{5.6pt}}\kern-1.1pt}}
\newcommand{\signedscale}{\mbox{\textcolor[HTML]{6541AA}{\rule{2.600pt}{5.6pt}}\kern-1.1pt%
\textcolor[HTML]{6845AC}{\rule{2.600pt}{5.6pt}}\kern-1.1pt%
\textcolor[HTML]{6D4CAF}{\rule{2.600pt}{5.6pt}}\kern-1.1pt%
\textcolor[HTML]{7151B1}{\rule{2.600pt}{5.6pt}}\kern-1.1pt%
\textcolor[HTML]{7557B4}{\rule{2.600pt}{5.6pt}}\kern-1.1pt%
\textcolor[HTML]{7A5DB7}{\rule{2.600pt}{5.6pt}}\kern-1.1pt%
\textcolor[HTML]{7E62BA}{\rule{2.600pt}{5.6pt}}\kern-1.1pt%
\textcolor[HTML]{8369BD}{\rule{2.600pt}{5.6pt}}\kern-1.1pt%
\textcolor[HTML]{866DBF}{\rule{2.600pt}{5.6pt}}\kern-1.1pt%
\textcolor[HTML]{8B74C2}{\rule{2.600pt}{5.6pt}}\kern-1.1pt%
\textcolor[HTML]{907AC5}{\rule{2.600pt}{5.6pt}}\kern-1.1pt%
\textcolor[HTML]{947FC7}{\rule{2.600pt}{5.6pt}}\kern-1.1pt%
\textcolor[HTML]{9885CB}{\rule{2.600pt}{5.6pt}}\kern-1.1pt%
\textcolor[HTML]{9C8ACD}{\rule{2.600pt}{5.6pt}}\kern-1.1pt%
\textcolor[HTML]{A191D0}{\rule{2.600pt}{5.6pt}}\kern-1.1pt%
\textcolor[HTML]{A697D3}{\rule{2.600pt}{5.6pt}}\kern-1.1pt%
\textcolor[HTML]{A99CD5}{\rule{2.600pt}{5.6pt}}\kern-1.1pt%
\textcolor[HTML]{AEA2D8}{\rule{2.600pt}{5.6pt}}\kern-1.1pt%
\textcolor[HTML]{B2A7DB}{\rule{2.600pt}{5.6pt}}\kern-1.1pt%
\textcolor[HTML]{B6ACDC}{\rule{2.600pt}{5.6pt}}\kern-1.1pt%
\textcolor[HTML]{BBB1DD}{\rule{2.600pt}{5.6pt}}\kern-1.1pt%
\textcolor[HTML]{BEB5DE}{\rule{2.600pt}{5.6pt}}\kern-1.1pt%
\textcolor[HTML]{C3BADF}{\rule{2.600pt}{5.6pt}}\kern-1.1pt%
\textcolor[HTML]{C6BEE0}{\rule{2.600pt}{5.6pt}}\kern-1.1pt%
\textcolor[HTML]{CBC3E1}{\rule{2.600pt}{5.6pt}}\kern-1.1pt%
\textcolor[HTML]{CFC8E3}{\rule{2.600pt}{5.6pt}}\kern-1.1pt%
\textcolor[HTML]{D3CCE4}{\rule{2.600pt}{5.6pt}}\kern-1.1pt%
\textcolor[HTML]{D7D1E5}{\rule{2.600pt}{5.6pt}}\kern-1.1pt%
\textcolor[HTML]{DAD5E6}{\rule{2.600pt}{5.6pt}}\kern-1.1pt%
\textcolor[HTML]{DFDAE7}{\rule{2.600pt}{5.6pt}}\kern-1.1pt%
\textcolor[HTML]{E3DFE8}{\rule{2.600pt}{5.6pt}}\kern-1.1pt%
\textcolor[HTML]{E7E3E9}{\rule{2.600pt}{5.6pt}}\kern-1.1pt%
\textcolor[HTML]{EBE8EB}{\rule{2.600pt}{5.6pt}}\kern-1.1pt%
\textcolor[HTML]{EFEBEC}{\rule{2.600pt}{5.6pt}}\kern-1.1pt%
\textcolor[HTML]{F3F1ED}{\rule{2.600pt}{5.6pt}}\kern-1.1pt%
\textcolor[HTML]{F8F6EE}{\rule{2.600pt}{5.6pt}}\kern-1.1pt%
\textcolor[HTML]{F7F7EE}{\rule{2.600pt}{5.6pt}}\kern-1.1pt%
\textcolor[HTML]{F1F5EC}{\rule{2.600pt}{5.6pt}}\kern-1.1pt%
\textcolor[HTML]{EAF3EA}{\rule{2.600pt}{5.6pt}}\kern-1.1pt%
\textcolor[HTML]{E6F2E8}{\rule{2.600pt}{5.6pt}}\kern-1.1pt%
\textcolor[HTML]{DFF0E6}{\rule{2.600pt}{5.6pt}}\kern-1.1pt%
\textcolor[HTML]{DAEFE4}{\rule{2.600pt}{5.6pt}}\kern-1.1pt%
\textcolor[HTML]{D4EDE2}{\rule{2.600pt}{5.6pt}}\kern-1.1pt%
\textcolor[HTML]{CEEBE0}{\rule{2.600pt}{5.6pt}}\kern-1.1pt%
\textcolor[HTML]{C9EADF}{\rule{2.600pt}{5.6pt}}\kern-1.1pt%
\textcolor[HTML]{C2E8DD}{\rule{2.600pt}{5.6pt}}\kern-1.1pt%
\textcolor[HTML]{BEE7DB}{\rule{2.600pt}{5.6pt}}\kern-1.1pt%
\textcolor[HTML]{B7E5D9}{\rule{2.600pt}{5.6pt}}\kern-1.1pt%
\textcolor[HTML]{B1E4D7}{\rule{2.600pt}{5.6pt}}\kern-1.1pt%
\textcolor[HTML]{ACE2D5}{\rule{2.600pt}{5.6pt}}\kern-1.1pt%
\textcolor[HTML]{A6E0D3}{\rule{2.600pt}{5.6pt}}\kern-1.1pt%
\textcolor[HTML]{A1DFD2}{\rule{2.600pt}{5.6pt}}\kern-1.1pt%
\textcolor[HTML]{9ADDD0}{\rule{2.600pt}{5.6pt}}\kern-1.1pt%
\textcolor[HTML]{94DCCE}{\rule{2.600pt}{5.6pt}}\kern-1.1pt%
\textcolor[HTML]{8DD7C9}{\rule{2.600pt}{5.6pt}}\kern-1.1pt%
\textcolor[HTML]{84D1C4}{\rule{2.600pt}{5.6pt}}\kern-1.1pt%
\textcolor[HTML]{7DCCBF}{\rule{2.600pt}{5.6pt}}\kern-1.1pt%
\textcolor[HTML]{74C6B9}{\rule{2.600pt}{5.6pt}}\kern-1.1pt%
\textcolor[HTML]{6AC0B3}{\rule{2.600pt}{5.6pt}}\kern-1.1pt%
\textcolor[HTML]{63BBAF}{\rule{2.600pt}{5.6pt}}\kern-1.1pt%
\textcolor[HTML]{5AB5A9}{\rule{2.600pt}{5.6pt}}\kern-1.1pt%
\textcolor[HTML]{53B0A5}{\rule{2.600pt}{5.6pt}}\kern-1.1pt%
\textcolor[HTML]{4AAA9F}{\rule{2.600pt}{5.6pt}}\kern-1.1pt%
\textcolor[HTML]{41A499}{\rule{2.600pt}{5.6pt}}\kern-1.1pt%
\textcolor[HTML]{3A9F94}{\rule{2.600pt}{5.6pt}}\kern-1.1pt%
\textcolor[HTML]{30998E}{\rule{2.600pt}{5.6pt}}\kern-1.1pt%
\textcolor[HTML]{29948A}{\rule{2.600pt}{5.6pt}}\kern-1.1pt%
\textcolor[HTML]{208E84}{\rule{2.600pt}{5.6pt}}\kern-1.1pt%
\textcolor[HTML]{17887E}{\rule{2.600pt}{5.6pt}}\kern-1.1pt%
\textcolor[HTML]{10837A}{\rule{2.600pt}{5.6pt}}\kern-1.1pt%
\textcolor[HTML]{067D74}{\rule{2.600pt}{5.6pt}}\kern-1.1pt%
\textcolor[HTML]{007970}{\rule{2.600pt}{5.6pt}}\kern-1.1pt}}
\definecolor{barteal}{HTML}{609892}
\definecolor{barsand}{HTML}{E3DDD0}
\definecolor{phasemint}{HTML}{88E6D1}
\definecolor{atlasrust}{HTML}{B85211}

\title{\fontsize{14}{17}\selectfont\bfseries Spectral alignment and a variational\\
characterization of the catenoid--helicoid family}
\author{\normalsize\scshape Dmitry Zhigalov}
\date{\small 27 December 2026}
\begin{document}
\setlength{\abovedisplayskip}{6pt plus 2pt minus 1.5pt}
\setlength{\belowdisplayskip}{6pt plus 2pt minus 1.5pt}
\setlength{\abovedisplayshortskip}{3pt}
\setlength{\belowdisplayshortskip}{4pt}
\pdfbookmark[1]{Title and abstract}{title}
\makeatletter
\renewcommand{\@maketitle}{%
  \begin{center}
  {\@title\par}\vskip 10pt
  {\@author\par}\vskip 4pt
  {\@date\par}
  \end{center}}
\makeatother
\maketitle

\begin{abstract}\fontsize{10.5}{12.8}\selectfont
\noindent This work establishes that the catenoid--helicoid associate family is a
\emph{minimal class inside a minimal class}. Among conformal minimal immersions
with periodic differential, regular up to the boundary, whose Gauss map covers a
symmetric spherical band $m$ times without branching on the quotient cylinder,
the associates alone minimize the ambient Dirichlet energy of a principal line.
On one period of $|\Re\xi|<a$ in logarithmic Gauss coordinates the sharp
minimum is $4\pi ma$, with translational periods allowed.

The proof couples an integral principle with a differential one. Cancellation
over a full period identifies the excess with the integral of
$\|\mathcal A w\|^2/\|w\|^2$, where $\mathcal A$ is the infinitesimal generator
of a unitary group. For the prescribed field $w$, the equation $\mathcal A w=0$
completes strict spectral alignment for the author's six-dimensional cofactor
operator $H_0$. Evaluating $H_0$ on the unit principal tangents yields two
further representations. In the Gauss frame the Dirichlet energy of either
simple right eigenline equals the excess. For two prescribed real evolutions,
the same excess is $25$ times the integral of the sum of the squared tangents
of the projected acceleration angles. Their joint vanishing on any open set
characterizes the entire associate family.

On a fixed proper sector of width $L$ a boundary term permits energies
below $2aL$. Maximization over its position restores the sharp minimum
$2aL$ and the same equality class. Holomorphic lifts of rotational weights
two and one characterize absolute and fixed-winding minimizers, respectively.
We prove sharp finite-rotation estimates and classify all extremizing
sequences for the fixed-winding quotient.
\end{abstract}
\begin{illustration}
\includegraphics[width=\linewidth]{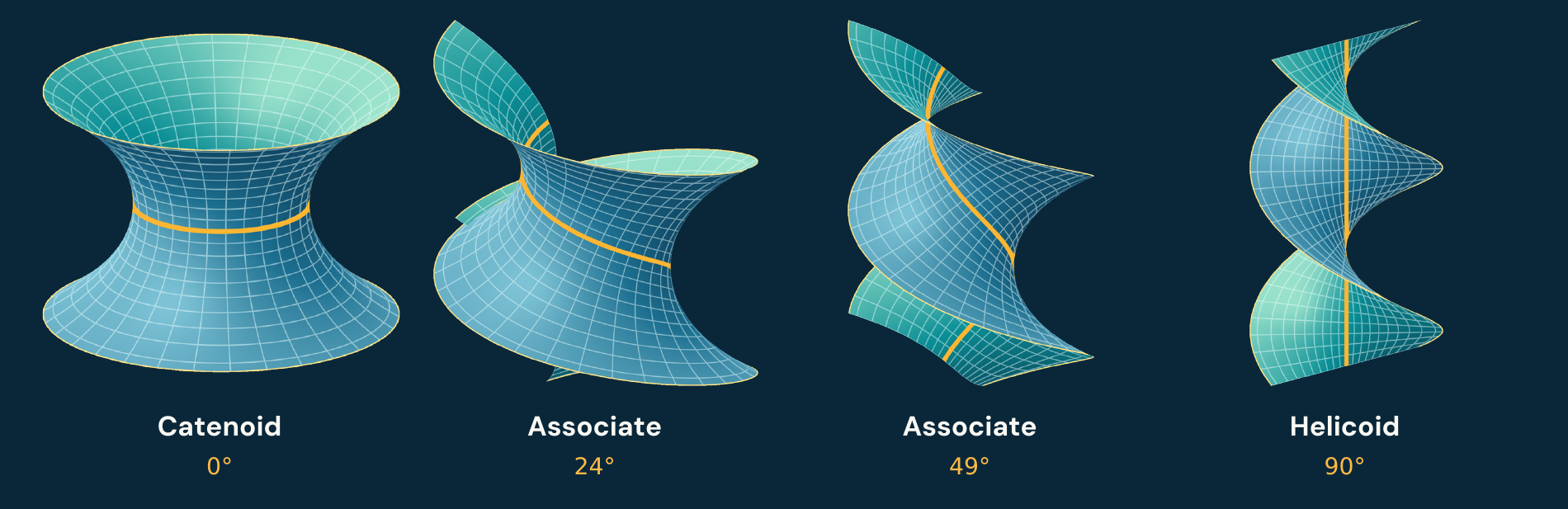}\par
\legendrow{\legline{linegold}{Preimage of the equator $x=0$}}
\captionof{figure}{Four members of the associate family at unit scale. The highlighted curve is a circle on the catenoid, a circular helix on each intermediate associate and the axis of the helicoid.}\label{fig:family}
\end{illustration}
\vfill
{\small\noindent\textit{2020 Mathematics Subject Classification.} Primary 53A10. Secondary 53A05, 49Q05, 47A10.\par
\par}

\nextleaf
\section{The variational problem}\label{sec:intro}
As the catenoid deforms isometrically into the helicoid, its waist circle
becomes a straight line. Throughout this deformation the principal lines
remain parallel along the inverse images of meridians of the Gauss sphere
and equivariant under axial rotations along the inverse images of parallels.
The integral of the squared deviations from these two differential
conditions gives the exact Dirichlet energy excess over a period. On
an angular sector a boundary term intervenes.
\subsection{Admissible immersions and Weierstrass data}
Fix the oriented vertical axis $\ax$, a real number $a>0$ and an integer
$m\geq1$. On the strip $\Sigma_a=\{\xi=x+\ii y:|x|<a\}$ put
\[
 T=2\pi m,\qquad D=(-a,a)\times(0,T),\qquad G=e^\xi .
\]
An admissible immersion is given, up to translation, by
\begin{equation}\label{data}
 X=\Re\int^\xi \Phi(z)\,\dd z,\quad
 \Phi=F V,\quad V(\xi)=(-\sinh\xi,\ii\cosh\xi,1).
\end{equation}
The height differential is $\dd h=F\,\dd\xi$, where $F$ is holomorphic,
nowhere vanishing and $\ii T$-periodic, with a nonvanishing holomorphic
extension across both boundary lines. The complex bilinear product
satisfies $V\cdot V=0$, whereas the Hermitian norm satisfies
$\nm{V}^2=2\cosh^2 x$. Hence $X$ is a conformal harmonic immersion with
Gauss map
\begin{equation}\label{normal}
 N=(\sech x\cos y,\sech x\sin y,\tanh x).
\end{equation}
\begin{illustration}
\includegraphics[width=\linewidth]{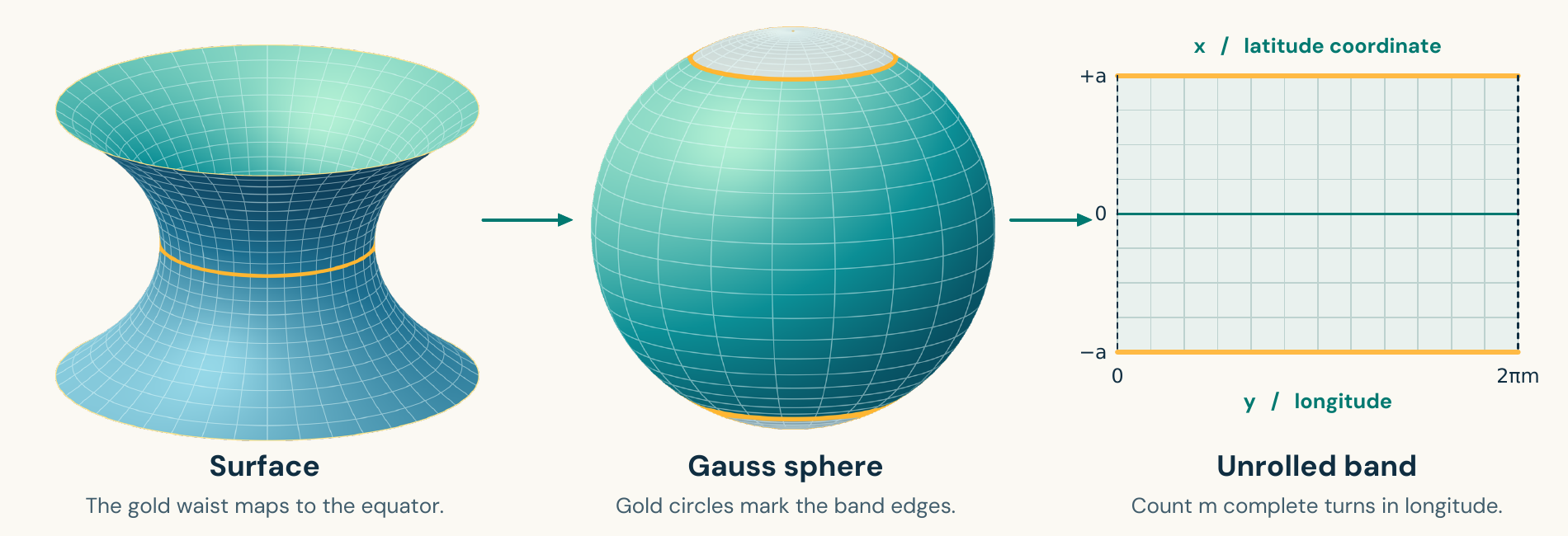}\par
\legendrow{\legline{linegold}{Waist on the surface and boundary parallels on the sphere}\qquad\legline{lineteal}{Equator in the strip}}
\captionof{figure}{The Gauss map covers $|N_3|<\tanh a$ with multiplicity $m$. The edges $y=0,T$ are identified for the differential, and the equator corresponds to $x=0$.}\label{fig:band}
\end{illustration}
The differential descends to $\Sigma_a/(\ii T\Z)$, while the period
vector $X(x,y+T)-X(x,y)$ may be nonzero. The total absolute curvature
of a period is the spherical area $4\pi m\tanh a$, counted with multiplicity.

Conversely, for a conformal minimal immersion with oriented normal
\eqref{normal}, both $X_x-\ii X_y$ and $V$ span the $\ii$-eigenspace
of $N\times(\cdot)$ on the complexified tangent plane. Hence
$X_x-\ii X_y=FV$. The coefficient $F$ is holomorphic by harmonicity
and nowhere vanishing by regularity.

\nextleaf
\subsection{Energy of a principal line field and main results}\label{sec:main}
Let $P$ be a local unit section of the principal line bundle corresponding
to the positive principal curvature. With $g$ the induced metric and $D P$
the ambient Euclidean derivative, define
\begin{equation}\label{functional}
 \E(X)=\int_D |DP|_g^2\ag=\int_D (|P_x|^2+|P_y|^2)\da .
\end{equation}
The density is invariant under $P\mapsto-P$, hence globally defined
even for a nonorientable line bundle. The second equality follows by
conformal invariance in dimension two. Both principal line fields have
the same energy by Lemma~\ref{cost}. The constraint on the immersion
is vanishing mean curvature, whereas the functional being minimized
is~\eqref{functional}.

Choose a holomorphic logarithm $u+\ii v$ of $F$ on the strip and set
\[
 n=\frac{v(x,y+T)-v(x,y)}{2\pi}\in\Z,\qquad
 \alpha=\frac nm,\qquad f=\frac{F'}{F}.
\]
The winding number $n$ is independent of the base point and the branch
of the logarithm. A prime denotes differentiation with respect to $\xi$.

\begin{mainthm}[Sharp energy identity and rotational equivariance]\label{A}
For every immersion in~\eqref{data},
\begin{equation}\label{split}
 \E=4\pi ma+\frac14\int_D|f|^2\da
 =4\pi ma+\frac{\pi a n^2}{m}+\frac14\int_D|f-\alpha|^2\da .
\end{equation}
Equality $\E=4\pi ma$ holds precisely for $F=C\in\cc$, equivalently
for the catenoid--helicoid associates~\eqref{family}. It is also
equivalent to $[P(x,y+\theta)]=[R_\theta P(x,y)]$ for every $\theta$,
where $R_\theta$ denotes rotation about $\ax$ and $[P]=\R P$.
At fixed winding $n$, equality in the corresponding lower bound holds
precisely for $F=C e^{\alpha\xi}$.
\end{mainthm}

\begin{mainthm}[Strict alignment and rotational weights]\label{B}
Fix an admissible pair of block directions as in Section~\ref{sec:op}.
An immersion attains the absolute minimum of $\E$ if and only if it admits a
strictly aligned holomorphic lift in the sense of Definition~\ref{lift}.
Every holomorphic lift of an absolute minimizer on a connected coordinate
neighborhood satisfies
\[
 r=\pm e^{-\xi}\qquad\text{or}\qquad r=d e^{-2\xi},\quad d\in\cc,
\]
subject to the nonvanishing condition in Proposition~\ref{reconstruction}.
Local existence of a lift of weight two characterizes absolute minimizers,
and local existence of a lift of weight one characterizes minimizers
in their prescribed winding class.
\end{mainthm}

\noindent Both weights occur for every absolute minimizer. Theorem~\ref{generator}
expresses the excess as the integral of the normalized squared residual
in the evolution equation for the prescribed field. The differential
condition is independent of the choice of sign in~\eqref{trial}.
\begin{mainthm}[Sharp inequalities for finite rotations]\label{C}
For $\theta\notin T\Z$, the optimal coefficients in
$\M_\theta\le C_0(\E-4\pi ma)$ and $M_{\theta,n}\le C_*E_n$ are
\[
 C_0=4m^2\sin^2\!\frac{\theta}{2m},\qquad
 C_*=\frac{C_0}{2}\left(1+\frac{2a/m}{\sinh(2a/m)}\right).
\]
Here the discrepancies are defined in~\eqref{costfinite} and
\eqref{windingangle}, and $E_n$ in~\eqref{En}. The first quotient
attains its supremum at winding $\pm1$. The second has no extremizer
with $E_n>0$.
\end{mainthm}

\nextleaf
\subsection{The integral and differential principles}
The integral principle in Theorem~\ref{A} uses a cancellation valid for
every admissible immersion. The differential principle singles out the
equality class through the equation $\A w=0$ for the prescribed field
in~\eqref{trial}, where $\A$ is the infinitesimal generator defined in
Section~\ref{sec:generator}. To distinguish the roles of the two principles,
let $\E_{c,L}$ be the energy~\eqref{functional} on
$(-a,a)\times(c-L/2,c+L/2)$. The angular center $c$ is taken modulo $T$.

\begin{mainthm}[Sharp minimax inequality on angular sectors]\label{D}
For each $0<L\leq T$,
\[
 \max_{c\in\R/T\Z}\E_{c,L}(X)\ \geq\ \frac{L}{T}\E(X)\ \geq\ 2aL .
\]
The maximum equals $2aL$ precisely for the associates~\eqref{family}.
For fixed $c$ and $0<L<T$, every associate is a $C^\infty_{\mathrm{loc}}$
limit of immersions of winding zero with $\E_{c,L}<2aL$.
\end{mainthm}
\begin{illustration}
\includegraphics[width=\linewidth]{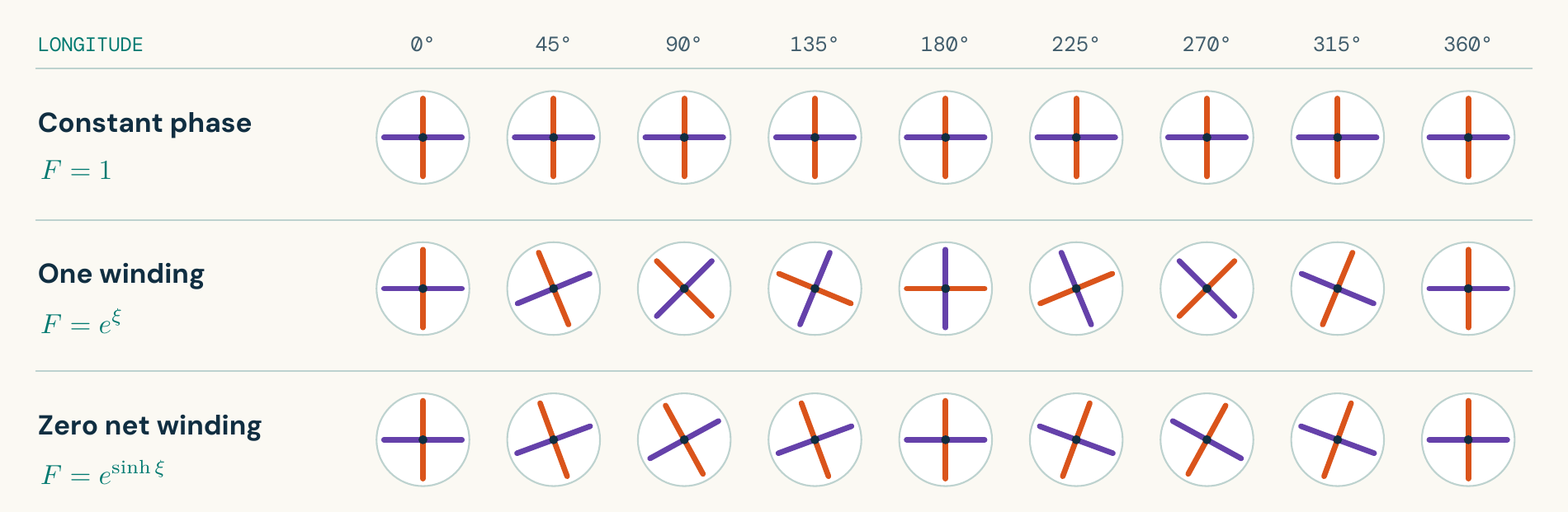}\par
\legendrow{\legline{lineorange}{$P$ \enspace Positive principal curvature $k_+>0$}\qquad
\legline{lineviolet}{$Q$ \enspace Negative principal curvature $k_-<0$}}
\captionof{figure}{Principal directions at $x=0$ in the frame that rotates with the normal. The first field is constant, the second makes a half-turn, and the third oscillates with zero net winding. Only the first attains the absolute minimum.}\label{fig:crosses}
\end{illustration}

\subsection{Relation to previous work and organization}
The cofactor operator introduced in~\cite{Z19} and applied to spinors
in~\cite[\S2.2]{Z26} led to this comparison. Differentiating $w_t=H_0w$
on an aligned lift of the catenoid gives $w_{tt}=(H_0)_t w+H_0^2w$,
with each summand proportional to $w$. Prescribing both eigenvector
relations for general data leaves a first-order residual whose norm
enters the exact energy identity~\eqref{numberone}.

The energy~\eqref{functional} is twice the local frame energy of Mondino
and Rivi\`ere~\cite[(I.6)]{MR}, since the principal fields contribute equally.
For the given axis, Lee's second Chern--Ricci function~\cite[Theorem 3.3]{Lee}
is $u=\log|F|$. Lee classifies the constant case, and~\eqref{split} identifies
the excess with one quarter of the Dirichlet integral of $u$.
The exponential data at fixed winding occur in Freese and Weber~\cite[\S4]{FW}.
In their notation, passing from $G=A^{-1}e^{-Bz}$, $\dd h=-B^{-1}e^{2az}\dd z$
to $\xi=\log G$ gives exponent $-2a/B$, here restricted to $n/m$.

Sections~\ref{sec:frame}--\ref{sec:weights} prove Theorems~\ref{A} and~\ref{B}.
After the real and complex actions in Section~\ref{sec:reflection}, we prove
Theorems~\ref{C} and~\ref{D} in Sections~\ref{sec:finite}--\ref{sec:sector},
using~\cite[Theorem 2.2]{ACFGH} and~\cite[Lemma 1]{LLP} for Theorem~\ref{C}.
Sections~\ref{sec:eigen} and~\ref{sec:aa} give two real representations of the
excess, through one eigenline (Theorem~\ref{E}) and through the projected
acceleration angles (Theorem~\ref{F}).
\nextleaf
\section{The geometry of the principal directions}\label{sec:frame}
\subsection{The principal frame in logarithmic Gauss coordinates}
Write $s=\sech x$, $h=\tanh x$ and use the frame
\[
 A=(-h\cos y,-h\sin y,s),\qquad B=(\sin y,-\cos y,0).
\]
Since $A\times B=N$ and $V=\cosh x\,(A-\ii B)$, the identities
$X_x=\Re\Phi$, $X_y=-\Im\Phi$ prove~\eqref{normal}. With
$\lambda=e^u\cosh x$, the metric is $g=\lambda^2|\dd\xi|^2$ and
\begin{equation}\label{coordframe}
 e_1=X_x/\lambda=\cos v\,A+\sin v\,B,\qquad
 e_2=X_y/\lambda=-\sin v\,A+\cos v\,B .
\end{equation}
Since $A=\cosh x\,N_x$ and $B=-\cosh x\,N_y$, the oriented angle
from the frame induced by the Gauss map to the coordinate frame is $v$.

\begin{illustration}
\includegraphics[width=\linewidth]{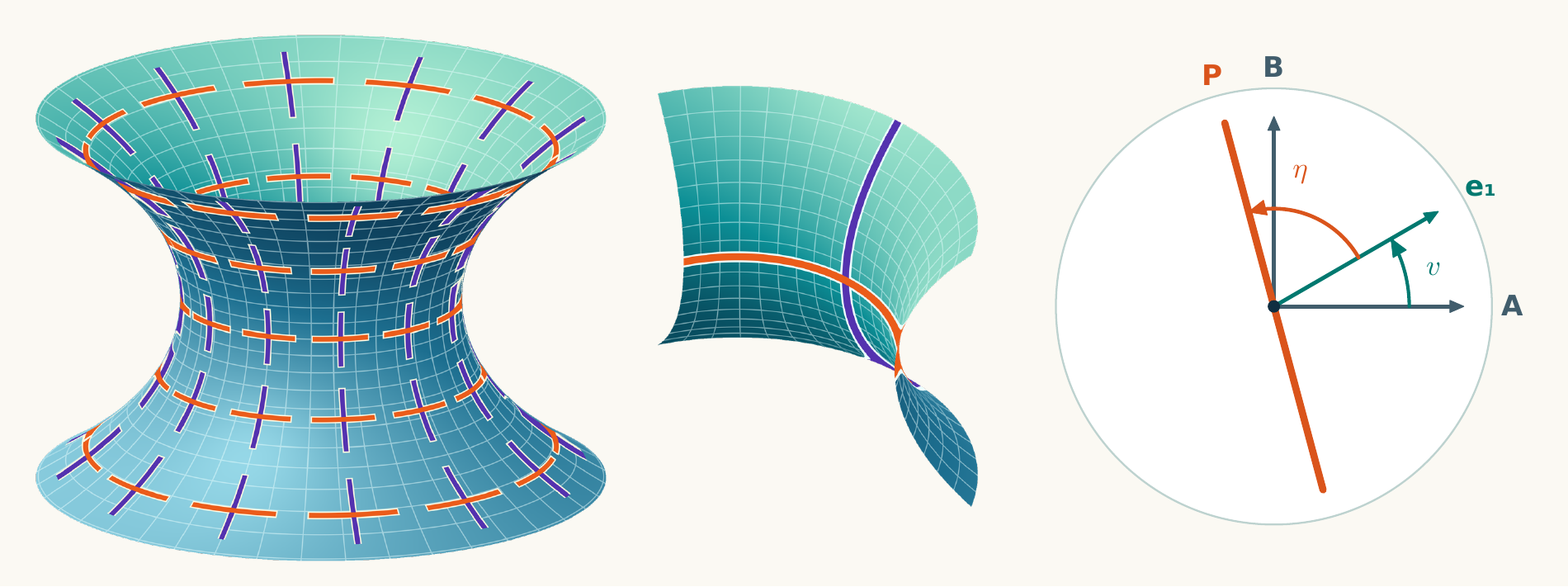}\par
\principalkey
\captionof{figure}{Principal directions on the catenoid and the oriented tangent frame. In the diagram, $v=30^\circ$ and $\eta=75^\circ$, so the angle of $P$ relative to $A$ is $\beta=105^\circ$.}\label{fig:frames}
\end{illustration}

Taking the normal component of $\Phi'=F'V+FV'$ and using
$N\cdot V=0$ and $N\cdot V'=-1$ yields
$N\cdot(X_{xx}-\ii X_{xy})=-F$. Harmonicity therefore gives
\begin{equation}\label{IIeq}
 [\II]_{x,y}=
 \begin{pmatrix}-\Re F&\Im F\\ \Im F&\Re F\end{pmatrix},
 \qquad K=-\frac{|F|^2}{\lambda^4}=-e^{-2u}\sech^4x<0 .
\end{equation}
The principal curvatures $k_\pm=\pm\sqrt{-K}$ are distinct everywhere.
At angle $\eta$ from $e_1$ the normal curvature equals
$-|F|\cos(v+2\eta)/\lambda^2$, which attains $k_+$ at
$\eta=(\pi-v)/2$ modulo $\pi$. Thus unit eigenvectors for $k_+,k_-$ are
\begin{equation}\label{phase}
 \beta=\frac{\pi+v}{2},\qquad
 P=\cos\beta\,A+\sin\beta\,B,\qquad Q=N\times P .
\end{equation}
Along a period the principal frame acquires the sign $(-1)^n$.
The degree of the positive principal line as a map into $\mathbb{RP}^1$
is $n$ in the trivialization $(A,B)$ and $-n$ in $(e_1,e_2)$.
By~\eqref{IIeq} the second Chern--Ricci function of~\cite{Lee} satisfies
\[
 \log\!\big((1-N_3^2)(-K)^{-1/2}\big)=\log|F|=u.
\]

\nextleaf
\subsection{The Levi-Civita connection and the Dirichlet density}
Let $Jz=\ax\times z$, so that $R_\theta=\exp(\theta J)$. The frame
defined above satisfies
\[
 A_x=-sN,\qquad B_x=0,\qquad A_y=JA,\qquad B_y=JB,\qquad
 \langle JA,B\rangle=h .
\]
Differentiation of~\eqref{phase} yields
\begin{equation}\label{derivatives}
 P_x=-s\cos\beta\,N+\tfrac12 v_x Q,\qquad
 P_y=JP+\tfrac12 v_y Q .
\end{equation}
Since $JP=s\sin\beta\,N+hQ$, the connection one-form of $(P,Q)$ is
\begin{equation}\label{omega}
 \omega=\langle \dd P,Q\rangle=h\,\dd y+\tfrac12\dd v
       =-\tfrac14 *\dd\log(-K).
\end{equation}
Indeed, with $*\dd x=\dd y$ and $*\dd y=-\dd x$ we have $\dd v=*\dd u$,
and~\eqref{IIeq} gives $\log(-K)=-2u-4\log\cosh x$.

\begin{illustration}
\includegraphics[width=\linewidth]{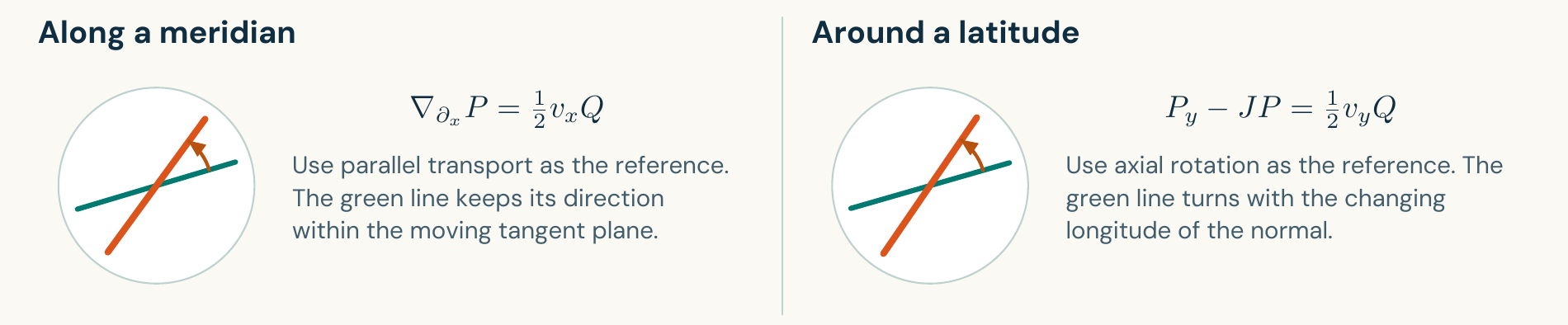}\par
\legendrow{\legline{lineteal}{Transported reference direction}\qquad\legline{lineorange}{Principal direction $P$}}
\captionof{figure}{The reference direction is obtained by parallel transport along a meridian and by axial rotation along a parallel. The two infinitesimal discrepancies are the components of $\dd v/2$.}\label{fig:transport}
\end{illustration}

\begin{lem}\label{cost}
The two principal line fields have the same Dirichlet density relative to $\dd x\,\dd y$,
\begin{equation}\label{density}
 B_P=|P_x|^2+|P_y|^2=1+h\,v_y+\tfrac14 |f|^2 .
\end{equation}
For the Levi-Civita connection $\nabla$ of $g$ one also has
\begin{equation}\label{nonnegative}
 |\nabla_{\partial_x}P|^2+|P_y-JP|^2=\tfrac14 |f|^2 .
\end{equation}
\end{lem}
\begin{proof}
The squared normal components from~\eqref{derivatives} sum to $s^2$.
The tangential components contribute $v_x^2/4+(h+v_y/2)^2$.
The identities $s^2+h^2=1$ and $f=v_y+\ii v_x$ yield~\eqref{density}.
Replacing $\beta$ by $\beta+\pi/2$ interchanges the principal lines
without changing the sum. Projecting the first equation
of~\eqref{derivatives} onto the tangent plane and subtracting $JP$ in
the second gives~\eqref{nonnegative}.
\end{proof}

\subsection{Geodesic curvature of the principal foliations}
With the left unit normal convention the signed geodesic curvatures
are $k_P=\omega(P)$ and $k_Q=\omega(Q)$. These depend on orientation,
whereas $k_P^2+k_Q^2=|\omega|_g^2$. The normal contribution to $\E$
is $\int_D s^2\da=4\pi m\tanh a$. Consequently~\eqref{omega} gives
\begin{equation}\label{intrinsic}
 \int_D(k_P^2+k_Q^2)\ag
 =\frac1{16}\int_D|\nabla_g\log(-K)|_g^2\ag
 =\E-4\pi m\tanh a .
\end{equation}
By Theorem~\ref{A} the minimum in~\eqref{intrinsic} is $4\pi m(a-\tanh a)$.
The integrand in the middle expression is intrinsic, although the
admissibility condition involves the Gauss map.

\nextleaf
\subsection{Cancellation of the mixed term on a symmetric band}
The angular mean of the logarithmic derivative is independent of $x$,
\begin{equation}\label{mean}
 \frac1T\int_0^T f(x+\ii y)\,\dd y
 =\frac1T\int_0^T(v_y-\ii u_y)\,\dd y=\alpha ,
\end{equation}
since $u$ is periodic and the increment of $v$ is $2\pi n$. Thus
$\int_D h v_y\da=2\pi n\int_{-a}^a\tanh x\,\dd x=0$. Integrating
\eqref{density} and using orthogonality of $f-\alpha$ to constants
proves~\eqref{split}. Continuity forces $f=0$ at the absolute minimum
and $f=\alpha$ at the constrained minimum. Integration gives respectively
$F=C$ and $F=Ce^{\alpha\xi}$, and both are admissible for the stated
windings. This proves the energy assertions of Theorem~\ref{A}.

\begin{illustration}
\includegraphics[width=\linewidth]{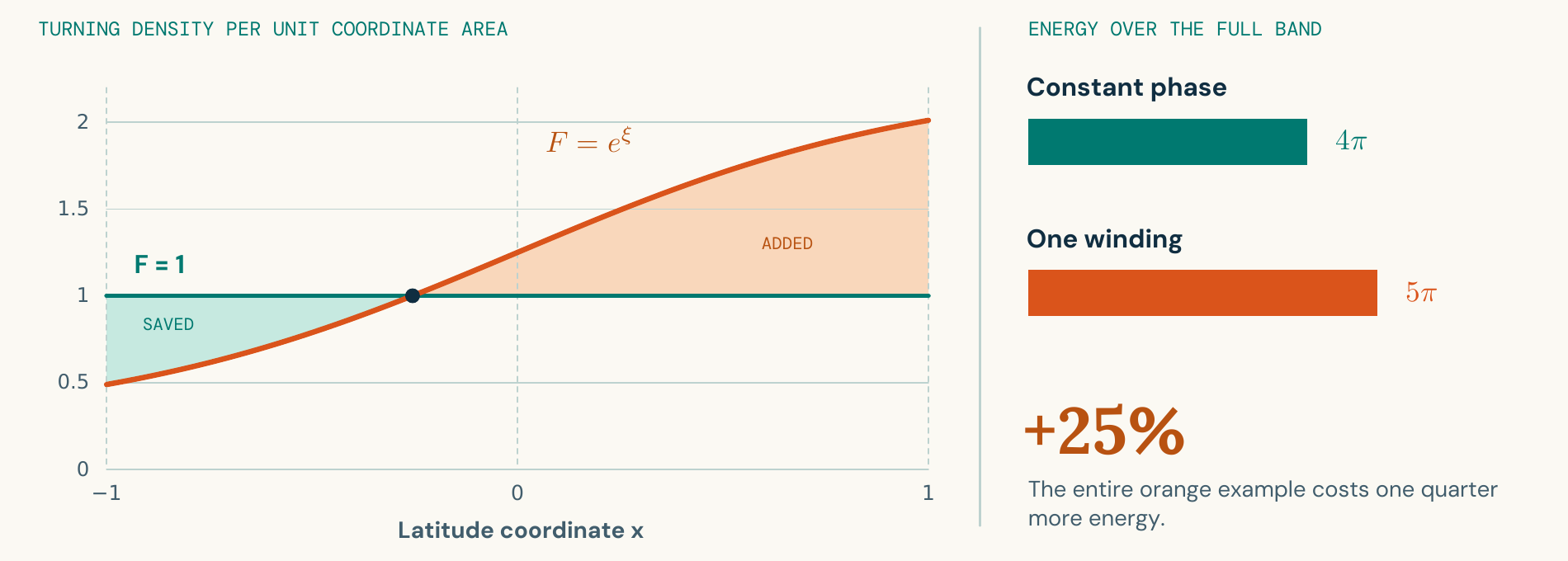}\par
\legendrow{\legline{lineteal}{$F=1$}\quad\legline{lineorange}{$F=e^\xi$}\quad\legdot{palegreen}{$B_P<1$}\quad\legdot{paleapricot}{$B_P>1$}}
\captionof{figure}{For $a=m=1$, the density $B_P=5/4+\tanh x$ of the second immersion is less than one near the lower boundary. Its integral exceeds the minimum by $\pi$.}\label{fig:density}
\end{illustration}

For a positively oriented subrectangle $D'\subset D$, Stokes' theorem
gives $\int_{D'}h v_y\da=\int_{\partial D'}\log(\cosh x)\,\dd v$.
Thus the density in~\eqref{nonnegative} and $B_P-1$ have equal integrals
on the full band, although the latter may change sign.

\begin{cor}[Rigidity on symmetric parallels]\label{latitudes}
Write $\avg{B_P}_b=T^{-1}\int_0^T B_P(b,y)\,\dd y$. If
$f=\sum_{j\in\Z} c_j e^{j\xi/m}$, then for $0<b<a$,
\begin{equation}\label{paired}
 \frac{\avg{B_P}_b+\avg{B_P}_{-b}}2
 =1+\frac14\sum_{j\in\Z}|c_j|^2\cosh(2jb/m).
\end{equation}
Equality to one for any $b$ implies $\E=4\pi ma$. The paired mean
is strictly increasing in $b$ unless $F=Ce^{\alpha\xi}$.
\end{cor}
\begin{proof}
The Laurent expansion in $e^{\xi/m}$ converges on compact subannuli.
The mixed terms cancel by~\eqref{mean}, and Parseval's identity gives
\eqref{paired}. For $j\ne0$ the factor $\cosh(2jb/m)$ increases
strictly on $(0,a)$. Constancy thus implies $f=c_0=\alpha$.
\end{proof}

Thus fixed-winding minimizers have constant paired mean $1+\alpha^2/4$.
One recovers~\eqref{density} from Duan and Yao~\cite[Appendix A]{DY} by setting
$\cos\vartheta=h$, longitude $y$ and director angle $\beta$ in the
unit-sphere density and multiplying by $2s^2/K_1$ for area and normalization.

\nextleaf
\section{Rotation and the winding number}\label{sec:orbit}
\subsection{Equivariance of the principal line fields}
When $F=C$, integration of~\eqref{data} gives, up to translation,
\begin{align}
 X_C(\xi)&=\Re\big[C(-\cosh\xi,\ii\sinh\xi,\xi)\big],\label{family}\\
 X_C(\xi+\ii\theta)&=R_\theta X_C(\xi)-\theta\Im C\,\ax .\label{screw}
\end{align}
The second equality follows from the addition formulas. The modulus $|C|$
determines the scale and $\arg C$ the associate angle. The axial
isometry in~\eqref{screw} has signed translation $-2\pi\Im C$ per
revolution. The equatorial preimage in Figure~\ref{fig:family} is
$X_C(0,y)=(-\Re C\cos y,-\Re C\sin y,-y\Im C)$.

\begin{proof}[Completion of the proof of Theorem~\ref{A}]
Since $(A,B)(x,y+\theta)=R_\theta(A,B)(x,y)$, a constant phase
implies equivariance of $[P]$. Conversely,
equivariance implies that $\beta$ is constant modulo $\pi$ along each
latitude. By continuity $v_y=0$. Since $v$ is harmonic, $v=bx+c$
for real constants $b,c$. The Cauchy--Riemann equations yield $u_y=-b$.
Periodicity of $u$ gives $b=0$, so $F$ is constant. Together with
\eqref{family} and~\eqref{split} this proves the remaining assertions.
\end{proof}

\begin{illustration}
\includegraphics[width=\linewidth]{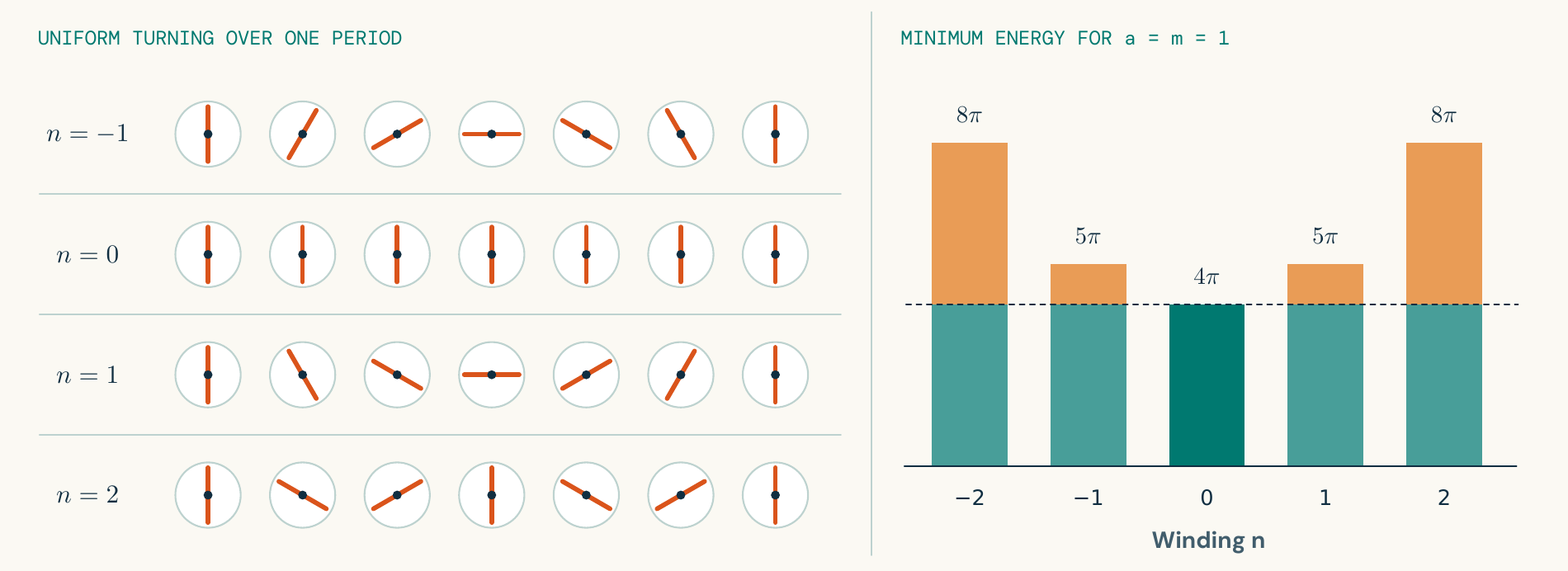}\par
\legendrow{\legline{lineorange}{Positive principal direction $P$}\qquad\legdot{lineteal}{Minimum $4\pi$}\quad\legdot{binorange}{Winding contribution $\pi n^2$}}
\captionof{figure}{For $F=Ce^{n\xi/m}$ with $C>0$, the line makes $n$ half-turns in the rotating frame. The bars give the minimum in each winding class when $a=m=1$.}\label{fig:winding}
\end{illustration}

\begin{rem}[Irrational rotations and the periodicity hypothesis]
Equivariance under a single rotation with $\theta/T$ irrational
suffices by density of its iterates and continuity. For $\theta/T=p/q$
rational with $q>0$, the nonconstant datum $F=\exp(e^{q\xi/m})$
has the prescribed symmetry. Without periodicity of the differential,
$F=e^{\ii b\xi}$ for $b\in\R\setminus\{0\}$ gives equivariant principal
lines for every $\theta$, since $v=bx$, but $u(y+T)-u(y)=-bT$.
\end{rem}

\noindent\textbf{Path components of the space of admissible data.}
The integer $n$ labels the path components of the admissible data,
with the topology of local uniform convergence. It is constant along
a path by homotopy invariance of the degree. Conversely,
$F=\exp(\alpha\xi+L_0)$ with $L_0=u+\ii v-\alpha\xi$ periodic.
Linear interpolation between two such logarithmic remainders gives
a path of admissible data of the same winding.

\nextleaf
\subsection{The circle representation on the Weierstrass differential}
On $T$-periodic differentials the circle $\R/T\Z$ acts by
\[
 (\T_\theta\Phi)(x,y)=R_{-\theta}\Phi(x,y+\theta).
\]
Here $R_\theta$ acts by complex-linear extension. The infinitesimal
generator on smooth periodic fields is $\partial_y-J$.
Since $V(\xi+\ii\theta)=R_\theta V(\xi)$, differentiation yields
\begin{equation}\label{character}
 (\partial_y-J-\ii\alpha I)\Phi=\ii(f-\alpha)\Phi.
\end{equation}
The energy above the minimum at winding $n$ is consequently
\begin{equation}\label{En}
 E_n:=\E-4\pi ma-\frac{\pi a n^2}{m}
 =\frac14\int_D
 \frac{\nm{(\partial_y-J-\ii\alpha I)\Phi}^2}{\nm\Phi^2}\da .
\end{equation}
The vanishing of $E_n$ is equivalent to the character relation
$\T_\theta\Phi=e^{\ii n\theta/m}\Phi$ for every $\theta$, by integration
of the differential equation along each orbit. We use \emph{character}
to mean a continuous homomorphism of the circle into the unit circle.

\begin{illustration}
\includegraphics[width=\linewidth]{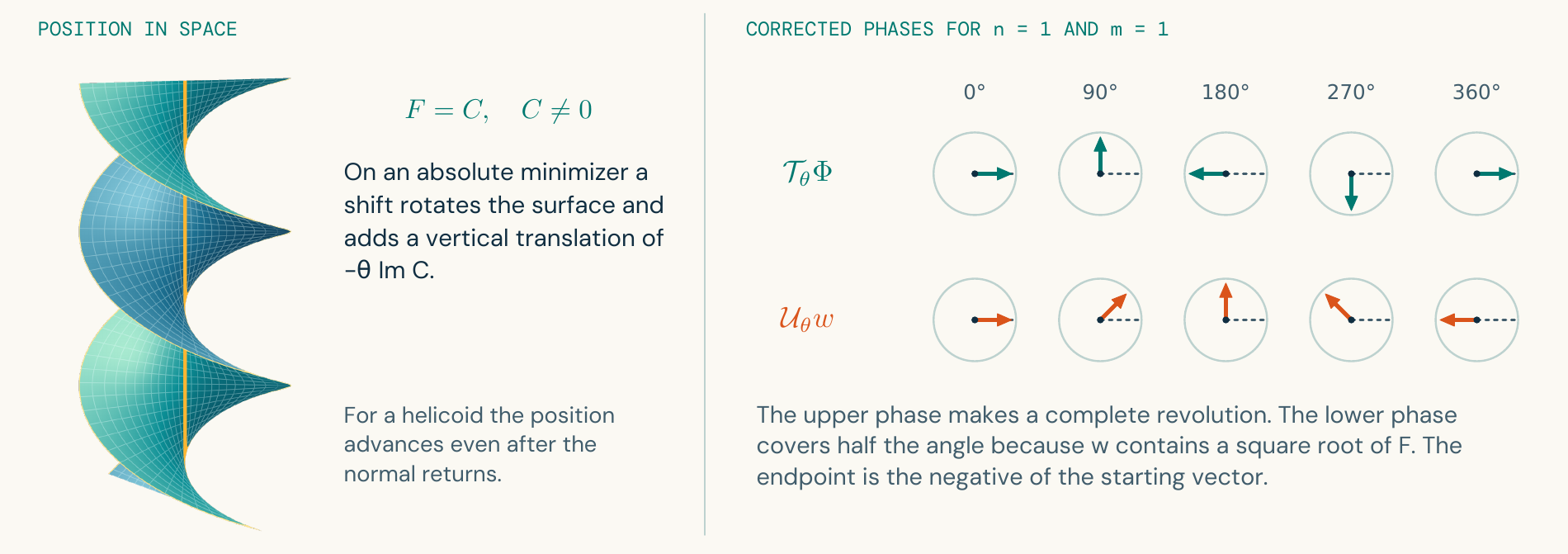}\par
\legendrow{\legline{lineteal}{Differential $\mathcal T_\theta\Phi$}\qquad\legline{lineorange}{Spinor $\mathcal U_\theta w$}}
\captionof{figure}{Left, the helicoid has a nonzero vertical period. Right, for $F=e^\xi$ and $m=1$, the two characters have arguments $\theta$ and $\theta/2$, respectively.}\label{fig:characters}
\end{illustration}

\begin{prop}[Period vectors of the constrained minimizers]\label{period}
For $F=Ce^{n\xi/m}$ the displacement $X(x,y+T)-X(x,y)$ is
\[
 \begin{cases}
 -T\Im C\,\ax,&n=0,\\
 (\mp T\Im C/2,-T\Re C/2,0),&n=\pm m,\\
 0,&n\notin\{0,m,-m\}.
 \end{cases}
\]
\end{prop}
\begin{proof}
The three possible exponents in $\Phi$ are $\alpha,\alpha-1,\alpha+1$.
Integration of $\Re(\ii\Phi)\,\dd y$ over a period annihilates all
nonconstant Fourier modes. For $\alpha=0$ the constant coefficient
of $\Phi$ is $C\ax$. For $\alpha=\pm1$ it is
$C(\pm1,\ii,0)/2$, yielding the stated signs.
\end{proof}

\nextleaf
\section{The original six-dimensional cofactor operator}\label{sec:op}
\subsection{The bilinear map and its signed maximal minors}
For the cofactor construction of~\cite{Z19,Z26}, we fix the following order.
Write $Z=(U^{\mathsf T},V_0^{\mathsf T})^{\mathsf T}$, where
$U=(u_j)_{j=1}^3$ and $V_0=(v_j)_{j=1}^3$ are independent column vectors.
Define
\[
 B_0(Z)=(u_2v_1,u_3v_2,u_1v_3,u_2v_3,u_3v_1),\qquad S=\diag(I_3,-I_3).
\]
For $1\leq j\leq6$, let $c_j=(-1)^{j+1}\det(DB_0)_{\widehat j}$,
where the hat deletes a column. Then
\begin{equation}\label{cofactor}
 c=m_0 SZ,\qquad m_0=u_2u_3v_1v_3,\qquad
 H_0(Z)=m_0^{-1}D_Zc=S+(SZ)\ell_Z,\quad \ell_Z=\frac{D_Zm_0}{m_0}.
\end{equation}
Indeed, the invariance of $B_0$ under $Z\mapsto e^{tS}Z$ gives $DB_0\,SZ=0$.
Expansion along the last row of the first minor gives $c_1=u_1m_0$.
On the dense set $u_1m_0\ne0$, $c$ spans the kernel by cofactor expansion.
Comparison of first coordinates determines the proportionality factor.
The polynomial identity for $c$ extends to all $Z$, and differentiation
on $\{m_0\ne0\}$ gives the formula for $H_0$.

\begin{illustration}
\includegraphics[width=\linewidth]{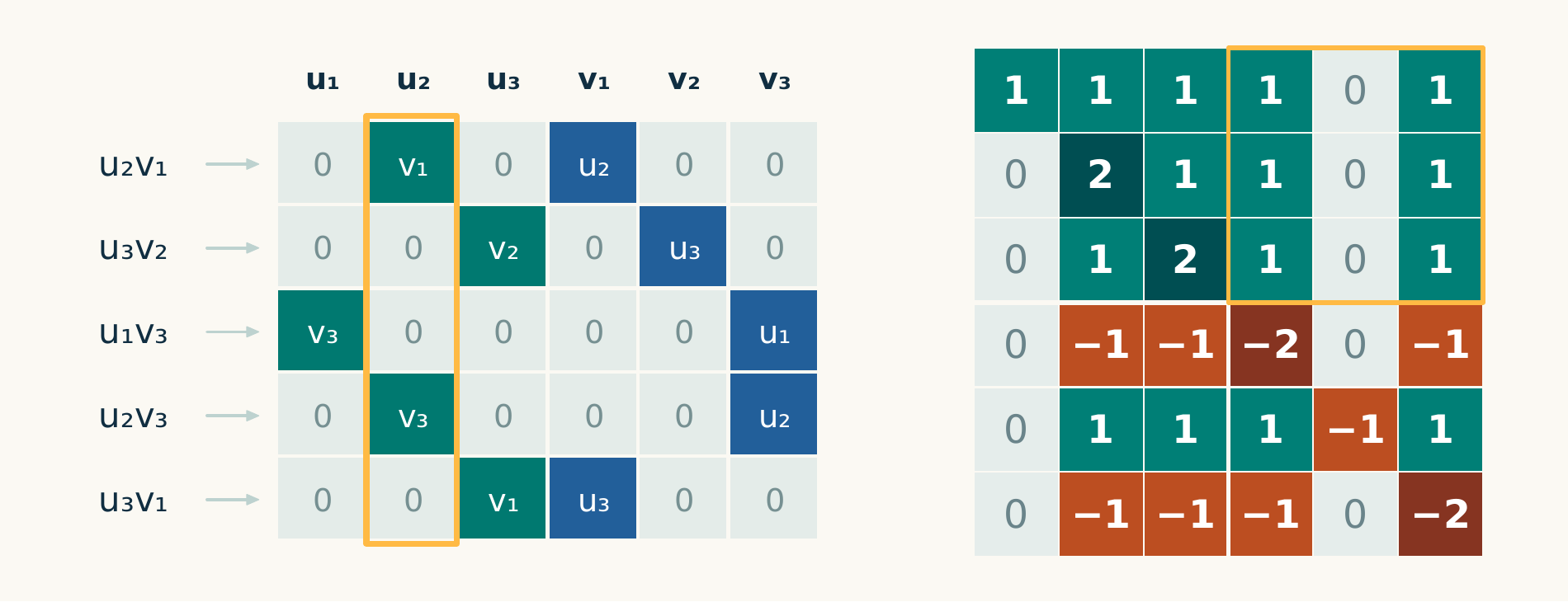}\par
\legendrow{\legdot{lineteal}{$u$-derivative}\quad\legdot{lineblue}{$v$-derivative}\qquad\legdot{darkteal}{Positive entry}\quad\legdot{darkred}{Negative entry}\quad\legdot{nullcell}{Zero}}

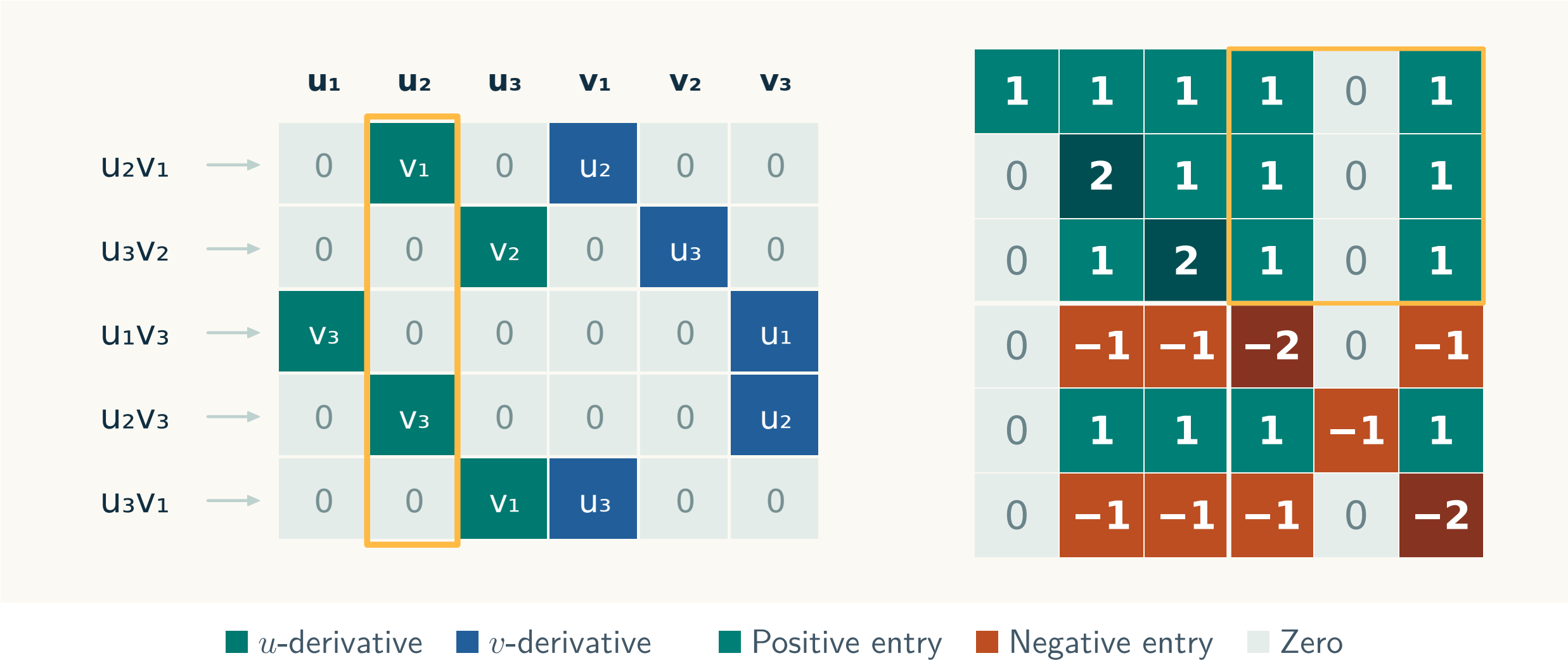
\captionof{figure}{Left, the symbolic Jacobian $DB_0$, with the $u_2$ column outlined. Right, $H_0$ at $r=1$ in~\eqref{axes}, evaluated after all six signed minors have been differentiated in all six coordinates. The outlined block scales by $r$.}\label{fig:cofactors}
\end{illustration}

\subsection{A fixed invariant plane}
An admissible pair consists of linearly independent real unit vectors
$a_0,b_0\in\R^3$ with $m_0(a_0,b_0)\ne0$. In the illustrations we use
\begin{equation}\label{axes}
 a_0=(1,1,1)^{\mathsf T}/\sqrt3,\qquad
 b_0=(1,-1,1)^{\mathsf T}/\sqrt3,\qquad
 Z(r)=\binom{\sqrt r\,a_0}{b_0/\sqrt r}.
\end{equation}
For any admissible pair, put $(\ell_+,\ell_-)=\ell_{(a_0,b_0)}$, so
$\ell_+a_0=\ell_-b_0=2$. Substitution of $Z(r)$ into the complexification
of~\eqref{cofactor} gives a matrix independent of the choice of $\sqrt r$,
\begin{equation}\label{Hblock}
 H(r):=H_0(Z(r))=
 \begin{pmatrix}
 I_3+a_0\ell_+&r a_0\ell_-\\
 -r^{-1}b_0\ell_+&-I_3-b_0\ell_-
 \end{pmatrix},\qquad r\in\cc .
\end{equation}

\nextleaf
\subsection{Invariant subspaces and strict spectral alignment}
Let $e_+=(a_0,0)$ and $e_-=(0,b_0)$ denote block vectors. The plane
$E=\operatorname{span}_{\C}\{e_+,e_-\}$ and its algebraic complement
$E_0=\ker\ell_+\oplus\ker\ell_-$ are invariant for all $r$. In fact
\begin{equation}\label{plane}
 H|_E=\begin{pmatrix}3&2r\\-2/r&-3\end{pmatrix},\qquad
 H^2|_E=5I_2,\qquad H|_{E_0}=S|_{E_0}.
\end{equation}
This splitting need not be orthogonal. It gives $\det H=-5$ with the
sign convention~\eqref{cofactor}. In particular the determinant and
the spectrum of $H$ are independent of $r$.

\begin{defn}\label{lift}
For fixed admissible block directions, a \emph{holomorphic lift} on a
connected open set consists of a local holomorphic coordinate $t$ and nowhere
vanishing holomorphic functions $r,p,q$ satisfying
\begin{equation}\label{evolution}
 w=pe_++qe_-,\qquad q/p=G,\qquad 2pq\,\dd t=F\,\dd\xi,\qquad w_t=H(r)w .
\end{equation}
The lift is \emph{strictly aligned} if $w$ is a common eigenvector
of $H_t=\dd H(r(t))/\dd t$ and $H^2$ with both eigenvalues nonzero
at every point. Their sum $\kappa$ is the \emph{acceleration multiplier},
so $w_{tt}=H_t w+H^2w=\kappa w$.
\end{defn}

In the spinor representation~\cite{KS}, substitution of $G=q/p$ and
$\dd h=2pq\,\dd t$ in~\eqref{data} gives
\begin{equation}\label{spin}
 \Phi\,\dd\xi=(p^2-q^2,\ii(p^2+q^2),2pq)\,\dd t.
\end{equation}
Thus $Z(r)$ is the argument of the cofactor Jacobian, while the
coefficients of $w$ determine the differential of the immersion.
Formula~\eqref{spin} is invariant under $w\mapsto-w$.

\begin{illustration}
\includegraphics[width=\linewidth]{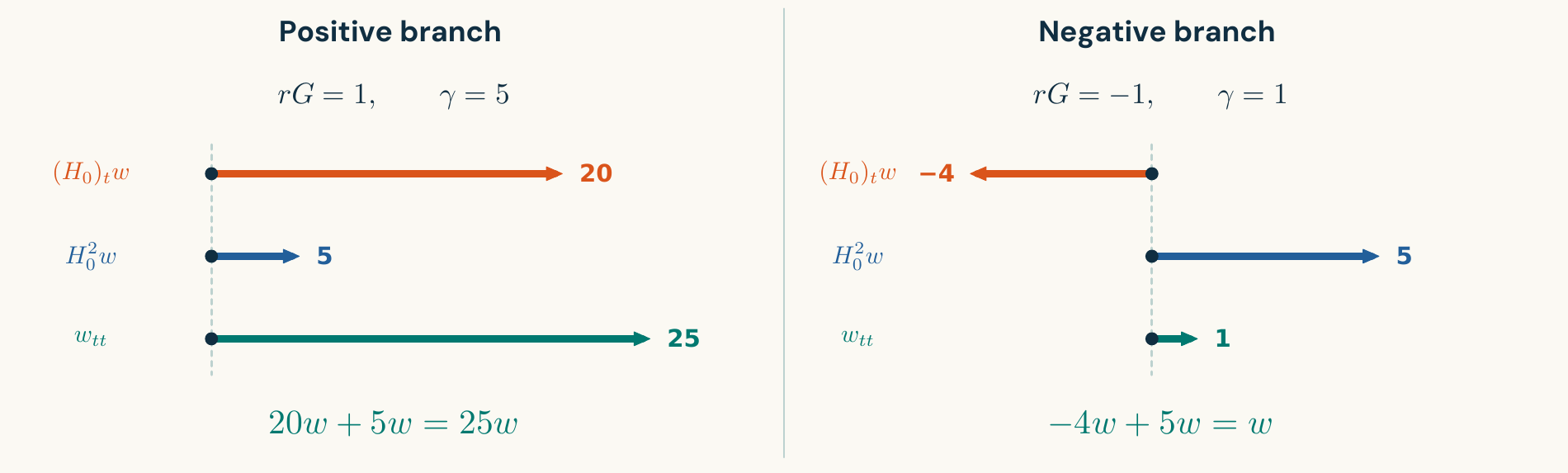}\par
\legendrow{\legline{lineorange}{Derivative term $(H_0)_t w$}\qquad\legline{lineblue}{Quadratic term $H_0^2 w$}\qquad\legline{lineteal}{Acceleration $w_{tt}$}}
\captionof{figure}{The summands of $w_{tt}=H_t w+H^2w$ on the two aligned branches. Each positive axis points along $w$. The right panel exhibits the negative eigenvalue $-4$ of $H_t$. The scales differ between panels.}\label{fig:acceleration}
\end{illustration}

\begin{prop}\label{strict}
Strict alignment forces $rG=\epsilon\in\{1,-1\}$ and $F$ constant.
The acceleration multiplier in $w_{tt}=\kappa w$ is $25$ or $1$.
\end{prop}
\begin{proof}
Put $\zeta=rG$. The componentwise ratios of $H_tw$ to $w$ in the basis
$(e_+,e_-)$ are $2(r_t/r)\zeta$ and $2(r_t/r)/\zeta$.
A common nonzero value forces $\zeta^2=1$, hence $\zeta=\epsilon$
by connectedness. Set $\gamma=3+2\epsilon$. The evolution gives
$p_t=\gamma p$, $q_t=-\gamma q$, whence $\xi_t=-2\gamma$ and
$F=-pq/\gamma$ is constant. Now $r_t/r=2\gamma$, so $H_t w=4\epsilon\gamma w$
and $\kappa=5+4\epsilon\gamma=\gamma^2$.
\end{proof}

\nextleaf
\section{The infinitesimal generator of the unitary action}\label{sec:generator}
\subsection{The prescribed spinor field and the energy identity}
For each admissible $F$ we impose the identities $rG=\epsilon$ and
$\xi_t=-2\gamma$ from Proposition~\ref{strict} without assuming the
evolution equation. For $\epsilon=\pm1$ and $\gamma=3+2\epsilon$ let
\begin{equation}\label{trial}
 t=-\frac{\xi}{2\gamma},\qquad r=\epsilon e^{-\xi},\qquad
 w=\sqrt{-\gamma F}\,\big(e^{-\xi/2}e_++e^{\xi/2}e_-\big).
\end{equation}
The square root exists by simple connectivity. The ratio and product
conditions in~\eqref{evolution} hold identically. For smooth fields with
the same monodromy as $w$, define
\[
  (\U_\theta b)(x,y)=e^{\ii\theta S/2}b(x,y+\theta),\qquad
  \A b=\left.\frac{\dd}{\dd\theta}\right|_{\theta=0}\U_\theta b
      =\partial_y b+\tfrac{\ii}{2}Sb .
\]
Section~\ref{sec:parity} specifies the domain of this infinitesimal generator.

\begin{thm}[Energy identity for the infinitesimal generator]\label{generator}
For the field~\eqref{trial} and $H=H_0(Z(r))$,
\begin{equation}\label{residual}
 w_t-Hw=2\ii\gamma\A w=-\gamma f w,\qquad
 \A w=\tfrac{\ii}{2}f w .
\end{equation}
For either choice of $\epsilon$ the energy excess satisfies
\begin{equation}\label{numberone}
 \boxed{\displaystyle
 \E-4\pi ma=\int_D\frac{\nm{\A w}^2}{\nm w^2}\da
 =\frac14\int_D\frac{\nm{w_t-Hw}^2}{\nm{Hw}^2}\da .}
\end{equation}
\end{thm}

\begin{illustration}
\includegraphics[width=\linewidth]{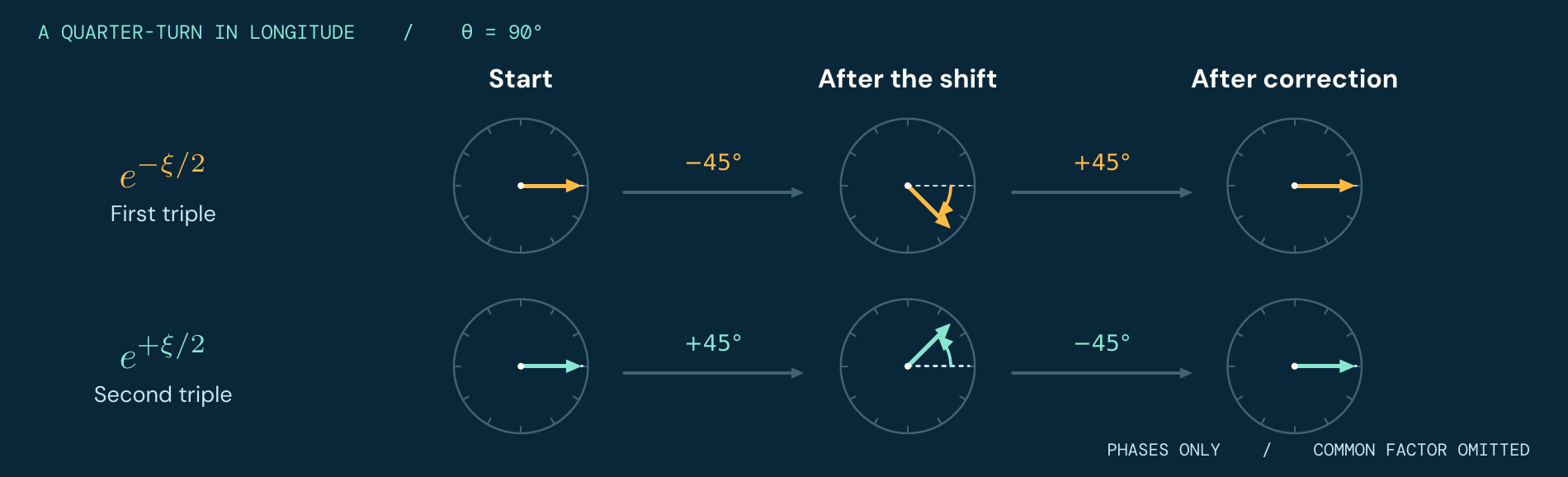}\par
\legendrow{\legline{linegold}{First block $e^{-\xi/2}$}\qquad\legline{phasemint}{Second block $e^{\xi/2}$}}
\captionof{figure}{The shift $\theta=\pi/2$ induces opposite phases in the two exponential factors of~\eqref{trial}. The block rotation cancels these phases, leaving only the variation of $\sqrt{-\gamma F}$.}\label{fig:generator}
\end{illustration}

\begin{proof}
By~\eqref{plane} and~\eqref{trial}, using holomorphy in the last equality,
\[
 Hw=\gamma Sw,\qquad w_\xi=\tfrac12(fI_6-S)w,\qquad
 w_t=-2\gamma w_\xi,\qquad w_y=\ii w_\xi .
\]
Substitution proves~\eqref{residual}. The Hermitian norm satisfies
$\nm{Hw}=\gamma\nm w$, so~\eqref{split} gives~\eqref{numberone}.
\end{proof}

Thus $w_t=Hw$ if and only if $w\in\ker\A$. Since
$\frac{\dd}{\dd\theta}\U_\theta w=\U_\theta\A w$, this is equivalent to
$\U_\theta w=w$ for all $\theta$. Multiplication of $F$ by a nonzero
constant leaves both quotients in~\eqref{numberone} invariant.

\nextleaf
\begingroup
\setlength{\parskip}{0pt}
\setlength{\abovedisplayskip}{4pt plus 1pt minus 1.5pt}
\setlength{\belowdisplayskip}{4pt plus 1pt minus 1.5pt}
\subsection{The common eigenvector condition and the evolution equation}
For every field~\eqref{trial}, $rG=\epsilon$ and $r_t/r=2\gamma$ imply
\[
 H_t w=4\epsilon\gamma w,\qquad H^2 w=5w.
\]
Thus the eigenvector relations hold for every $F$, whereas the
evolution holds identically precisely for constant $F$. Both signs
then yield strictly aligned lifts. Conversely, local strict alignment
forces $F$ to be constant globally by Proposition~\ref{strict} and
the identity theorem.

\begin{illustration}[7.5pt]
\includegraphics[width=\linewidth]{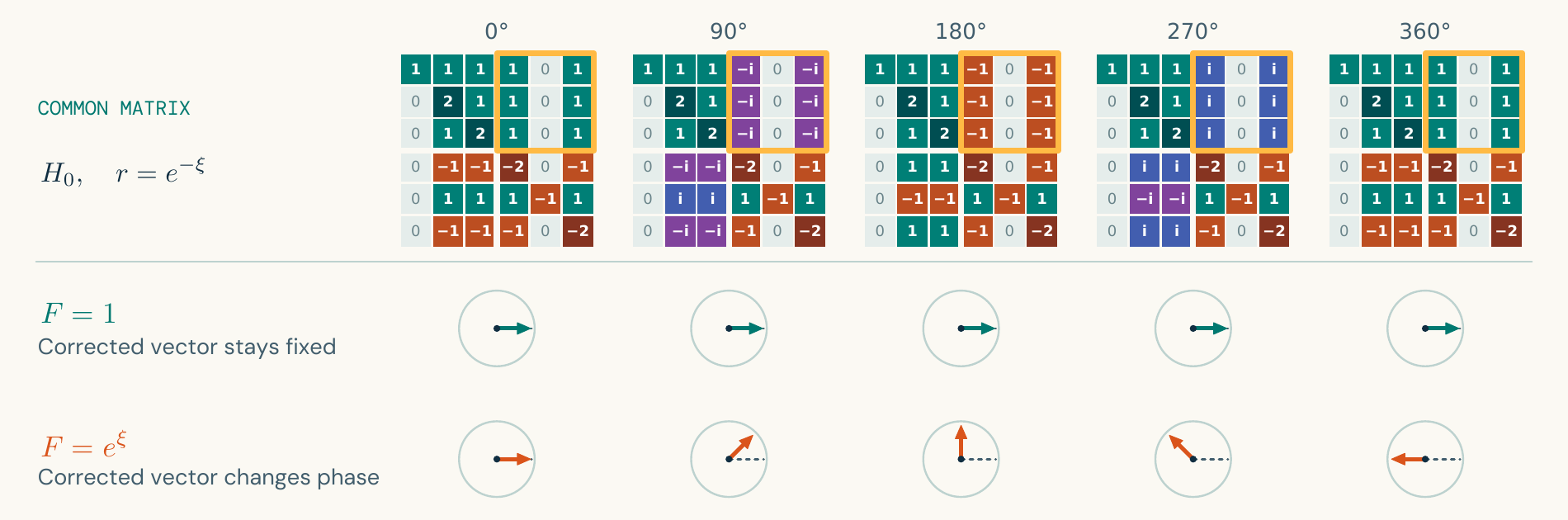}\par
\arraykey
\captionof{figure}{At $x=0$ both fields have $r=e^{-\xi}$. The arrows represent the phase of $\U_\theta w$ relative to $w$, constant for $F=1$ and equal to $\theta/2$ for $F=e^\xi$.}\label{fig:trial}
\end{illustration}

With $C_\theta=e^{\ii\theta S/2}$ the block formula~\eqref{Hblock}
gives $C_\theta H(r(\xi+\ii\theta))C_\theta^{-1}=H(r(\xi))$,
whereas the action on the field is
\begin{equation}\label{quotient}
 \U_\theta w=\frac{\sqrt{-\gamma F(\xi+\ii\theta)}}{\sqrt{-\gamma F(\xi)}}w .
\end{equation}
The matrix identity is independent of $F$. Substituting an arbitrary lift
for~\eqref{trial} in~\eqref{numberone} would give zero residual by definition.

\begin{illustration}[7.5pt]
\includegraphics[width=\linewidth]{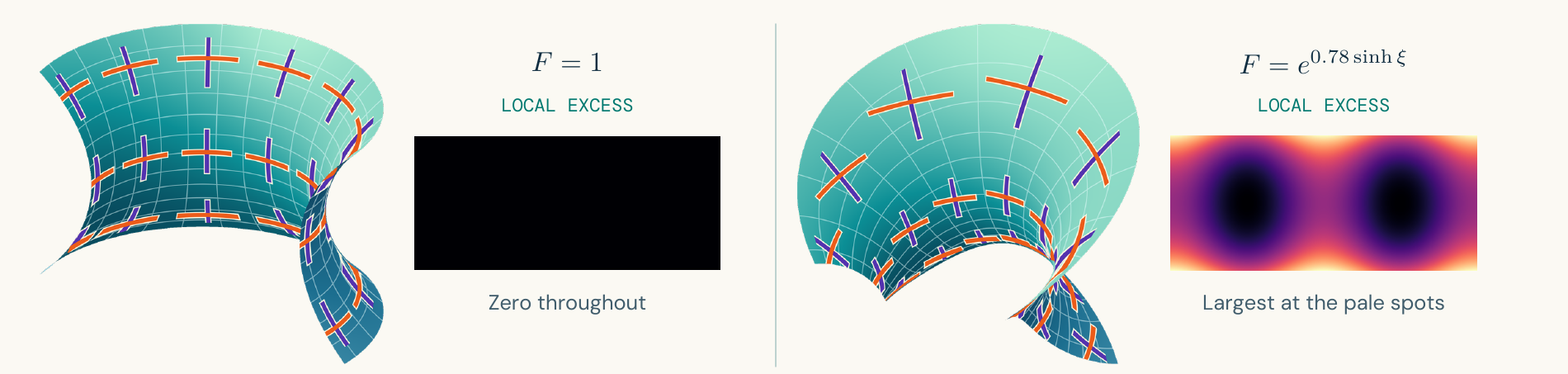}\par
\principalkey
\legendrow{\textbf{Excess density}\enspace $\nm{\A w}^2/\nm w^2$\qquad $0$\enspace\raisebox{.2pt}{\densityscale}\enspace $\tfrac{0.78^2}{4}\cosh^2 1\simeq0.362$}
\captionof{figure}{Both immersions have zero winding and $K=k_+k_-<0$. The crosses indicate the two principal directions. The maps show $|f|^2/4$ on $[-1,1]\times[0,2\pi]$, with $y$ horizontal. For $F=\exp(0.78\sinh\xi)$ the density is $0.78^2(\sinh^2x+\cos^2y)/4$.}\label{fig:excess}
\end{illustration}

\noindent In the second example of Figure~\ref{fig:excess}, $f$ vanishes
only at $(0,\pi/2)$ and $(0,3\pi/2)$ modulo $2\pi$. Neither point
has a neighborhood admitting a strictly aligned lift.

\par\endgroup

\nextleaf
\subsection{Monodromy and the domain of the infinitesimal generator}\label{sec:parity}
The square root in~\eqref{trial} acquires the factor $(-1)^n$ over
a period and both exponentials acquire $(-1)^m$. Hence
\begin{equation}\label{parity}
 w(x,y+T)=(-1)^{m+n}w(x,y),\qquad \U_T w=(-1)^n w .
\end{equation}
Put $\sigma=(-1)^{m+n}$ and extend each $b\in L^2(D,\C^6)$ by
$b(x,y+T)=\sigma b(x,y)$. Then $(\U_\theta)_{\theta\in\R}$ is a
strongly continuous one-parameter unitary group. Its skew-adjoint
infinitesimal generator $\A$ has domain
\[
 \operatorname{Dom}(\A)=
 \{b\in L^2((-a,a),H^1((0,T),\C^6))\ \mid b(\cdot,T)=\sigma b(\cdot,0)\},
\]
with equality of traces in $L^2$. Indeed, let $\delta\in\{0,1/2\}$
satisfy $e^{2\pi\ii\delta}=\sigma$. On the angular Fourier mode
$e^{\ii(j+\delta)y/m}$ in the $s$-eigenspace of $S$, the action
is multiplication by $e^{\ii\theta\lambda_{j,s}}$, where
$\lambda_{j,s}=(j+\delta)/m+s/2$, $j\in\Z$. This proves the group
law, unitarity and, by dominated convergence, strong continuity.
A strong derivative at zero must have coefficients $\ii\lambda_{j,s}b_{j,s}$.
By Parseval's identity their square summability is equivalent to
the stated Sobolev condition with the prescribed traces. Conversely,
$|e^{\ii\theta\lambda}-1|\le|\theta\lambda|$ gives convergence of
the difference quotients on this domain. The resulting imaginary
diagonal multiplier is skew-adjoint.

The action descends to $\R/T\Z$ for even $n$ and to its double cover
$\R/(2T)\Z$ for odd $n$. Modulo sign it always descends to $\R/T\Z$.

\begin{cor}[Characterization at prescribed winding]\label{charw}
In winding class $n$,
\begin{equation}\label{windgenerator}
 E_n=\int_D\frac{\nm{(\A-\ii\alpha I_6/2)w}^2}{\nm w^2}\da .
\end{equation}
The minimum in that class occurs precisely when
$\U_\theta w=e^{\ii n\theta/(2m)}w$ for every $\theta$.
\end{cor}
\begin{proof}
Equation~\eqref{residual} makes the integrand $|f-\alpha|^2/4$.
When the integral vanishes, $F=Ce^{\alpha\xi}$ and~\eqref{quotient}
gives the character, whose derivative at zero proves the converse.
\end{proof}

For a constrained minimizer, translation by $\theta$ multiplies $p,q$
in~\eqref{trial} by $e^{\ii(\alpha-1)\theta/2}$ and
$e^{\ii(\alpha+1)\theta/2}$, respectively. The character
$e^{\ii\alpha\theta}$ of the differential is the square of the
character $e^{\ii\alpha\theta/2}$ of the spinor, by~\eqref{spin}.

\subsection{The relative phase under finite rotations}
For the Hermitian product, conjugate-linear in its first variable, define
\begin{equation}\label{overlap}
 z_\theta=\frac{\langle w,\U_\theta w\rangle}
                  {\nm w\,\nm{\U_\theta w}},\qquad U=F/|F|.
\end{equation}
By~\eqref{quotient}, $w$ and $\U_\theta w$ are complex proportional.
Consequently $|z_\theta|=1$ and
\begin{equation}\label{squarephase}
 z_\theta=e^{\ii(v(x,y+\theta)-v(x,y))/2},\qquad
 z_\theta^2=U(x,y+\theta)\overline{U(x,y)} .
\end{equation}
By~\eqref{phase}, $\arg z_\theta$ modulo $\pi$ is the oriented angle
from $[R_\theta P(x,y)]$ to $[P(x,y+\theta)]$. The quantity
$(\Im z_\theta)^2$ is independent of the sign of either representative
and descends to the cylinder. Although the complex lines spanned by
$w$ and $\U_\theta w$ coincide, this relative phase determines the
discrepancy of the two real principal lines in Section~\ref{sec:finite}.

\nextleaf
\section{Classification of the rotational weights}\label{sec:weights}
\subsection{Reconstruction from a scalar identity}
We now classify the holomorphic lifts of a prescribed immersion, allowing
both the coordinate $t$ and the function $r$ in~\eqref{evolution}
to vary. Define
\[
 \zeta=rG,\qquad L=3+\zeta+\zeta^{-1},\qquad
 \Delta=\zeta-\zeta^{-1}.
\]
\begin{prop}[Factorization and reconstruction]\label{reconstruction}
Every holomorphic lift has $L\ne0$ and satisfies
\begin{equation}\label{factor}
 \boxed{\displaystyle\frac{F'}{F}
  =\frac{\Delta}{L}\left(-\frac{r'}r-2\right).}
\end{equation}
Conversely, if $F,r$ are holomorphic and nonvanishing, $L\ne0$ and
\eqref{factor} holds, a holomorphic lift exists locally and is given by
\begin{equation}\label{rebuild}
 \dd t=-\frac{\dd\xi}{2L},\qquad p^2=-\frac{LF}{G},\qquad q=Gp .
\end{equation}
\end{prop}

\begin{illustration}
\includegraphics[width=\linewidth]{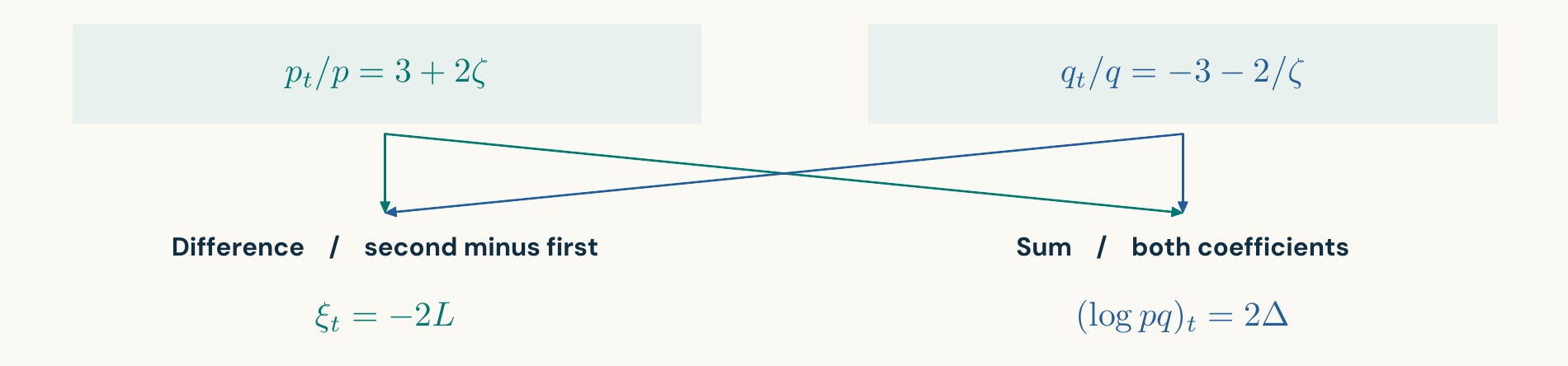}\par
\legendrow{\legline{lineteal}{First logarithmic derivative $p_t/p$}\qquad\legline{lineblue}{Second logarithmic derivative $q_t/q$}}
\captionof{figure}{Subtracting the two logarithmic derivatives yields the equation for $q/p=G$. Their sum determines the logarithmic derivative of $pq$, where $2pq\,\dd t=\dd h$.}\label{fig:evolution}
\end{illustration}

\begin{proof}
By~\eqref{plane}, $p_t/p=3+2\zeta$ and $q_t/q=-3-2/\zeta$.
Since $q/p=e^\xi$, their difference gives
$\xi_t=-2L$ and their sum gives $(\log pq)_t=2\Delta$.
Both $t$ and $\xi$ are coordinates, so $L\ne0$. Using
$2pq=F\xi_t$ we find $pq=-LF$, whence
\[
 -\frac{\Delta}{L}=(\log pq)'=\frac{L'}{L}+f,\qquad
 L'=\Delta\frac{\zeta'}{\zeta}=\Delta\left(1+\frac{r'}{r}\right).
\]
This proves~\eqref{factor} without dividing by $\Delta$.

Conversely, a local primitive and either square root
in~\eqref{rebuild} yield $(\log(q/p))_t=-2L$ and, by~\eqref{factor},
$(\log pq)_t=2\Delta$. Solving for $p_t/p$ and $q_t/q$ gives both
components of the evolution, including at the zeros of $\Delta$.
\end{proof}

\begin{cor}\label{existence}
Every admissible $F$ admits a holomorphic lift near every point.
\end{cor}
\begin{proof}
For the initial condition $\zeta(\xi_0)=2$, both $L$ and $\Delta$
are nonzero near the initial value. The holomorphic ordinary
differential equation
$\zeta'=-\zeta(1+fL/\Delta)$ has a local solution there.
Set $r=\zeta e^{-\xi}$ and apply Proposition~\ref{reconstruction}.
\end{proof}
\nextleaf
\subsection{Doubling of the rotational weight at the absolute minimum}
When $F$ is constant the holomorphic product in~\eqref{factor} vanishes
identically. The identity theorem implies that either $\Delta\equiv0$,
in which case $r=\pm e^{-\xi}$, or $r'/r=-2$ throughout the connected
domain, in which case $r=d e^{-2\xi}$ for $d\in\cc$. Both cases give lifts
by~\eqref{rebuild} wherever $L\ne0$. Isolated zeros of $\Delta$
on the second branch do not affect this dichotomy.

\begin{defn}[Rotational weight]\label{weight}
We say that a lift has \emph{weight $k$} for $k\in\Z$ if
\begin{equation}\label{action}
 H(\xi+\ii\theta)=U_k(\theta)H(\xi)U_k(\theta)^{-1},
 \qquad U_k(\theta)=\diag(e^{-\ii k\theta}I_3,I_3)
\end{equation}
for every sufficiently small shift within the coordinate domain.
Here $H(\xi)$ denotes $H(r(\xi))$.
\end{defn}

\begin{illustration}
\includegraphics[width=\linewidth]{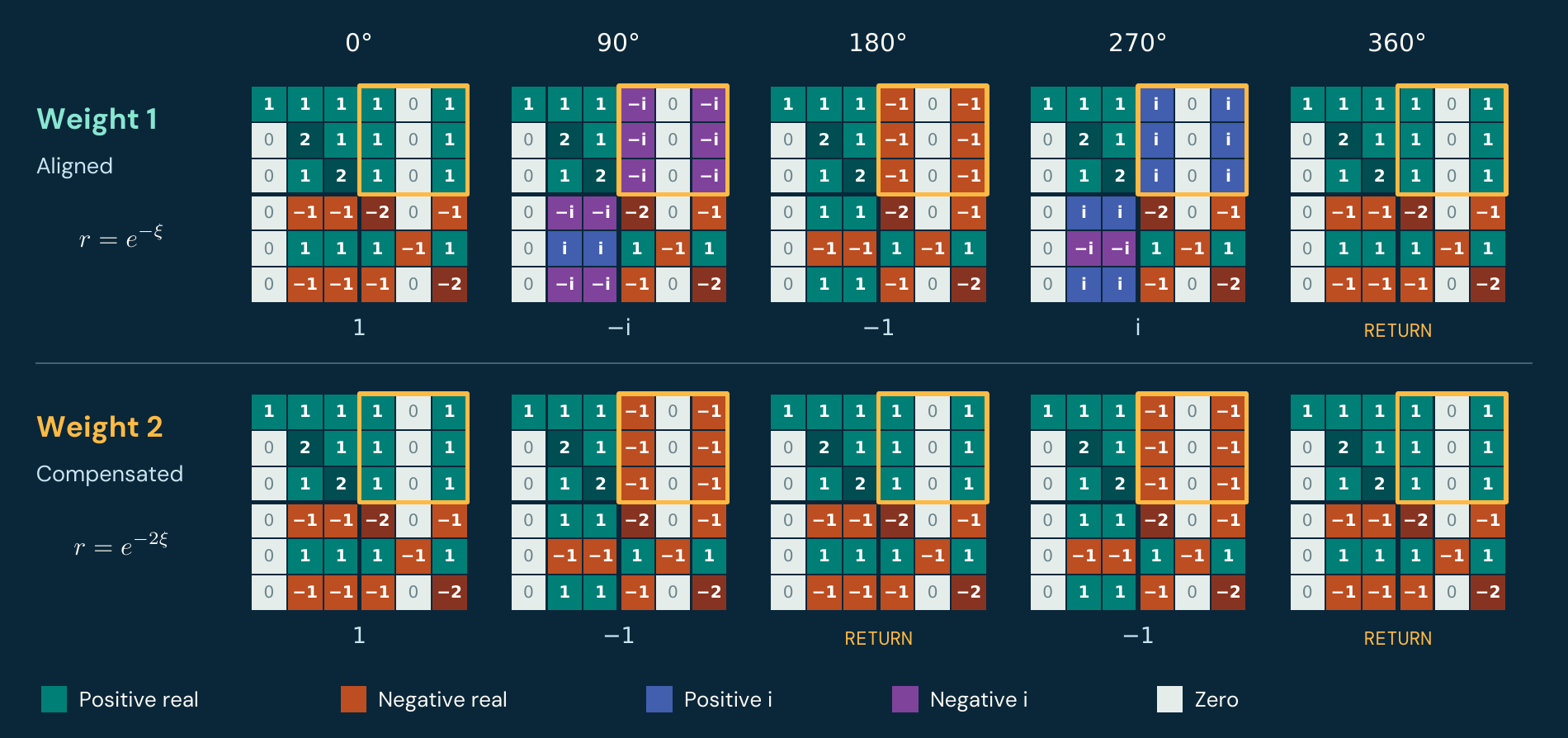}\par
\captionof{figure}{The matrices $H_0$ for $F=1$ and $x=0$, with block directions~\eqref{axes}. The gold outline marks the upper right block. At $180^\circ$ the weight-two matrix returns to its initial value, while both off-diagonal blocks of the weight-one matrix change sign. Both matrices have period $360^\circ$.}\label{fig:weights}
\end{illustration}

The infinitesimal generator of conjugation by $U_k(\theta)$ is
$M\mapsto-\ii k[S,M]/2$. Since $\partial_y H=\ii H_\xi$ and the
upper right block in~\eqref{Hblock} is nonzero, differentiation of
\eqref{action} and integration of the resulting equation give
\begin{equation}\label{testk}
 \eqref{action}\ \Longleftrightarrow\
 H_\xi=-\tfrac{k}{2}[S,H]\ \Longleftrightarrow\
 -r'/r=k\ \Longleftrightarrow\ r=d e^{-k\xi}.
\end{equation}
For $k=1,2$ the least positive angular period of the matrix is $2\pi/k$.
The kernel of the conjugation action has order $k$ on $\R/(2\pi)\Z$
and $km$ on $\R/T\Z$. The matrix action extends across points where
$t$ fails to be a regular coordinate.

The convention in~\eqref{action} assigns the character
$e^{-\ii k\theta}$ to the upper right block. The weight $k$ is distinct
from the winding number $n$ of $F$ and from the character of the
spinor in Corollary~\ref{charw}.

\nextleaf
\subsection{Recovery of the signed weight and the converse implications}
Although $H$ is isospectral along a holomorphic lift, its derivative
with respect to $\xi$ determines the absolute weight. To recover the
sign as well, define
\begin{equation}\label{signed}
 \J=-\tfrac18\tr(SHH_\xi).
\end{equation}
\begin{prop}\label{spectral}
On any holomorphic path with $r\ne0$ and the block directions fixed,
\[
 \J=-r'/r,\qquad H_\xi^2=\J^2(H^2-I_6).
\]
On a weight-$k$ path the spectrum of $H_\xi$, counted with multiplicity,
is $\{2k,-2k,0,0,0,0\}$.
\end{prop}
\begin{proof}
Set $j=-r'/r$. The derivative vanishes on $E_0$ and on $E$ has matrix
$\left(\begin{smallmatrix}0&-2jr\\-2j/r&0\end{smallmatrix}\right)$.
The diagonal of $HH_\xi|_E$ is $(-4j,4j)$, so $\J=j$.
Squaring the derivative gives $4j^2I_2$ on $E$ and zero on $E_0$.
The conclusion follows from~\eqref{plane} and~\eqref{testk}.
\end{proof}

\begin{illustration}
\includegraphics[width=\linewidth]{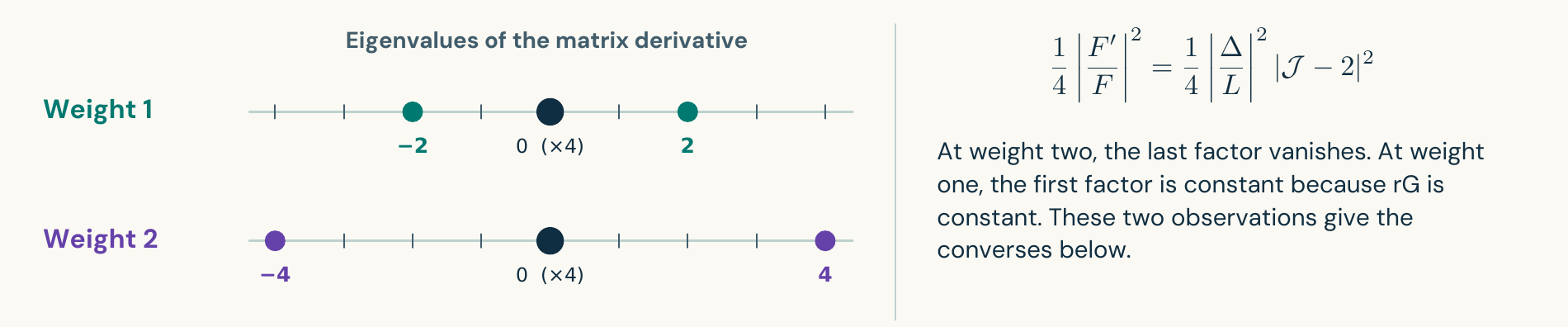}\par
\legendrow{\legdot{lineteal}{Weight one}\qquad\legdot{lineviolet}{Weight two}\qquad\legdot{navy}{Zero eigenvalue of multiplicity four}}
\captionof{figure}{The nonzero eigenvalues of $H_\xi$ are $\pm2$ at weight one and $\pm4$ at weight two. The density identity holds along solutions of~\eqref{evolution}. The derivative $H_t=-2LH_\xi$ generally has a different spectrum.}\label{fig:spectrum}
\end{illustration}

\begin{proof}[Completion of the proof of Theorem~\ref{B}]
By~\eqref{factor}, weight two implies $f=0$. Conversely, for $F=C$,
choose $r=d e^{-2\xi}$ with $L\ne0$ near the prescribed point
and apply~\eqref{rebuild}. For weight one, $r=c e^{-\xi}$ gives
$\zeta=c$, so $f=-\Delta(c)/L(c)$ is constant. By analytic continuation
and~\eqref{mean}, $f=\alpha$ globally.

Conversely, let $F=Ce^{\alpha\xi}$. The equation
$\Delta(c)+\alpha L(c)=0$ reduces to
\begin{equation}\label{quadratic}
 (1+\alpha)c^2+3\alpha c+\alpha-1=0 .
\end{equation}
Its discriminant is $4+5\alpha^2$. For $\alpha=1,-1$ take
$c=-3/2,-2/3$, respectively. Otherwise both roots are nonzero.
No such root gives $L(c)=0$, since $\Delta$ vanishes only at $\pm1$
where $L$ takes the values $5,1$. Proposition~\ref{reconstruction} thus applies.
Strict alignment on this branch means $c=\pm1$, equivalently $\alpha=0$.
Together with the factorization for constant $F$, this proves the theorem.
\end{proof}

\begin{rem}[Ambiguity of the unordered spectrum]
The unordered spectrum does not distinguish $k=2$ from $k=-2$.
For the latter, take $r=d e^{2\xi}$ with real
$d>e^{3a}(3+\sqrt5)/2$. Then $\zeta=d e^{3\xi}$, $L'=3\Delta$, and
$F=L^{-4/3}$ satisfies~\eqref{factor}. A periodic branch exists since
$L=\zeta(1-\zeta_+/\zeta)(1-\zeta_-/\zeta)$, with $\zeta_\pm$ the roots
of $\zeta^2+3\zeta+1=0$. Each parenthesis has a periodic logarithm,
and $\zeta^{-4/3}=d^{-4/3}e^{-4\xi}$. This $F$ is nonconstant.
The signed trace~\eqref{signed} distinguishes the two cases.
\end{rem}

\nextleaf
\subsection{The Hermitian angle on the weight-two branch}
For each holomorphic lift, Proposition~\ref{reconstruction} and
\eqref{signed} give the pointwise identity
\begin{equation}\label{product}
 \tfrac14|f|^2
  =\tfrac14\left|\frac{\Delta}{L}\right|^2|\J-2|^2.
\end{equation}
On the branch $\J=2$ the second factor vanishes identically, even
where $\Delta\ne0$. In Figures~\ref{fig:weights} and~\ref{fig:angles},
\emph{compensated} denotes precisely this vanishing of the second
factor in~\eqref{product}. Since $H^2w=5w$, the orthogonal projections
of $H_t w$ and $w_{tt}$ onto $w^\perp$ coincide.

\begin{illustration}
\includegraphics[width=\linewidth]{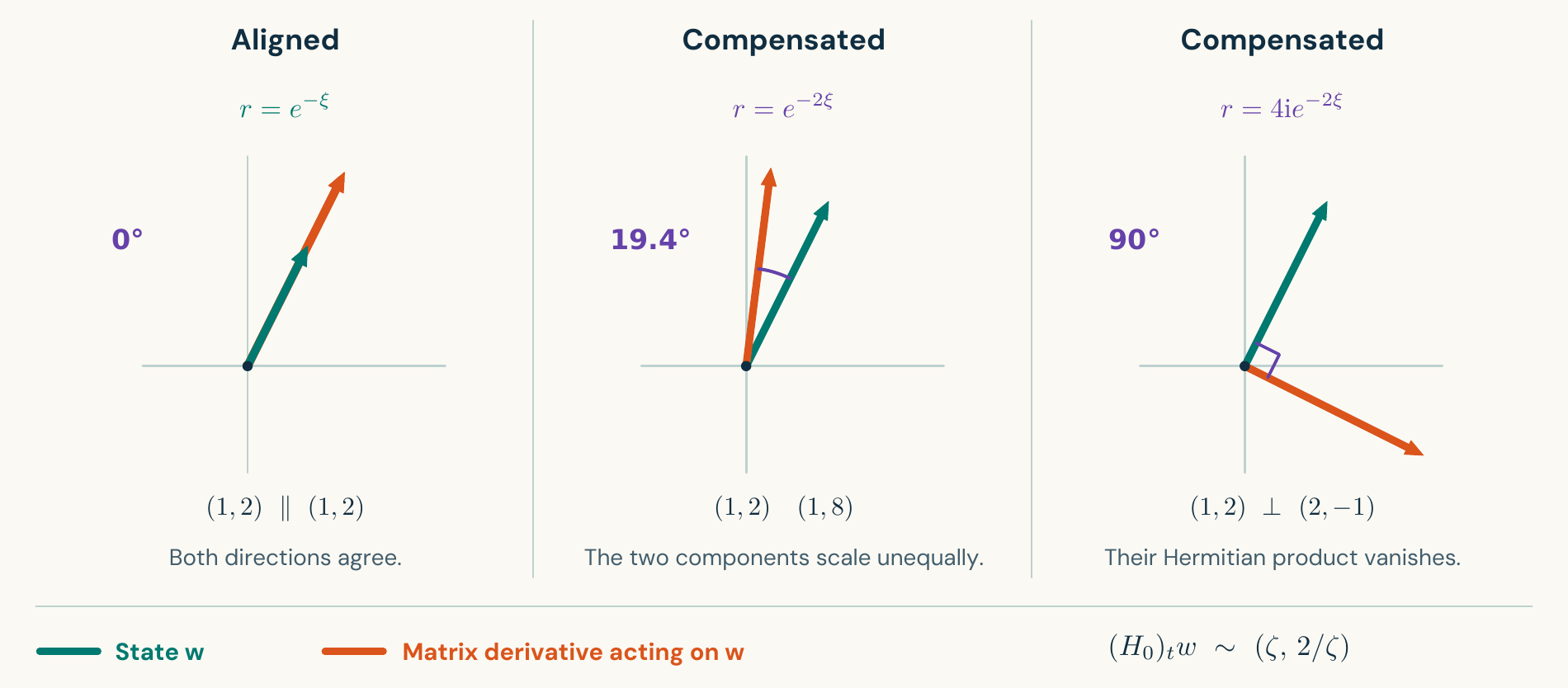}\par
\captionof{figure}{Three holomorphic lifts of the catenoid at $G=2$. Each vector is represented up to a nonzero complex factor in the basis $(e_+,e_-)$. The middle angle is $\arctan(8)-\arctan(2)\simeq19.4^\circ$. The last pair is Hermitian orthogonal.}\label{fig:angles}
\end{illustration}

\begin{ex}[Range of the Hermitian angle]\label{orthogonal}
For $r=d e^{-2\xi}$ one has $r_t/r=4L$. Thus the ratios of the two
components of $H_t w$ to those of $w$ are $8L\zeta$ and $8L/\zeta$.
At $F=1$ and $G=2$, the vectors have directions $(1,2)$ and
$(\zeta,2/\zeta)$. For $d=1$ the ratios are $22$ and $88$.
For $d=4\ii$ we have $\zeta=2\ii$ and $L=3+3\ii/2$, and the second
direction is represented by $(2,-1)$. In general,
\[
 w^*H_t w=8L|p|^2\big(\zeta+|G|^2/\zeta\big).
\]
The Hermitian angle $\arccos(|w^*H_t w|/(\nm w\,\nm{H_t w}))$ assumes every
value in $[0,\pi/2]$ at this point. Indeed, for $\zeta$ on the segment
from $1$ to $2\ii$ choose $d=2\zeta$ in the corresponding lift.
The segment avoids zero and the two negative roots of $L$, so
the angle varies continuously, with endpoint values $0$ and $\pi/2$.
All the resulting local lifts have the same spectrum
$\{4,-4,0,0,0,0\}$ for $H_\xi$.
\end{ex}

For a fixed lift of weight two, substitution of $\zeta=d/G$ into
the orthogonality condition $\zeta^2=-|G|^2$ yields
\[
 x=\tfrac12\log|d|,\qquad
 y=\arg d-\tfrac{\pi}{2}\pmod\pi .
\]
Thus on the domain of a fixed lift the orthogonality locus is discrete,
whereas the excess density vanishes identically.

\nextleaf
\section{Orthogonal group actions and reciprocal scaling}\label{sec:reflection}
\subsection{Extension of the conjugation action to the orthogonal group}
Let $R_{12}$ exchange the first two spatial coordinates and define
$T_0(U,V_0)=(R_{12}V_0,R_{12}U)$. For the reflection identity we
assume $b_0=R_{12}a_0$. An admissible example is
$a_0=(1,2,1)^{\mathsf T}/\sqrt6$, with $b_0$ as prescribed.
This additional hypothesis is unnecessary for rotations and
fails for~\eqref{axes}.

\begin{prop}\label{reflect}
The transformations $M\mapsto U_k(\theta)MU_k(\theta)^{-1}$ and
$M\mapsto-T_0MT_0^{-1}$ define a linear action of $O(2)$ on $M_6(\C)$, with
\begin{equation}\label{inversion}
 H(1/r)=-T_0H(r)T_0^{-1}.
\end{equation}
For $k\ne0$, inversion exchanges the circular orbits in the parameter
plane of radii $|r|$ and $1/|r|$. On $|r|=1$ it acts by reflection.
\end{prop}
\begin{proof}
The identities $m_0\circ T_0=m_0$, $\ell_{T_0Z}T_0=\ell_Z$ and
$ST_0=-T_0S$ give $H_0(T_0Z)=-T_0H_0(Z)T_0^{-1}$.
For the paired directions $T_0Z(r)=Z(1/r)$ with compatible roots.
The signed involution squares to the identity and
$T_0U_k(\theta)T_0^{-1}=e^{-\ii k\theta}U_k(-\theta)$.
The scalar cancels in conjugation, giving the defining relations
of $SO(2)\rtimes C_2$. The assertion on radii follows from $r\mapsto1/r$.
\end{proof}

\begin{illustration}
\includegraphics[width=\linewidth]{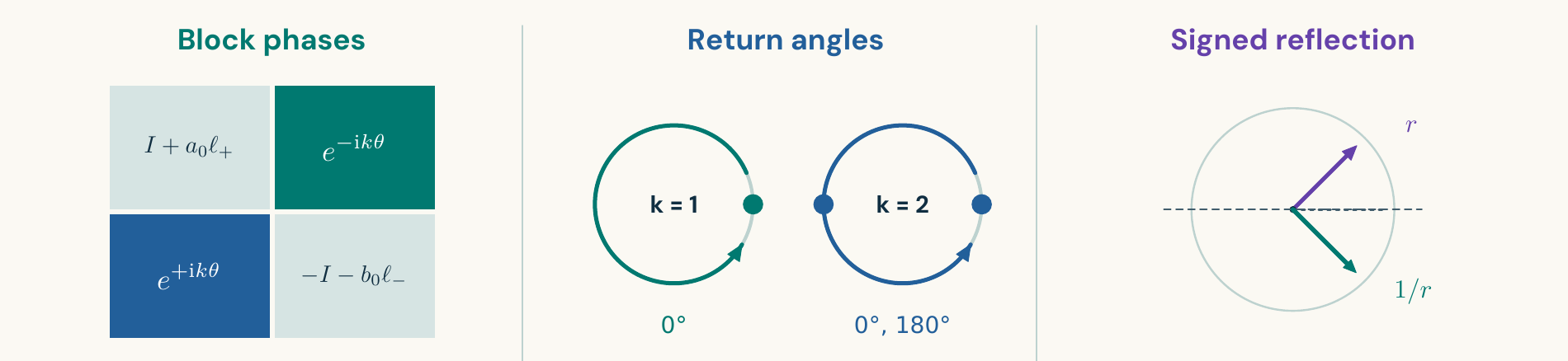}\par
\legendrow{\legdot{lineteal}{Phase $e^{-\ii k\theta}$}\quad\legdot{lineblue}{Phase $e^{\ii k\theta}$}\qquad\legline{lineviolet}{$r$}\quad\legline{lineteal}{$1/r$}}
\captionof{figure}{The off-diagonal blocks acquire opposite phases. Dots mark the kernel of the action on the angular circle. For $r=e^{-\ii k y}$, inversion corresponds to $y\mapsto-y$.}\label{fig:reflection}
\end{illustration}

The real translation of $\xi$ induces reciprocal scaling.
Conjugation by $D_s=\diag(e^s I_3,e^{-s}I_3)$ commutes with the
rotations and replaces $r$ by $e^{2s}r$. Consequently
\begin{equation}\label{scaling}
 H(\xi+h_0+\ii\theta)=D_{-kh_0/2}U_k(\theta)H(\xi)
 U_k(\theta)^{-1}D_{kh_0/2}
\end{equation}
on every path of weight $k$. The additional exchange symmetry of $m_0$
is used only in the reflection identity.

\begin{ex}[Fixed matrices and their preimages]
The parametrization~\eqref{Hblock} is injective, so the fixed matrices
of~\eqref{inversion} correspond precisely to $r=\pm1$.
For $x=0$ and $r=e^{-2\xi}$ their preimages modulo $2\pi$ are
$0,\pi/2,\pi,3\pi/2$. For $r=e^{-\xi}$ the preimages are $0,\pi$.
The twofold multiplicity in the first case is the order of the
kernel of the weight-two action.
\end{ex}

\nextleaf
\subsection{The shape operator and the tangent representation of the circle}
For an arbitrary $C^2$ immersion with local coordinates $x,y$
and oriented unit normal $N$, set
$Z_T=(X_x^{\mathsf T},X_y^{\mathsf T})^{\mathsf T}$ and
$H_T=H_0(Z_T)$ wherever $m_0(Z_T)\ne0$.

\begin{prop}[Recovery of the second fundamental form]\label{real}
In these coordinates,
\begin{equation}\label{recovery}
 \frac14
 \begin{pmatrix}N^{\mathsf T}&0\\0&-N^{\mathsf T}\end{pmatrix}
 \begin{pmatrix}(H_T)_x Z_T&(H_T)_y Z_T\end{pmatrix}
 =[\II]_{x,y}.
\end{equation}
Let $A_s=g^{-1}\II$ be expressed in an oriented orthonormal tangent
frame, and let $R^{(2)}_\theta$ denote planar rotation. The immersion
is minimal if and only if at every point
\begin{equation}\label{realrotation}
 A_s R^{(2)}_\theta=R^{(2)}_{-\theta}A_s
 \quad\text{for all }\theta .
\end{equation}
\end{prop}
\begin{proof}
With $\ell=\ell_{Z_T}$, homogeneity gives $\ell Z_T=4$. For $j=x,y$
the product rule yields
\[
 (H_T)_jZ_T=4S(Z_T)_j+SZ_T\,((\partial_j\ell)Z_T).
\]
The projection in~\eqref{recovery} annihilates the last term by tangency.
After division by four the remaining components are $\II_{xj}$ and $\II_{yj}$.
For the quarter-turn $J_2$ and any symmetric $2\times2$ matrix $A_s$,
$A_sJ_2+J_2A_s=(\tr A_s)J_2$. Since
$R^{(2)}_\theta=\cos\theta\,I_2+\sin\theta\,J_2$, condition
\eqref{realrotation} is equivalent to vanishing mean curvature.
\end{proof}

\begin{illustration}[6pt]
\includegraphics[width=\linewidth]{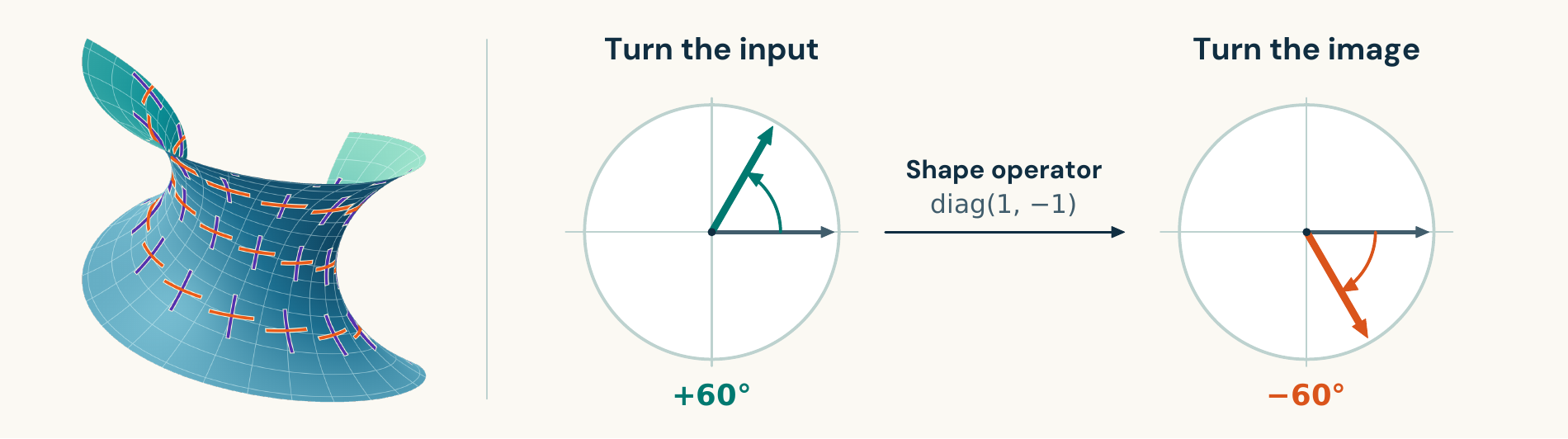}\par
\legendrow{\textbf{Surface}\quad\legline{positive}{$P$ \enspace Positive principal curvature $k_+>0$}\quad\legline{negative}{$Q$ \enspace Negative principal curvature $k_-<0$}}
\legendrow{\textbf{Tangent plane}\quad\legline{lineteal}{Input at $+60^\circ$}\qquad\legline{lineorange}{Reflected vector at $-60^\circ$}}
\captionof{figure}{The principal frame on the associate at $22^\circ$ and the normalized shape operator $A_s/\sqrt{-K}=\diag(1,-1)$ in this frame. Reflection conjugates each rotation to its inverse.}\label{fig:tangents}
\end{illustration}

In the coordinates of~\eqref{IIeq}, formula~\eqref{recovery} determines
$F=-\II_{xx}+\ii\II_{xy}$. On the catenoid and the helicoid one of
the two height derivatives vanishes, so $m_0(Z_T)=0$ in the axial
frame. At any prescribed point a generic proper rotation of the ambient
frame makes all four required components nonzero, hence nonzero on
a neighborhood. The second fundamental form is invariant under that
rotation, so its coefficients recover $F$ in the original coordinates.
The complex construction~\eqref{Hblock} is regular at both associates.

The pointwise stabilizer of a matrix should be distinguished from the
equivariance of a matrix field. For $U=(1,1,1)^{\mathsf T}$ and
$V_0=(1,0,1)^{\mathsf T}$, the lower row block of $\ell_Z$ is
$V_0^{\mathsf T}$. Equation~\eqref{cofactor} therefore implies that
$\diag(I_3,R)$ commutes with $H_0(Z)$ for every $R\in O(3)$ fixing
$V_0$. This subgroup is isomorphic to $O(2)$ and stabilizes $H_0(Z)$.
Equation~\eqref{action} relates matrices at distinct longitudes.

\nextleaf
\subsection{Regularity of the lift and examples of other weights}
The local existence statements of Theorem~\ref{B} imply global
conclusions about $F$ by analytic continuation. The obstruction to
regularity of the coordinate in~\eqref{rebuild} is
\[
 L=0\quad\Longleftrightarrow\quad
 \zeta=\frac{-3\pm\sqrt5}{2}.
\]
For $d=1$ on the weight-two branch, $\zeta=e^{-\xi}$. The two
exceptional latitudes are $x=\pm\operatorname{arcosh}(3/2)$, with
$y=\pi$ modulo $2\pi$. The matrix itself remains regular. Choosing
$|d|>e^a(3+\sqrt5)/2$ avoids both roots throughout the strip.
The primitive in~\eqref{rebuild} is then locally a coordinate, with
no assertion of global injectivity or descent to the quotient.

\begin{illustration}
\includegraphics[width=\linewidth]{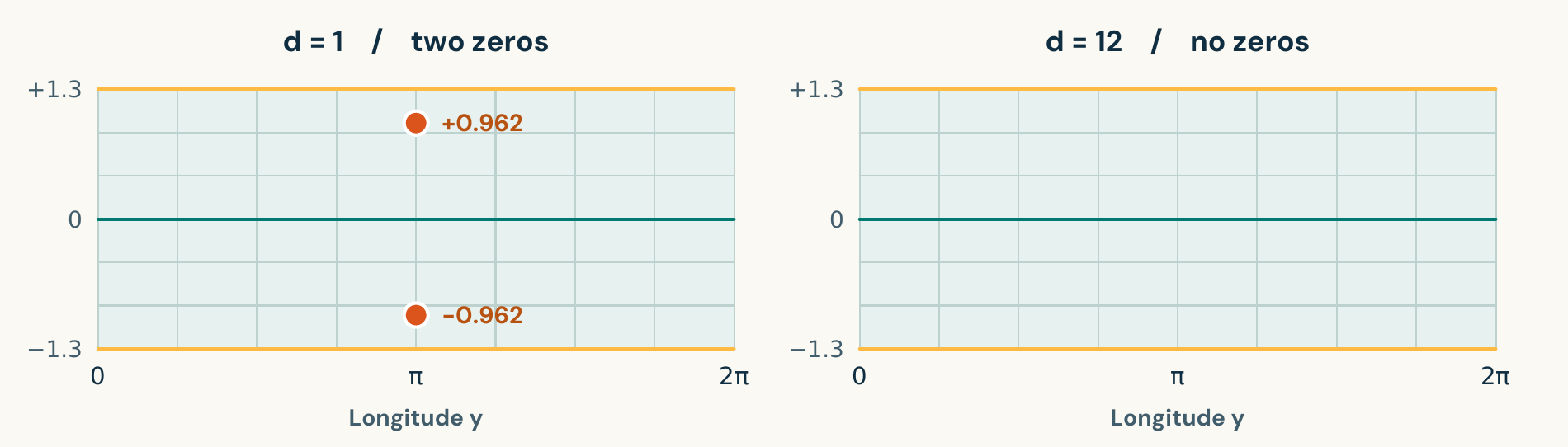}\par
\legendrow{\legline{linegold}{Band boundaries}\quad\legline{lineteal}{Equator $x=0$}\quad\legdot{lineorange}{Zeros of $L$}}
\captionof{figure}{For $a=1.3$ and $d=1$, the lifting formula is singular at two points with $y=\pi$. For $d=12$ both points lie outside the strip. The immersion remains regular in either case.}\label{fig:regularity}
\end{illustration}

\begin{ex}[Weight one with positive excess]
For $\zeta=c=2$, one has $\Delta/L=3/11$ and $F=e^{-3\xi/11}$
satisfies~\eqref{factor}. For $m=11$ this immersion minimizes $\E$
at winding $-3$ and admits a weight-one lift. Its excess above the
absolute minimum is $9\pi a/11$.
\end{ex}

\begin{ex}[A weight-three lift of a nonminimizing immersion]\label{higher}
Let $r=d e^{-3\xi}$ with $d>e^{2a}(3+\sqrt5)/2$ real.
Then $\zeta=d e^{-2\xi}$ and $L'=-2\Delta$. To define a periodic
branch of $F=L^{-1/2}$, factor
\[
 L=\zeta(1+3/\zeta+1/\zeta^2)
 =\zeta(1-\zeta_+/\zeta)(1-\zeta_-/\zeta),
 \qquad \zeta_\pm=(-3\pm\sqrt5)/2 .
\]
Each factor $1-\zeta_\pm/\zeta$ has a periodic holomorphic logarithm
given by its convergent power series on a neighborhood of the closed strip.
The first factor admits the periodic square root $\sqrt d\,e^{-\xi}$.
Hence $F$ is admissible and has winding $m$. Since
$f=-L'/(2L)=\Delta/L$, equation~\eqref{factor} yields a weight-three lift.
Nonconstancy of $f$ excludes minimality of $\E$ at fixed winding.
\end{ex}

\begin{rem}[Dependence on the cofactor weight]
For a polynomial $m_*$ homogeneous of degree two in each triple,
define $m_*^{-1}D_Z(m_*SZ)$ on $\{m_*\ne0\}$. Euler's identities give
$\ell_+a_0=\ell_-b_0=2$, and bihomogeneity implies the transformation
law of the two logarithmic derivatives in~\eqref{Hblock}.
The block reduction, weight classification and projection~\eqref{recovery}
therefore remain valid for admissible pairs. The proof of~\eqref{inversion}
also assumes invariance of $m_*$ under $T_0$. All these hypotheses
hold for the original polynomial $m_0$.
\end{rem}

\nextleaf
\section{A sharp estimate for finite rotations}\label{sec:finite}
\subsection{Angular discrepancy of the positive principal lines}
Let $\delta_\theta(x,y)\in[0,\pi/2]$ be the unoriented angle between
$[P(x,y+\theta)]$ and $[R_\theta P(x,y)]$. By~\eqref{normal} these
lines lie in the same vector plane $N(x,y+\theta)^\perp$. Both correspond
to the positive principal curvature at their respective base points.
Define
\begin{equation}\label{costfinite}
 \M_\theta=\int_D\sin^2\delta_\theta\da,\qquad
 \tau=\frac{\theta}{2m}.
\end{equation}
By the relative phase formula~\eqref{squarephase},
\begin{equation}\label{finiteidentity}
 \sin^2\delta_\theta=(\Im z_\theta)^2
 =\tfrac14|U(x,y+\theta)-U(x,y)|^2 .
\end{equation}
Both the spinor expression and the squared chord of the unit circle
are invariant under a change of sign of the principal vector.

\begin{illustration}[8pt]
\includegraphics[width=\linewidth]{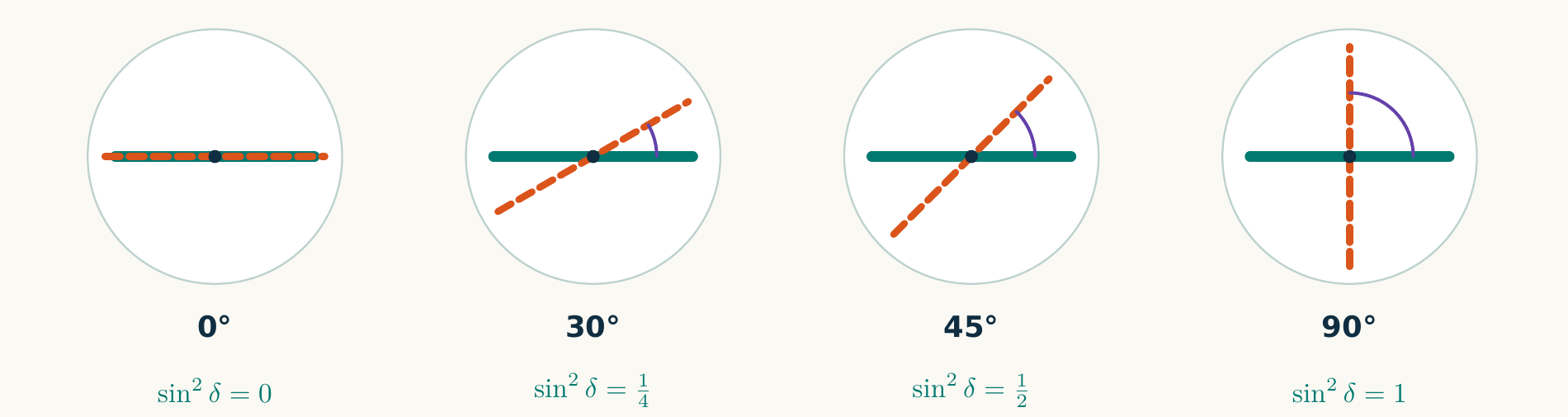}\par
\legendrow{\legline{lineteal}{Rotated line $[R_\theta P(x,y)]$}\qquad\legdash{lineorange}{Principal line $[P(x,y+\theta)]$}}
\captionof{figure}{The squared sine of the angle in $[0,\pi/2]$ between the lines is invariant under reversal of either representative.}\label{fig:mismatch}
\end{illustration}

\begin{thm}[Unrestricted winding]\label{sharp}
For every admissible immersion and every real shift,
\begin{equation}\label{unrestricted}
 \boxed{\displaystyle
 \M_\theta\leq 4m^2\sin^2\tau\,(\E-4\pi ma).}
\end{equation}
If $\theta\notin T\Z$, the coefficient is optimal and equality holds
precisely for $F=Ce^{n\xi/m}$ with $n=0,1,-1$. If $\theta\in T\Z$,
both sides vanish for every admissible immersion.
\end{thm}

For $\theta/T$ rational, the example in Section~\ref{sec:orbit} has
$\M_\theta=0$ and $\E>4\pi ma$. Hence no reverse bound for the
energy excess in terms of this single discrepancy is possible.

\begin{illustration}[8pt]
\includegraphics[width=\linewidth]{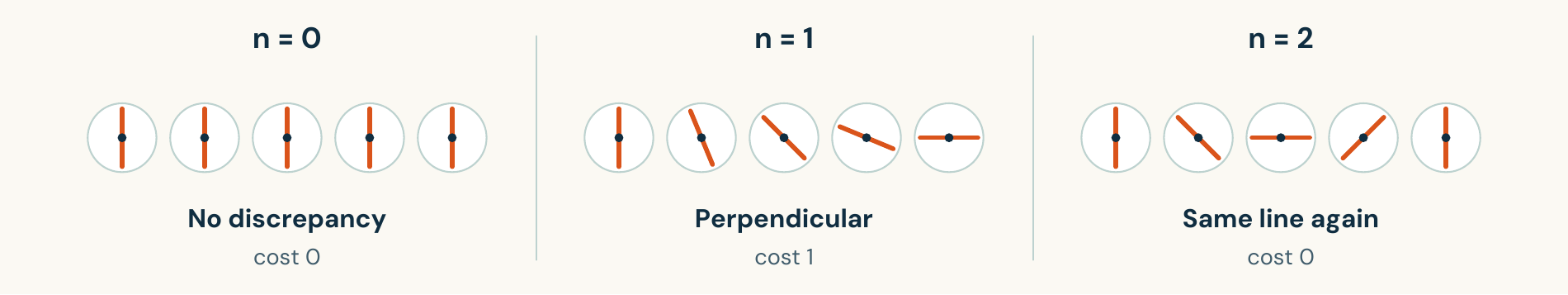}\par
\legendrow{\legline{lineorange}{Positive principal direction $P$ in the rotating frame}}
\captionof{figure}{The five samples for $F=e^{n\xi/m}$ span a half-period. The initial and final lines coincide for $n=0,2$, although the latter has positive excess.}\label{fig:return}
\end{illustration}

\nextleaf
\subsection{The periodic translation inequality and its equality cases}
All $L^2$ norms below refer to $\dd x\,\dd y$ on $D$. For any smooth
$T$-periodic scalar function $b=b(x,y)$ set
$B_\theta b=(b(x,y+\theta)-b(x,y))/2$. Rescaling the translation
inequality of~\cite[Theorem 2.2]{ACFGH} yields
\begin{equation}\label{translation}
 \nm{B_\theta b}_2^2\leq m^2\sin^2\tau\,\nm{b_y}_2^2 .
\end{equation}
Indeed, for $b=\sum_j b_j(x)e^{\ii jy/m}$, Parseval's identity gives
\[
 \nm{B_\theta b}_2^2
 =T\sum_{j\in\Z}\sin^2(j\tau)\int_{-a}^a|b_j|^2\,\dd x,\qquad
 \nm{b_y}_2^2=\frac{T}{m^2}\sum_{j\in\Z}j^2\int_{-a}^a|b_j|^2\,\dd x.
\]
For $j>0$, the geometric sum formula for $e^{2\ii j\tau}-1$
gives $|\sin(j\tau)|\le j|\sin\tau|$, with the corresponding bound
for $j<0$ by oddness. If $\theta\notin T\Z$ and $|j|>1$, the summands
$1$ and $e^{2\ii\tau}$ have different arguments, so the triangle
inequality is strict.

\begin{illustration}
\includegraphics[width=\linewidth]{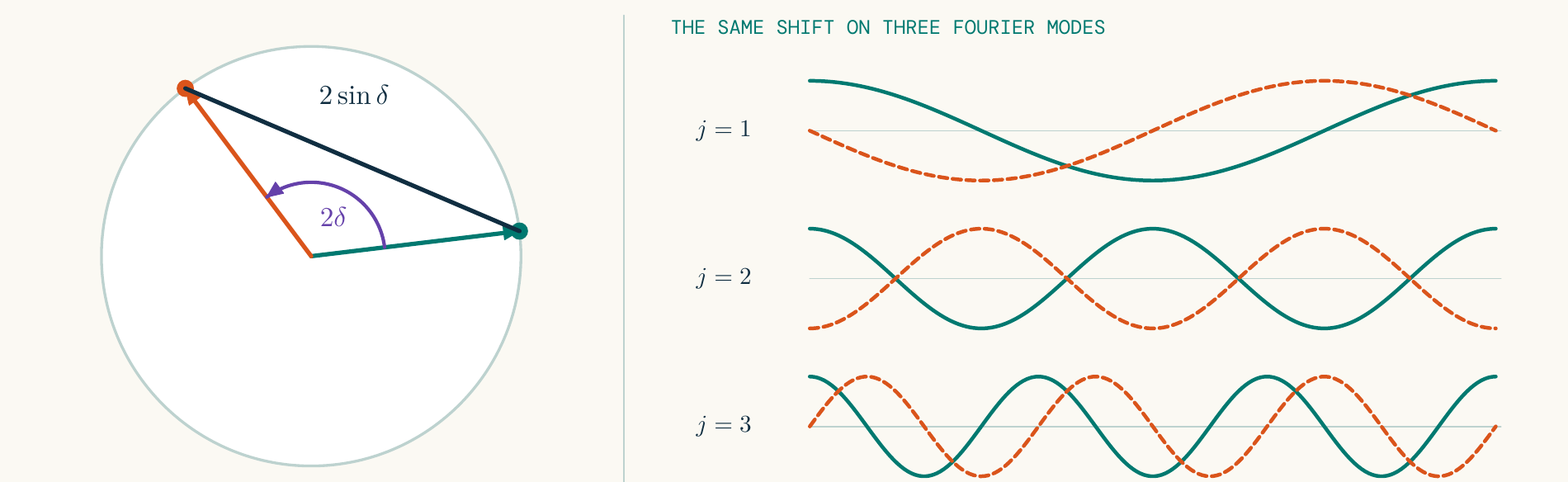}\par
\legendrow{\legline{lineteal}{Original mode}\qquad\legdash{lineorange}{Translated mode}}
\captionof{figure}{An angle of $60^\circ$ between lines corresponds to a phase difference of $120^\circ$. The translation by $\pi/2$ in $y/m$ acts on three consecutive harmonics. The squared chord remains bounded as the Dirichlet energy grows quadratically with frequency.}\label{fig:chords}
\end{illustration}

\begin{proof}[Proof of Theorem~\ref{sharp}]
By~\eqref{finiteidentity}, $\M_\theta=\nm{B_\theta U}_2^2$.
Since $U=e^{\ii v}$, we have
$\nm{U_x}_2^2+\nm{U_y}_2^2=4(\E-4\pi ma)$.
Applying~\eqref{translation} to $U$ proves~\eqref{unrestricted}.

For $\theta\notin T\Z$, equality forces $U_x=0$. Thus $v_x=0$
and harmonicity implies $v=\alpha y+c$ by the winding condition.
The Cauchy--Riemann equations give $F=Ce^{\alpha\xi}$, and strictness
for $|j|>1$ implies $n=0,\pm1$. All three values yield equality.
For $n=\pm1$ one has $\M_\theta=4\pi ma\sin^2\tau$ and
$\E-4\pi ma=\pi a/m$, proving sharpness. Periodicity gives the result
for $\theta\in T\Z$.
\end{proof}

\begin{cor}[Infinitesimal angular discrepancy]
The second-order limit of the angular discrepancy is
\[
 \lim_{\theta\to0}\frac{\M_\theta}{\theta^2}
 =\tfrac14\nm{v_y}_2^2
 =\E-4\pi ma-\tfrac14\nm{v_x}_2^2.
\]
This limit equals the full excess precisely for the minimizers at fixed winding.
\end{cor}
\begin{proof}
Regularity up to the boundary gives convergence of the difference
quotients of $U$ in $L^2$, so~\eqref{finiteidentity} yields the limit.
The condition $v_x=0$ is equivalent to $F=Ce^{\alpha\xi}$ by the
preceding proof, independently of $n$.
\end{proof}

\nextleaf
\section{Rigidity at prescribed winding}\label{sec:fixed}
\subsection{Angular discrepancy relative to the winding character}
For $F=Ce^{\alpha\xi}$ the angle of the positive principal line relative
to the frame $(A,B)$ increases by $\alpha\theta/2$ under a shift
by $\theta$. Subtracting this increment gives the relative discrepancy.
The function $\psi=v-\alpha y$ is real, harmonic and periodic, and
\begin{align}
 M_{\theta,n}&=\int_D\sin^2(B_\theta\psi)\da
 =\int_D\big(\Im(e^{-\ii\alpha\theta/2}z_\theta)\big)^2\da,
 \label{windingangle}\\
 E_n&=\tfrac14\nm{\nabla\psi}_2^2
 =\tfrac14\int_D|f-\alpha|^2\da .\label{windenergy}
\end{align}
Here $\nabla\psi$ denotes the Euclidean gradient in the coordinates $(x,y)$.

\begin{thm}[Fixed winding]\label{fixed}
For every $n\in\Z$ and every $\theta$,
\begin{equation}\label{sharpfixed}
 \boxed{\displaystyle
 M_{\theta,n}\leq C_* E_n,\qquad
 C_*=2m^2\left(1+\frac{2a/m}{\sinh(2a/m)}\right)\sin^2\tau .}
\end{equation}
If $\theta\notin T\Z$, the coefficient is optimal in each winding class
and equality holds precisely for $F=Ce^{\alpha\xi}$, in which case both
sides vanish. For $\theta\in T\Z$ equality holds identically.
\end{thm}

\subsection{Partition of harmonic energy}
The optimal coefficient depends on the partition of the Dirichlet integral
between the two coordinate directions. For $j\geq1$ let $b_j=j/m$ and set
\[
 \rho_j^\pm=\frac12\left(1\pm\frac{2ab_j}{\sinh(2ab_j)}\right),
 \qquad \rho=\rho_1^+ .
\]
The following specialization of~\cite[Lemma 1, (33)]{LLP} to the
cylinder includes the spectral gap required in Theorem~\ref{sequences}.

\begin{lem}\label{partition}
For the periodic phase $\psi$ above,
$\nm{\psi_y}_2^2\leq\rho\nm{\nabla\psi}_2^2$.
Modulo constants, equality holds precisely on the real space
\begin{equation}\label{W}
 W=\cosh(x/m)\operatorname{span}_{\R}\{\cos(y/m),\sin(y/m)\}.
\end{equation}
On the orthogonal complement of $W$ for the Dirichlet inner product,
the coefficient can be replaced by $\rho_2^+<\rho$.
\end{lem}

\noindent In the notation of~\cite{LLP}, the interval length is $2a$
and the first positive frequency is $1/m$. The integral of
$\sinh^2(x/m)$ over $(-a,a)$ is
$\Gamma=(m/2)\sinh(2a/m)-a$, giving
$\rho=(\Gamma+2a)/(2\Gamma+2a)$.

\begin{illustration}[5pt]
\includegraphics[width=\linewidth]{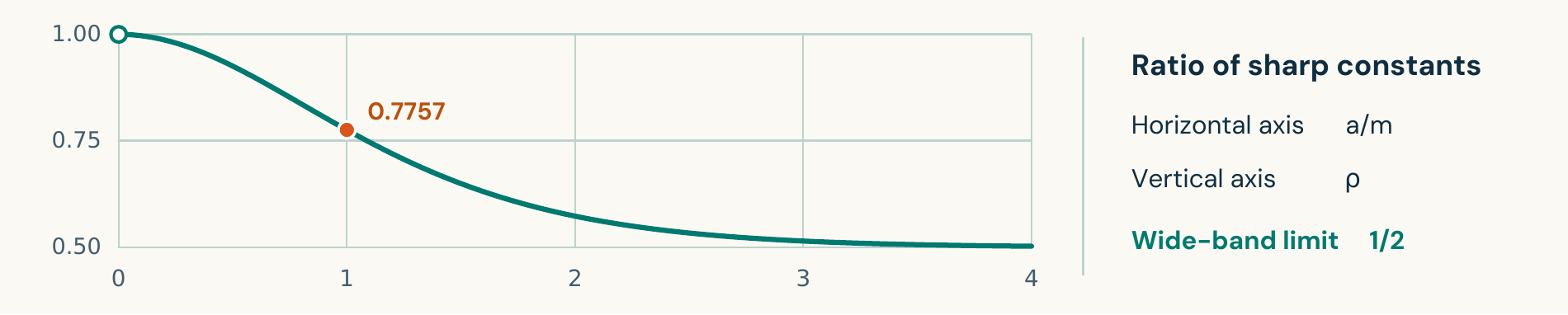}\par
\legendrow{\legline{lineteal}{Ratio $\rho=C_*/C_0$}\qquad\legdot{lineorange}{$a=m$}\qquad $\circ$\enspace Limit as $a/m\to0$}
\captionof{figure}{The ratio of the two sharp constants decreases from $1$ to $1/2$ as $a/m$ ranges from $0$ to $\infty$.}\label{fig:improvement}
\end{illustration}

\nextleaf
\begin{proof}[Proof of Lemma~\ref{partition}]
The angular mean of $\psi$ is independent of $x$ because $v_x=-u_y$
and $u$ is periodic. For a Fourier index $\ell\ne0$, set $j=|\ell|$.
Harmonicity gives $\psi_\ell(x)=A_\ell\cosh(b_jx)+D_\ell\sinh(b_jx)$.
The even and odd parts are orthogonal both before and after
differentiation. With $b=b_j$, put
\[
 I_c(b)=\int_{-a}^a\cosh^2(bx)\,\dd x=\frac{\sinh(2ab)}{2b}+a,\qquad
 I_s(b)=\frac{\sinh(2ab)}{2b}-a .
\]
After division by $Tb^2$, the two contributions of this mode are
\[
 \begin{array}{ll}
 \text{angular}&I_c(b)|A_\ell|^2+I_s(b)|D_\ell|^2,\\
 \text{transverse}&I_s(b)|A_\ell|^2+I_c(b)|D_\ell|^2 .
 \end{array}
\]
The angular fractions are consequently $\rho_j^+$ and $\rho_j^-$.
Since $t\cosh t-\sinh t$ has derivative $t\sinh t>0$ for $t>0$
and vanishes at zero, $t/\sinh t$ decreases strictly. Thus the
largest fraction is $\rho_1^+$, attained only by the first even mode.
Every other fraction is at most $\rho_2^+$, proving the lemma.
\end{proof}

\begin{illustration}
\includegraphics[width=\linewidth]{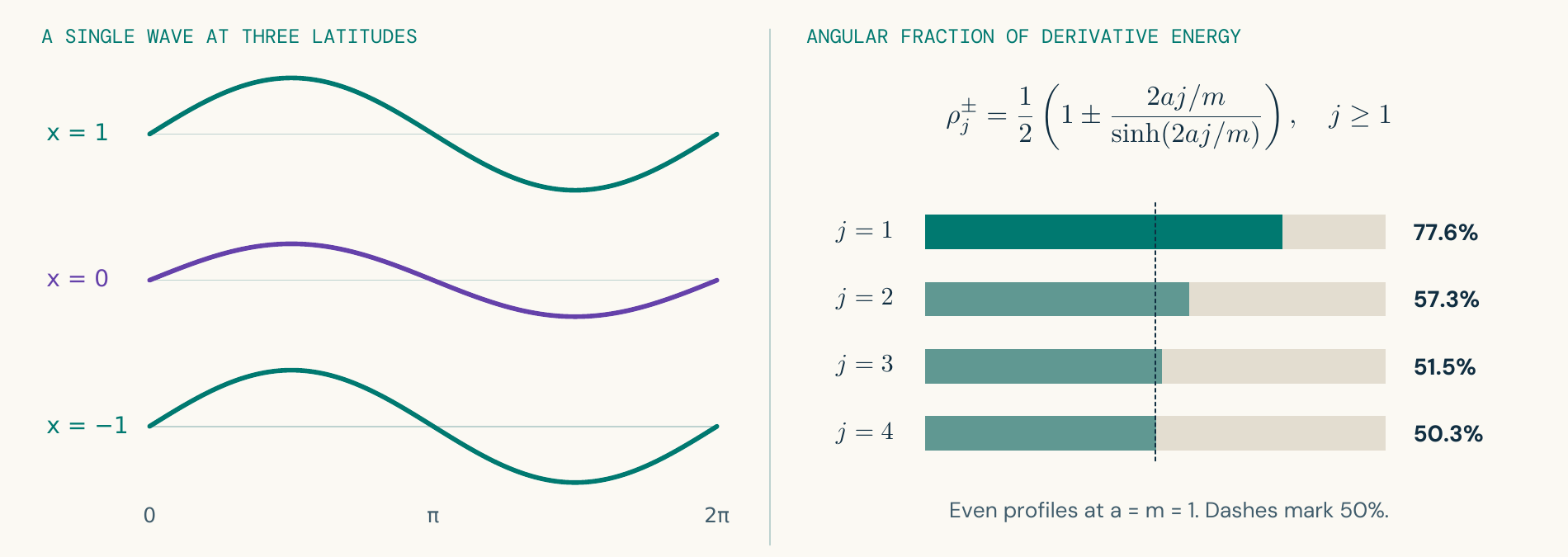}\par
\legendrow{\legline{lineteal}{Boundary values $x=\pm1$}\quad\legline{lineviolet}{Equator $x=0$}\qquad\legdot{barteal}{Angular share}\quad\legdot{barsand}{Transverse share}}
\captionof{figure}{The first even mode for $a=m=1$, evaluated at the two boundary parallels and the equator. The bars show the fractions of the Dirichlet energy in the angular derivative for the first four even modes. The corresponding odd modes have complementary fractions.}\label{fig:modes}
\end{illustration}

\begin{proof}[Proof of the bound and equality in Theorem~\ref{fixed}]
The elementary bound $|\sin z|\leq|z|$ for real $z$, followed by
\eqref{translation} and Lemma~\ref{partition}, yields
\[
 M_{\theta,n}\leq\nm{B_\theta\psi}_2^2
 \leq m^2\sin^2\tau\,\nm{\psi_y}_2^2
 \leq 4m^2\rho\sin^2\tau\,E_n .
\]
The final coefficient is $C_*$. Since $|\sin z|<|z|$ for $z\ne0$,
equality in the first step yields $B_\theta\psi=0$ almost everywhere.
For $\theta\notin T\Z$ equality throughout thus forces $E_n=0$,
equivalently $F=Ce^{\alpha\xi}$. For $\theta\in T\Z$ periodicity gives equality.
\end{proof}

For $\theta\notin T\Z$, the quadratic inequality obtained by replacing
$\sin^2(B_\theta\psi)$ with $(B_\theta\psi)^2$ has equality precisely
on $W$ modulo constants. Indeed, the first harmonics attain equality
in~\eqref{translation} and the even first harmonics exhaust the equality
space in Lemma~\ref{partition}. Each element of $W$ is the imaginary part
of a real linear combination of the periodic holomorphic functions
$\sinh(\xi/m)$ and $\ii\cosh(\xi/m)$.

\nextleaf
\subsection{Optimality within the class of minimal immersions}
A holomorphic perturbation of a constrained minimizer can be chosen
so that the induced variation of $\psi$ lies in $W$. For this family
the difference between the quadratic and trigonometric expressions
is of fourth order in the perturbation parameter.

\begin{proof}[Completion of the proof of Theorem~\ref{fixed}]
Fix $\theta\notin T\Z$ and take, for real $\varepsilon\ne0$,
\begin{equation}\label{perturb}
 F_\varepsilon(\xi)
 =\exp\!\big(\alpha\xi+\varepsilon\sinh(\xi/m)\big).
\end{equation}
These functions are entire, nowhere vanishing, $\ii T$-periodic and
of winding $n$. The corresponding phases satisfy
\[
 \psi_\varepsilon=\varepsilon\cosh(x/m)\sin(y/m),\qquad
 B_\theta\psi_\varepsilon=
 \varepsilon\sin\tau\cosh(x/m)\cos(y/m+\tau).
\]
Writing $I_c=I_c(1/m)$ and $I_s=I_s(1/m)$, direct integration gives
\begin{align*}
 E_n&=\frac{\varepsilon^2T}{8m^2}(I_c+I_s),\\
 M_{\theta,n}&=\frac{\varepsilon^2T}{2}I_c\sin^2\tau
                 +O(\varepsilon^4).
\end{align*}
The remainder follows from $\sin^2 z=z^2+O(z^4)$ uniformly on this
fixed band as $\varepsilon\to0$. Hence $M_{\theta,n}/E_n$ tends to
$4m^2\sin^2\tau\,I_c/(I_c+I_s)=C_*$ at every prescribed winding.
Together with Theorem~\ref{sharp} this proves Theorem~\ref{C}.
\end{proof}

\begin{illustration}
\includegraphics[width=\linewidth]{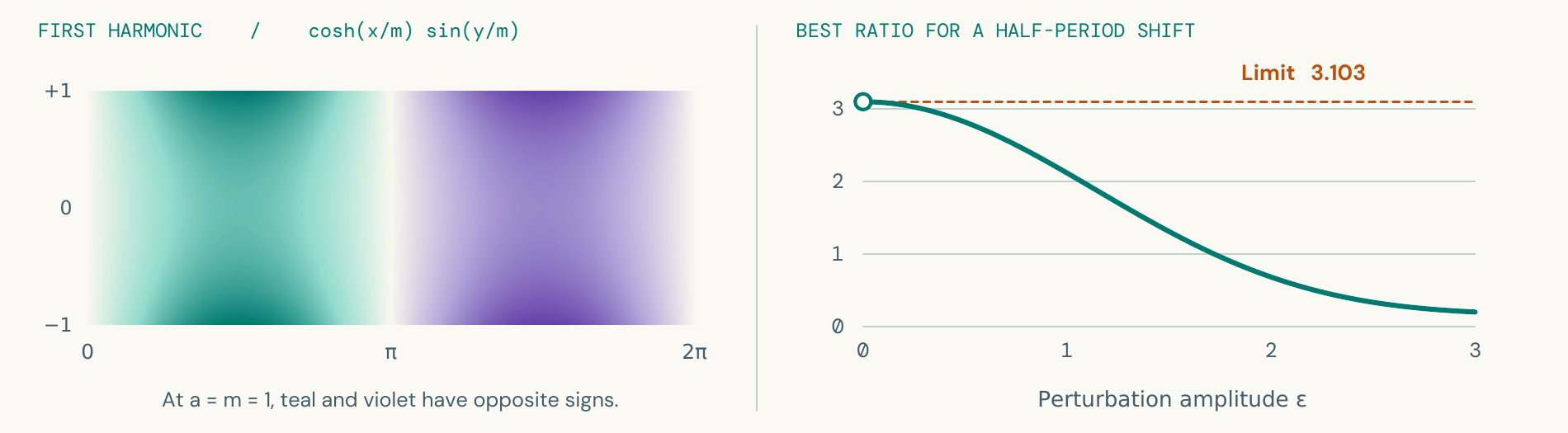}\par
\legendrow{\textbf{First harmonic}\enspace $-\cosh 1$\enspace\signedscale\enspace $+\cosh 1$\qquad\legline{lineteal}{Quotient}\quad\legdash{atlasrust}{Optimum $C_*$}}
\captionof{figure}{Left, $\cosh x\sin y$ for $a=m=1$, with violet for negative values, white for zero and teal for positive values. Right, $M_{\pi,n}/E_n$ for~\eqref{perturb}. The open circle at $2(1+2/\sinh 2)\simeq3.103$ denotes the limit as $\varepsilon\to0$, where the quotient is undefined.}\label{fig:ratio}
\end{illustration}

For $\theta\notin T\Z$, the ratio $C_*/C_0=\rho$ decreases strictly
from $1$ to $1/2$ as $a/m$ ranges from zero to infinity. At $n=0$,
$M_{\theta,0}=\M_\theta$ and $E_0=\E-4\pi ma$, so~\eqref{sharpfixed}
improves~\eqref{unrestricted} for the same discrepancy. For $n\ne0$
the two constants correspond to different angular comparisons.

For the parameters $a=m=1$ and $\theta=\pi$ of Figure~\ref{fig:ratio},
one obtains $E_n=\varepsilon^2\pi\sinh(2)/4$ and
\[
 M_{\pi,n}=\int_{-1}^{1}\!\!\int_0^{2\pi}
 \sin^2\!\big(\varepsilon\cosh x\sin y\big)\,\dd y\,\dd x .
\]
In particular, $M_{\pi,n}/E_n$ is an even function of $\varepsilon\ne0$.

\nextleaf
\subsection{Characterization of extremizing sequences}
The spectral gap in Lemma~\ref{partition} and strictness of the
trigonometric inequality impose independent restrictions on a sequence
for which the quotient converges to $C_*$. We determine both the
limiting energy and the possible normalized phases.

\begin{thm}\label{sequences}
Fix $a,m,n$ and $\theta\notin T\Z$. For a sequence of admissible
immersions of winding $n$ with $E_n>0$, let
\[
 s_0=\nm{\nabla\psi}_2,\qquad
 h_0=\frac{\psi-|D|^{-1}\int_D\psi\da}{s_0}.
\]
Then $M_{\theta,n}/E_n\to C_*$ if and only if
\begin{equation}\label{profile}
 E_n\longrightarrow0,\qquad
 \dist_{\dot H^1(D)}(h_0,W)\longrightarrow0 .
\end{equation}
Here the distance is the infimum of $\nm{\nabla(h_0-w_0)}_2$
over $w_0\in W$. Convergence to a fixed element of $W$ is not required.
\end{thm}

\begin{proof}
Suppress the sequence index and put $d_\theta=s_0 B_\theta h_0$.
The identity
\begin{align}
 C_*E_n-M_{\theta,n}
 &=s_0^2\big(C_*/4-\nm{B_\theta h_0}_2^2\big)
   +\int_D(d_\theta^2-\sin^2 d_\theta)\da
 \label{loss}
\end{align}
decomposes the deficit into nonnegative terms. By~\eqref{translation}
and the orthogonal mode decomposition in Lemma~\ref{partition},
\begin{equation}\label{gap}
 C_*/4-\nm{B_\theta h_0}_2^2
 \ \geq\ m^2\sin^2\tau\,(\rho-\rho_2^+)
                 \dist_{\dot H^1(D)}(h_0,W)^2.
\end{equation}
If the quotient tends to $C_*>0$, division of~\eqref{loss} by
$s_0^2=4E_n$ implies that the distance tends to zero. Moreover
$s_0$ is bounded since $M_{\theta,n}\leq|D|$. If a subsequence
satisfied $s_0\to s_*>0$, finite dimensionality of $W$ and the
mean-zero Poincar\'e inequality would yield a further subsequence
converging strongly in $H^1$ to $h_*\in W$ with $\nm{\nabla h_*}_2=1$.
Then $B_\theta h_*\ne0$ since $\theta\notin T\Z$. Strong $L^2$
convergence of $d_\theta$ to $s_*B_\theta h_*$ and the Lipschitz
continuity of sine imply a strictly positive limit for the integral
in~\eqref{loss}, a contradiction.

Conversely, assuming~\eqref{profile}, every subsequence has a further
subsequence with $h_0\to h_*$ as above. The first term of~\eqref{loss}
divided by $s_0^2$ tends to zero by equality in the two linear estimates.
Since $s_0\to0$, dominated convergence gives
$\sin(s_0 B_\theta h_*)/s_0\to B_\theta h_*$ in $L^2$.
The maps $z\mapsto\sin(s_0z)/s_0$ are $1$-Lipschitz, so the same limit
holds with $h_0$ in place of $h_*$ on the left. The normalized integral
therefore tends to zero. The subsequence criterion proves the assertion.
\end{proof}

\begin{cor}[Quantitative estimate for the orthogonal complement of $W$]
For $\theta\notin T\Z$ and $E_n>0$ the normalized phase satisfies
\[
 \dist_{\dot H^1(D)}(h_0,W)^2\le
 \frac{C_*-M_{\theta,n}/E_n}
      {4m^2\sin^2\tau\,(\rho-\rho_2^+)} .
\]
\end{cor}
\begin{proof}
This follows from~\eqref{gap} and nonnegativity of the integral
in~\eqref{loss}, upon division by $E_n=s_0^2/4$.
\end{proof}
The left-hand side is the fraction of the Dirichlet energy orthogonal
to $W$. The conclusion $E_n\to0$ in Theorem~\ref{sequences} additionally
requires the nonlinear term in~\eqref{loss}.

\nextleaf
\section{Integral and differential principles on angular sectors}\label{sec:sector}
\subsection{The pointwise identity and its boundary term}

The duality between the two principles can be expressed by a single
identity for the energy density. Write $h=\tanh x$, take either sign
in~\eqref{trial}, and put $H=H_0(Z(r))$. For the prescribed field $w$, the identity
$\nm{Hw}=\gamma\nm w>0$ permits us to normalize the residual in the
evolution equation. Define $\delta_w=\nm{\A w}^2/\nm w^2$.
Equations~\eqref{nonnegative} and~\eqref{residual} give
\begin{equation}\label{densitydual}
 \begin{aligned}
 \delta_w&=\frac{\nm{\A w}^2}{\nm w^2}
   =\frac{\nm{w_t-Hw}^2}{4\nm{Hw}^2}
   =\frac14\left|\frac{F'}{F}\right|^2\\
  &=|\nabla_{\partial_x}P|^2+|P_y-JP|^2 .
 \end{aligned}
\end{equation}
Thus $\delta_w$ is independent of the sign, the chosen square root
and the admissible pair of block directions. By Lemma~\ref{cost},
\begin{equation}\label{duality}
 \boxed{\quad B_P-1=\delta_w+\partial_y(hv).\quad}
\end{equation}
A change of the holomorphic logarithm adds a constant multiple of $2\pi$
to $v$ and leaves the derivative unchanged.

\begin{prop}[Differential rigidity]\label{localD}
For the prescribed field, $\A w=0$ on a set with an accumulation point
in the strip if and only if $X$ belongs to the family~\eqref{family}.
Equivalently, on any nonempty open subset the vanishing of the integral
of $\delta_w$ characterizes the same family.
\end{prop}
\begin{proof}
By~\eqref{densitydual} the zero set of $\A w$ is the zero set of the
holomorphic function $F'/F$. The identity theorem forces $F$ to be
constant if this set accumulates in the strip. A zero integral on an
open set gives pointwise vanishing there by continuity and nonnegativity.
Conversely, constant $F$ gives $\delta_w\equiv0$. The eigenvector relations of
Section~\ref{sec:generator} hold throughout the prescribed class, so it
is precisely the equation $w_t=Hw$ that completes strict alignment.
\end{proof}

For $I_{c,L}=(c-L/2,c+L/2)$ and $D_{c,L}=(-a,a)\times I_{c,L}$, define
\[
 \mathcal D_{c,L}=\int_{D_{c,L}}\delta_w\da,\qquad
 \mathcal B_{c,L}=\int_{-a}^a h(x)
 \big[v(x,c+L/2)-v(x,c-L/2)\big]\,\dd x .
\]
Here $0<L\leq T$ measures angular width on the covering cylinder,
so a sector can extend over several revolutions when $m>1$.
Changing the representative of $c$ by $T$ adds $2\pi n$ to both
traces and leaves their difference unchanged. Integration of
\eqref{duality} in $y$ gives
\begin{equation}\label{sectorbalance}
 \boxed{\quad \E_{c,L}-2aL=\mathcal D_{c,L}+\mathcal B_{c,L}.\quad}
\end{equation}
In particular $\E_{c,L}-\mathcal B_{c,L}\geq2aL$, with equality precisely
for~\eqref{family}. If the phase increment across the two edges is even
in $x$, oddness of $h$ gives $\mathcal B_{c,L}=0$. This always occurs at
$L=T$, since the increment is $2\pi n$. On the full band we obtain
\[
 \E=4\pi ma
 \quad\Longleftrightarrow\quad \A w\equiv0
 \quad\Longleftrightarrow\quad w_t=Hw
 \quad\Longleftrightarrow\quad F\equiv C\in\cc .
\]
The first equivalence uses cancellation for every competitor. The
remaining equivalences are differential and hold on any connected open
set for the field~\eqref{trial}. The prescription is essential, since
a general holomorphic lift satisfies the evolution equation by definition.

\nextleaf
\subsection{A counterexample on every fixed proper sector}\label{sec:counter}

Fix $c\in\R$ and $0<L<T$. We first prove the final assertion of
Theorem~\ref{D}. For $C\in\cc$ and $\varepsilon\in\R$ let $X_\varepsilon$
be the immersion with data
\begin{equation}\label{sectorvar}
 F_\varepsilon(\xi)
 =C\exp\!\left[-m\varepsilon\cosh\!\left(\frac{\xi-\ii c}{m}\right)\right],
 \qquad
 f_\varepsilon=-\varepsilon\sinh\!\left(\frac{\xi-\ii c}{m}\right).
\end{equation}
These entire, nonvanishing data have a periodic logarithm and hence
zero winding. They converge to $C$ in every $C^k$ norm on a closed
period rectangle as $\varepsilon\to0$. With a common integration constant
in~\eqref{data}, the immersions converge smoothly on compact subsets
to the corresponding associate.

Put $z=(\xi-\ii c)/m$. Since $v_y=\Re f_\varepsilon$, the signed term
and the squared defect in~\eqref{duality} are respectively
\[
 -\varepsilon\tanh x\,\sinh(x/m)\cos((y-c)/m),\qquad
 \frac{\varepsilon^2}{4}\big(\sinh^2(x/m)+\sin^2((y-c)/m)\big).
\]
Integrating first in $y$ yields the exact quadratic polynomial
\begin{equation}\label{sectorpolynomial}
 \E_{c,L}(X_\varepsilon)-2aL
      =-\varepsilon A_L+\varepsilon^2 Q_L ,
\end{equation}
where
\begin{align*}
 A_L&=2m\sin\!\left(\frac{L}{2m}\right)
   \int_{-a}^a\tanh x\,\sinh(x/m)\,\dd x,\\
 Q_L&=\frac14\int_{D_{c,L}}|\sinh z|^2\da
 =\frac{mL}{8}\sinh(2a/m)-\frac{am}{4}\sin(L/m).
\end{align*}
Indeed $2|\sinh z|^2=\cosh(2x/m)-\cos(2(y-c)/m)$.
The integrand defining $A_L$ is positive away from $x=0$ and
$0<L/(2m)<\pi$. Thus $A_L>0$, while $Q_L>0$ follows from its integral
representation.

\begin{illustration}
\includegraphics[width=\linewidth]{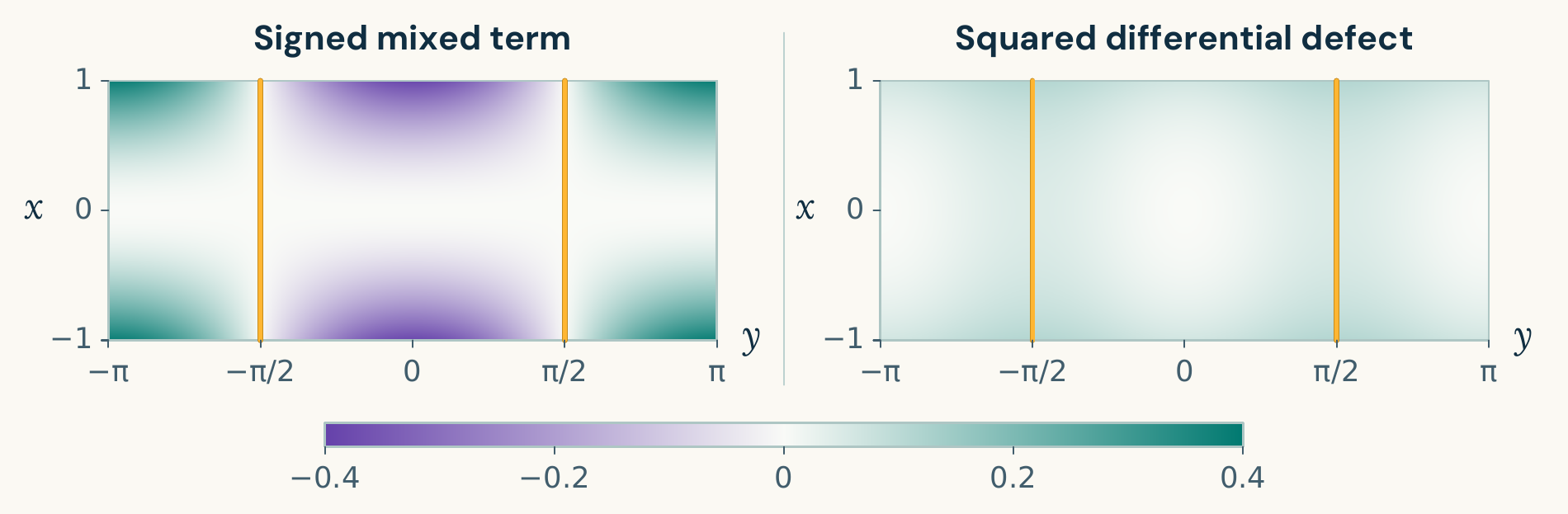}\par
\legendrow{\legdot{lineviolet}{Negative}\qquad\mbox{\textcolor{slate}{\fboxsep=0pt\fbox{\rule{0pt}{5.8pt}\hspace{5.8pt}}}\hspace{4pt}Zero}\qquad\legdot{lineteal}{Positive}\qquad\legline{linegold}{Sector edges}}
\captionof{figure}{The two terms in~\eqref{duality} for $a=m=1$, $c=0$,
$L=\pi$ and $\varepsilon=\varepsilon_*$ from~\eqref{bestsector}. The same
color scale applies to both panels. Between the gold lines the signed
term is nonpositive, although the squared defect has positive integral.}\label{fig:terms}
\end{illustration}

The first variation at $\varepsilon=0$ is $-A_L<0$, so no associate is
stationary for the unrestricted energy of a fixed proper sector.
Indeed the energy is strictly below $2aL$ for $0<\varepsilon<A_L/Q_L$.
At $\varepsilon=A_L/Q_L$ it returns to $2aL$ although $F_\varepsilon$
is nonconstant. This also disproves rigidity at the single value $2aL$
when the position of the sector is prescribed.

\nextleaf
\subsection{Rotational averaging and the sharp minimax inequality}

\begin{proof}[Proof of the minimax assertion in Theorem~\ref{D}]
Write $b(y)=\int_{-a}^{a}B_P(x,y)\,\dd x$. Although $P$ may change sign
over a period, $b$ is continuous and $T$-periodic. The function
$c\mapsto\E_{c,L}=\int_{-L/2}^{L/2}b(c+s)\,\dd s$ therefore attains
its maximum on the circle. Integrating with respect to normalized Haar
measure and interchanging the integrations gives
\begin{equation}\label{sectoraverage}
 \frac1T\int_0^T \E_{c,L}\,\dd c
 =\frac1T\int_{-L/2}^{L/2}\int_0^T b(c+s)\,\dd c\,\dd s
 =\frac LT\,\E .
\end{equation}
Since the maximum dominates the mean, Theorem~\ref{generator} yields
\begin{equation}\label{sectormax}
 \boxed{\displaystyle
 \max_c \E_{c,L}-2aL
 \ \geq\ \frac{L}{T}\int_D
             \frac{\nm{\A w}^2}{\nm w^2}\da\ \geq\ 0 .}
\end{equation}
If the left side vanishes, Proposition~\ref{localD} gives $F=C$.
Conversely, $F=C$ implies $B_P=1$ pointwise. Hence
$\min_X\max_c\E_{c,L}(X)=2aL$ with precisely the asserted minimizers.
\end{proof}

Equality in the first inequality of~\eqref{sectormax} holds precisely
when $\E_{c,L}$ is constant in $c$, or equivalently, by differentiation,
when $b(y+L)=b(y)$. For $F=Ce^{n\xi/m}$, $n\ne0$, one has
$b=2a(1+n^2/(4m^2))$ and strictly positive total defect. Thus $L/T$ is
optimal even away from the absolute minimum. Theorem~\ref{A} also gives
\[
 \min_{X\,\text{of winding }n}\max_c\E_{c,L}(X)
 =2aL\left(1+\frac{n^2}{4m^2}\right),
\]
since equality forces the full-period minimum in that winding class
and all the exponential minimizers $F=Ce^{n\xi/m}$ have constant $b$.

To see both inequalities on one immersion, take $a=m=1$, $c=0$ and
$L=\pi$ in~\eqref{sectorvar}. The quadratic in~\eqref{sectorpolynomial}
attains its minimum along this variation at $\varepsilon_*$, where
\begin{equation}\label{bestsector}
 \varepsilon_*=\frac{A_\pi}{2Q_\pi},\qquad
 d_*=\frac{A_\pi^2}{4Q_\pi}.
\end{equation}
Now fix $X_{\varepsilon_*}$ and shift only the sector center to $s$.
The integral of $\sin^2 y$ is unchanged, whereas that of $\cos y$ is
multiplied by $\cos s$. Consequently
\[
 \E_{s,\pi}(X_{\varepsilon_*})-2\pi
 =\varepsilon_*^2Q_\pi-\varepsilon_* A_\pi\cos s
 =d_*(1-2\cos s).
\]

\begin{illustration}
\includegraphics[width=\linewidth]{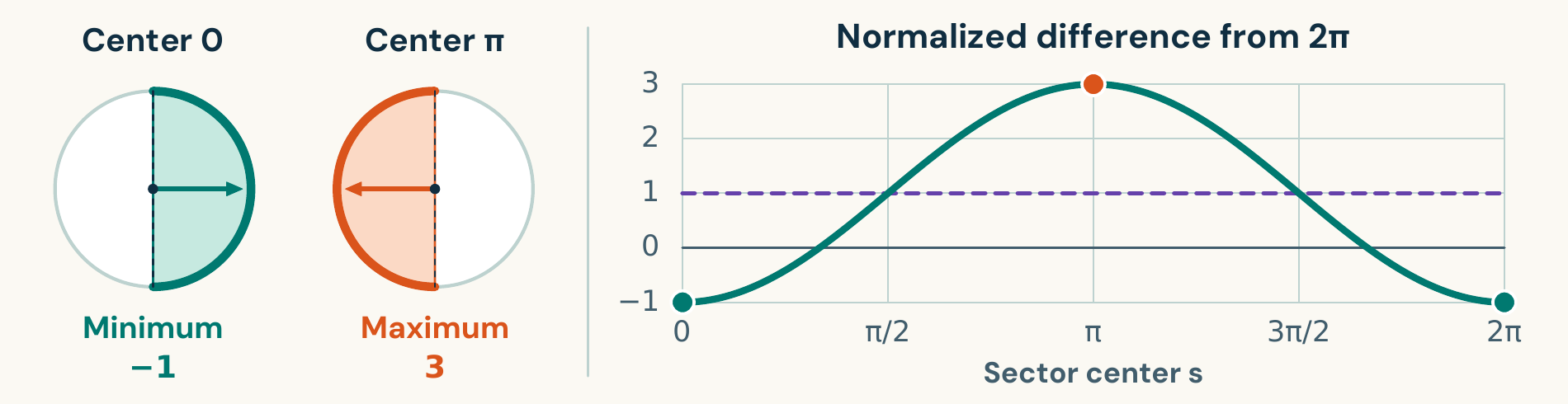}\par
\legendrow{\legline{lineteal}{Signed difference divided by $d_*$}\qquad\legdash{lineviolet}{Rotational mean}\qquad\legdot{lineorange}{Maximum}}
\captionof{figure}{The shaded semicircles give the minimizing and maximizing
positions in the $y$-circle. The signed difference from $2\pi$ ranges
from $-d_*$ to $3d_*$ with mean $d_*>0$. Every associate gives the zero graph.}\label{fig:sectormax}
\end{illustration}

\nextleaf
\section{The eigenline characterization in the principal frame}\label{sec:eigen}
\subsection{The two simple right eigenlines}
The construction of Section~\ref{sec:generator} keeps the two block directions
fixed while their complex coefficients vary. We now evaluate the very same
cofactor Jacobian~\eqref{cofactor} on the two \emph{actual unit principal
tangents} of the immersion. In this real representation it is the variation
of a single right eigenline that recovers both the Dirichlet energy and
its excess over the minimum.

Put $Y=(P,Q)$ in block notation, with $Q=N\times P$, and set $H_P=H_0(Y)$
in any fixed, positively oriented Cartesian frame for which
$m_0(Y)=P_2P_3Q_1Q_3\ne0$. Such frames will be called regular at the
point in question. One can always represent the ordered pair at that
point by
\begin{equation}\label{numericalpair}
 P=\tfrac13(1,2,2)^{\mathsf T},\qquad Q=\tfrac13(2,-2,1)^{\mathsf T},
 \qquad m_0(Y)=8/81.
\end{equation}
Indeed, both ordered orthonormal pairs extend to positive orthonormal
bases. The resulting constant change of axes remains regular nearby
and is held fixed throughout differentiation.

\begin{illustration}
\includegraphics[width=\linewidth]{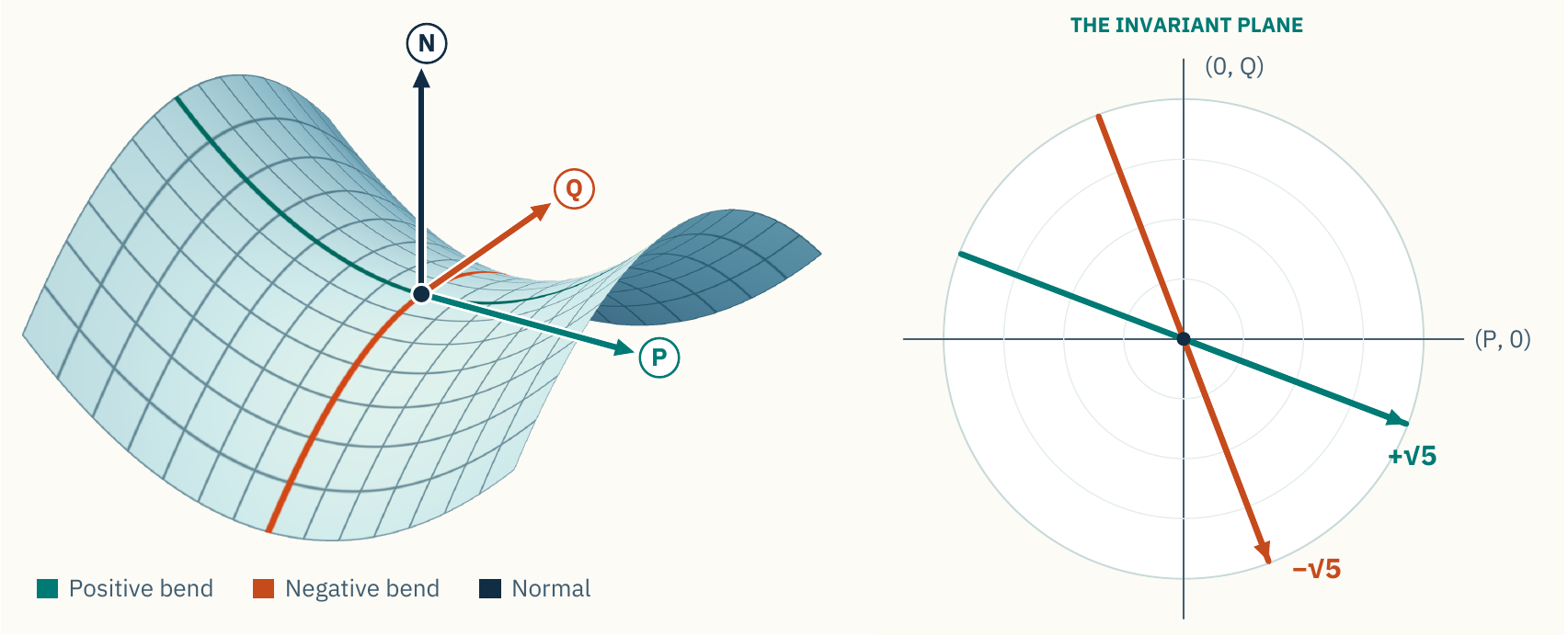}\par
\captionof{figure}{On the left, the principal sections of a local saddle model determine the two blocks of $Y$. On the right, the invariant plane has orthonormal axes $(P,0)$ and $(0,Q)$. Its two right eigenlines, labeled by their eigenvalues, are oblique.}\label{fig:tangentlines}
\end{illustration}

In Sections~\ref{sec:eigen} and~\ref{sec:aa}, $\lambda$ denotes a simple
eigenvalue of $H_P$, the metric factor of Section~\ref{sec:frame} having
dropped out by conformal invariance. Applying~\eqref{plane} pointwise
with $r=1$ gives
\begin{equation}\label{rightlines}
 \lambda=\pm\sqrt5,\qquad r_\lambda=\frac{3-\lambda}{2},\qquad
 e_\lambda=\frac{(P,-r_\lambda Q)}{\sqrt{1+r_\lambda^2}},\qquad
 \Pi_\lambda=e_\lambda e_\lambda^{\mathsf T}.
\end{equation}
Indeed the restriction has rows $(3,2)$ and $(-2,-3)$, while the
remaining eigenspaces, for $1$ and $-1$, each have dimension two.
The simultaneous change $(P,Q)\mapsto(-P,-Q)$ fixes both $H_P$ and
$\Pi_\lambda$.

The eigenvalues themselves carry no information about the winding
or the phase. Even the angle between the two simple lines is constant,
since $r_{\sqrt5}r_{-\sqrt5}=1$ and
$\langle e_{\sqrt5},e_{-\sqrt5}\rangle=2/3$ for the representatives
in~\eqref{rightlines}. The variation of either line relative to the
Gauss frame will distinguish the minimizers.

\nextleaf
\subsection{Recovering the geometry from the matrix}
\begin{prop}[Orthogonal projection onto a right eigenline]\label{extract}
For either choice of $\lambda$ define $M_\lambda=(H_P+\lambda I_6)(H_P^2-I_6)$.
Then
\begin{equation}\label{polyeigen}
 \Pi_\lambda=\frac{M_\lambda M_\lambda^{\mathsf T}}
 {\tr(M_\lambda M_\lambda^{\mathsf T})}.
\end{equation}
If $(p_*,q_*)$ is either real unit vector in its image, the principal lines
are $[p_*],[q_*]$, and $N=-3p_*\times q_*$.
\end{prop}
\begin{proof}
The polynomial defining $M_\lambda$ annihilates the three other
eigenspaces and acts as $8\lambda$ on $\R e_\lambda$. Thus $M_\lambda$
has rank one, with image $\R e_\lambda$. The symmetric positive
semidefinite product in~\eqref{polyeigen} has this same image, and its
sole positive eigenvalue is its trace. Finally $r_\lambda^2-3r_\lambda+1=0$,
so $r_\lambda/(1+r_\lambda^2)=1/3$. Taking the cross product in
\eqref{rightlines} proves the assertion independently of sign.
\end{proof}
\begin{illustration}[6pt]
\includegraphics[width=\linewidth]{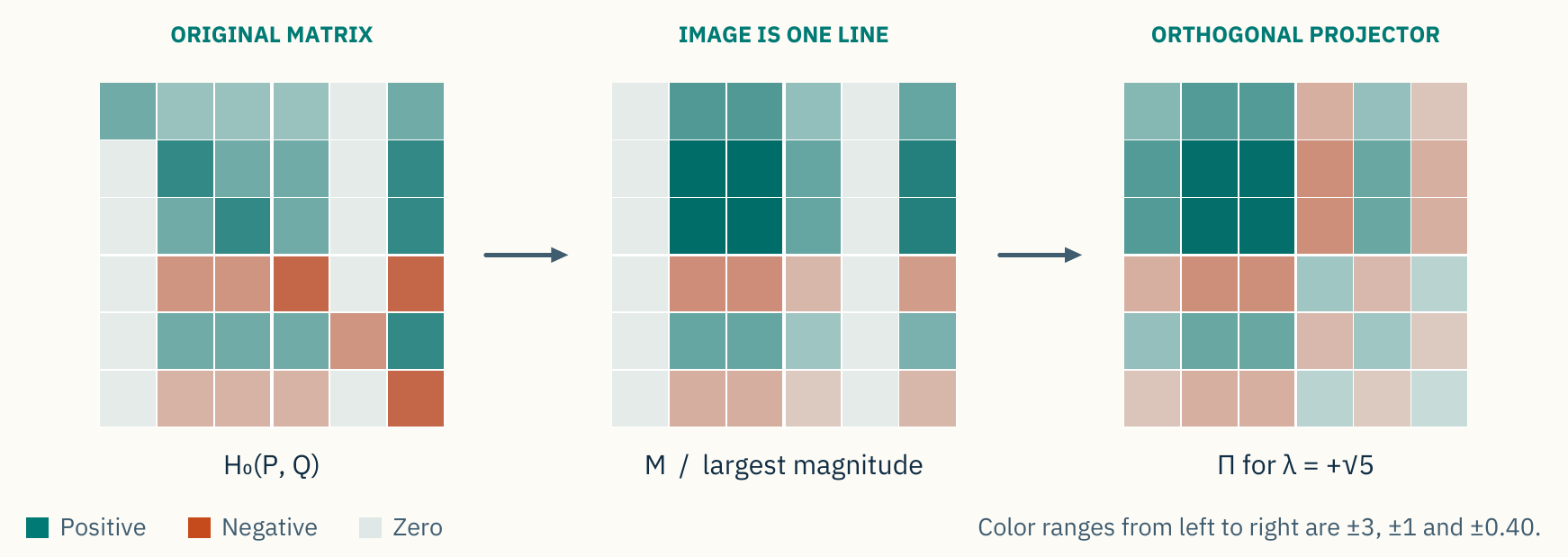}\par
\captionof{figure}{Extraction for~\eqref{numericalpair} and $\lambda=\sqrt5$. For display, the middle matrix is divided by its largest absolute entry. This rescaling cancels in~\eqref{polyeigen}.}\label{fig:polyline}
\end{illustration}
\begin{illustration}[6pt]
\includegraphics[width=\linewidth]{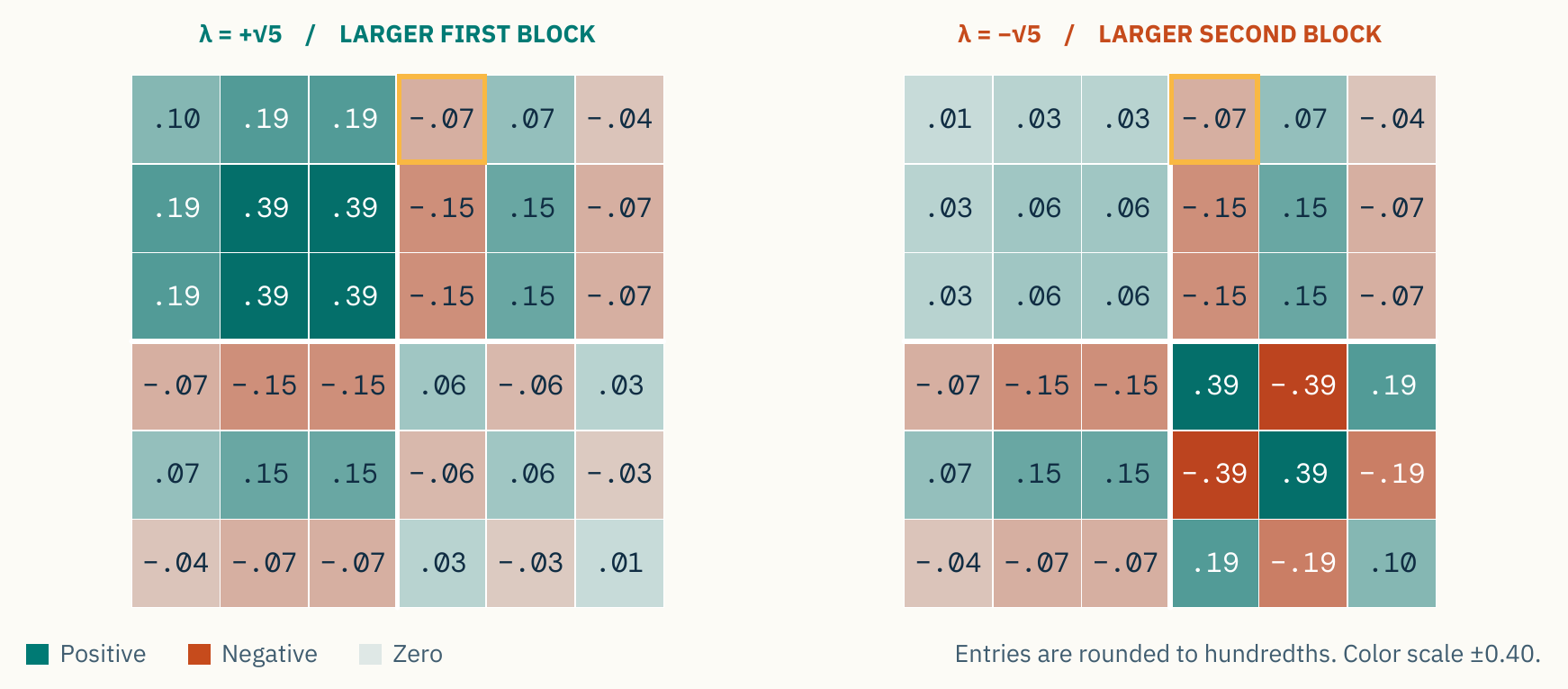}\par
\captionof{figure}{Orthogonal projectors onto the individual lines in Figure~\ref{fig:tangentlines}. Their upper right blocks both equal $-PQ^{\mathsf T}/3$, with highlighted entry $-2/27$. The two diagonal weights interchange.}\label{fig:eigenpair}
\end{illustration}

\nextleaf
\subsection{Ambient and moving-frame energies}
Under a constant rotation $O$ of the two triples, formula~\eqref{rightlines}
conjugates the projector by $\diag(O,O)$ wherever both evaluations are
regular. Returning to the original axes therefore defines a global smooth
projector, including at the coordinate zeros of $m_0$. This argument
requires no such transformation law for the full matrix $H_P$.

Let $R=(A\ B\ N)$ be the Gauss frame of Section~\ref{sec:frame} and put
\[
 \mathcal R=\diag(R,R),\qquad
 \widehat\Pi_\lambda=\mathcal R^{\mathsf T}\Pi_\lambda\mathcal R,\qquad
 \nf{M}^2=\tr(M^{\mathsf T}M).
\]
We use the usual metric on real lines represented by orthogonal
projectors~\cite[\S\S2--3]{BZA}.
\begin{mainthm}[Energy and rigidity of one eigenline]\label{E}
For either simple eigenvalue, one has pointwise
\begin{equation}\label{bothenergies}
 \boxed{\quad\frac12\sum_{j=x,y}\nf{\partial_j\Pi_\lambda}^2=B_P,\qquad
 \frac12\sum_{j=x,y}\nf{\partial_j\widehat\Pi_\lambda}^2
 =|\partial\beta|^2=\delta_w.\quad}
\end{equation}
Here $|\partial\beta|^2=\beta_x^2+\beta_y^2$ and $\delta_w$ is given
by~\eqref{densitydual}. The integrals are respectively $\E$ and
$\E-4\pi ma$. The latter vanishes precisely when $\widehat\Pi_\lambda$
is constant, equivalently when $X$ is an associate~\eqref{family}.
\end{mainthm}
\begin{illustration}[7pt]
\includegraphics[width=\linewidth]{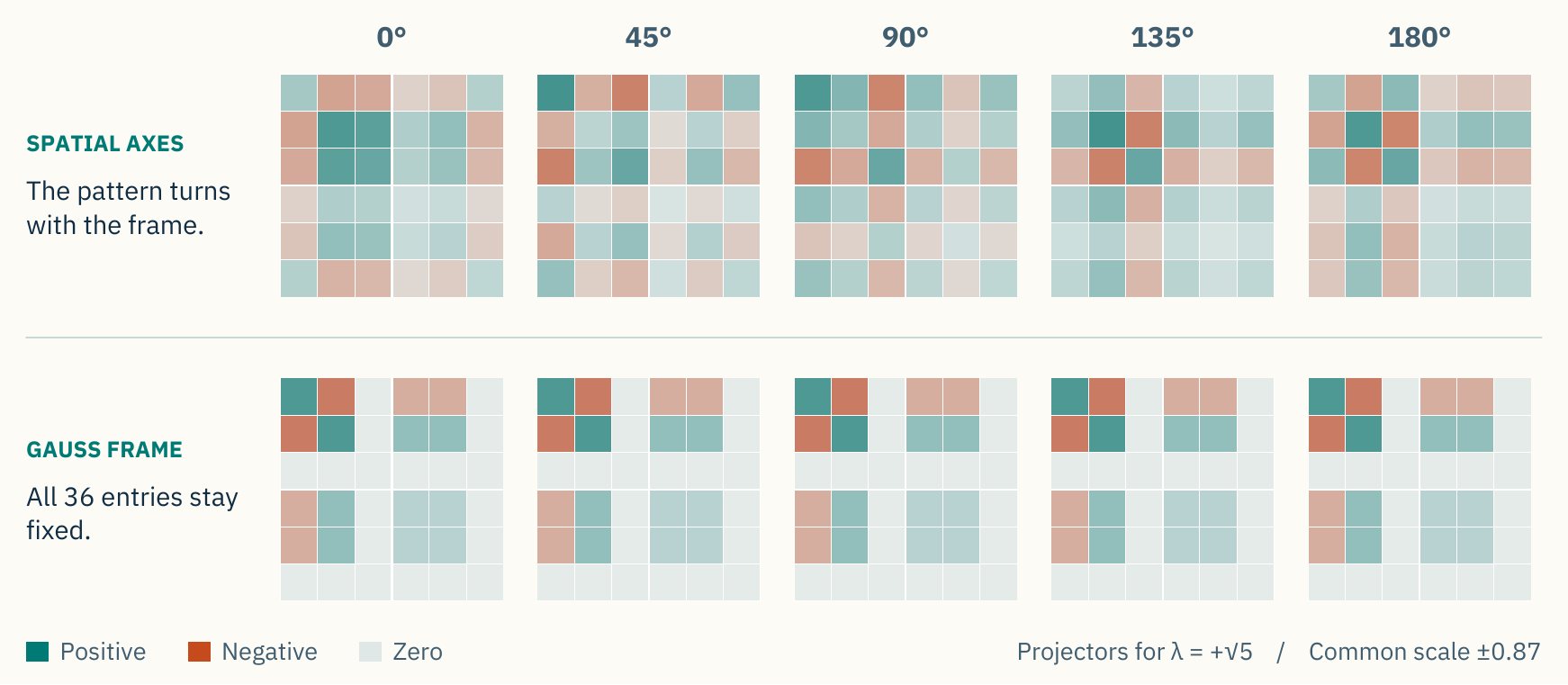}\par
\captionof{figure}{A helicoid at $x=0.55$ and $\arg F=\pi/2$. In spatial axes the entries vary with longitude. In the Gauss frame all five arrays coincide because $\beta=3\pi/4$.}\label{fig:gaussarray}
\end{illustration}
\begin{proof}
For a real unit field $e$, differentiation of $ee^{\mathsf T}$ gives
two Frobenius-orthogonal terms, each of norm $|\partial_j e|$, since
$e\perp\partial_j e$. For $e=e_\lambda$ the half-sum in fixed axes
is $(B_P+r_\lambda^2 B_Q)/(1+r_\lambda^2)=B_P$ by Lemma~\ref{cost}.
In moving axes the two unit directions are
$(\cos\beta,\sin\beta,0)$ and $(-\sin\beta,\cos\beta,0)$.
Each has unit speed in $\beta$, so the weighted unit vector does also.
Now $2\beta=\pi+v$, and~\eqref{split} and~\eqref{densitydual}
give the integral and equality assertions.
\end{proof}
In particular the pointwise difference between the two projector
densities is $1+2h\beta_y$. Only its constant part survives integration.
The moving projector can therefore remain fixed even when the spatial
projector varies at every point, as in Figure~\ref{fig:gaussarray}.

\nextleaf
\subsection{Equivariance of a single projector}
\begin{cor}\label{eigrot}
Write $\mathcal D_\theta=\diag(R_\theta,R_\theta)$. An admissible
immersion belongs to~\eqref{family} if and only if, for one choice
of $\lambda$, at all points and for every real $\theta$,
\begin{equation}\label{eigenequiv}
 \Pi_\lambda(x,y+\theta)=\mathcal D_\theta
       \Pi_\lambda(x,y)\mathcal D_\theta^{\mathsf T}.
\end{equation}
One shift with $\theta/T$ irrational suffices.
\end{cor}
\begin{proof}
The upper left block in~\eqref{rightlines} is
$PP^{\mathsf T}/(1+r_\lambda^2)$, so~\eqref{eigenequiv} implies
the equivariance in Theorem~\ref{A}. Conversely, $N$ transforms by
$R_\theta$, and $Q=N\times P$ acquires the same sign as $P$ under
the rotation. This gives~\eqref{eigenequiv}. In the moving frame
the condition is invariance under translation by $\theta$. The
irrational case follows by continuity and $T$-periodicity.
\end{proof}
\begin{illustration}[5pt]
\includegraphics[width=\linewidth]{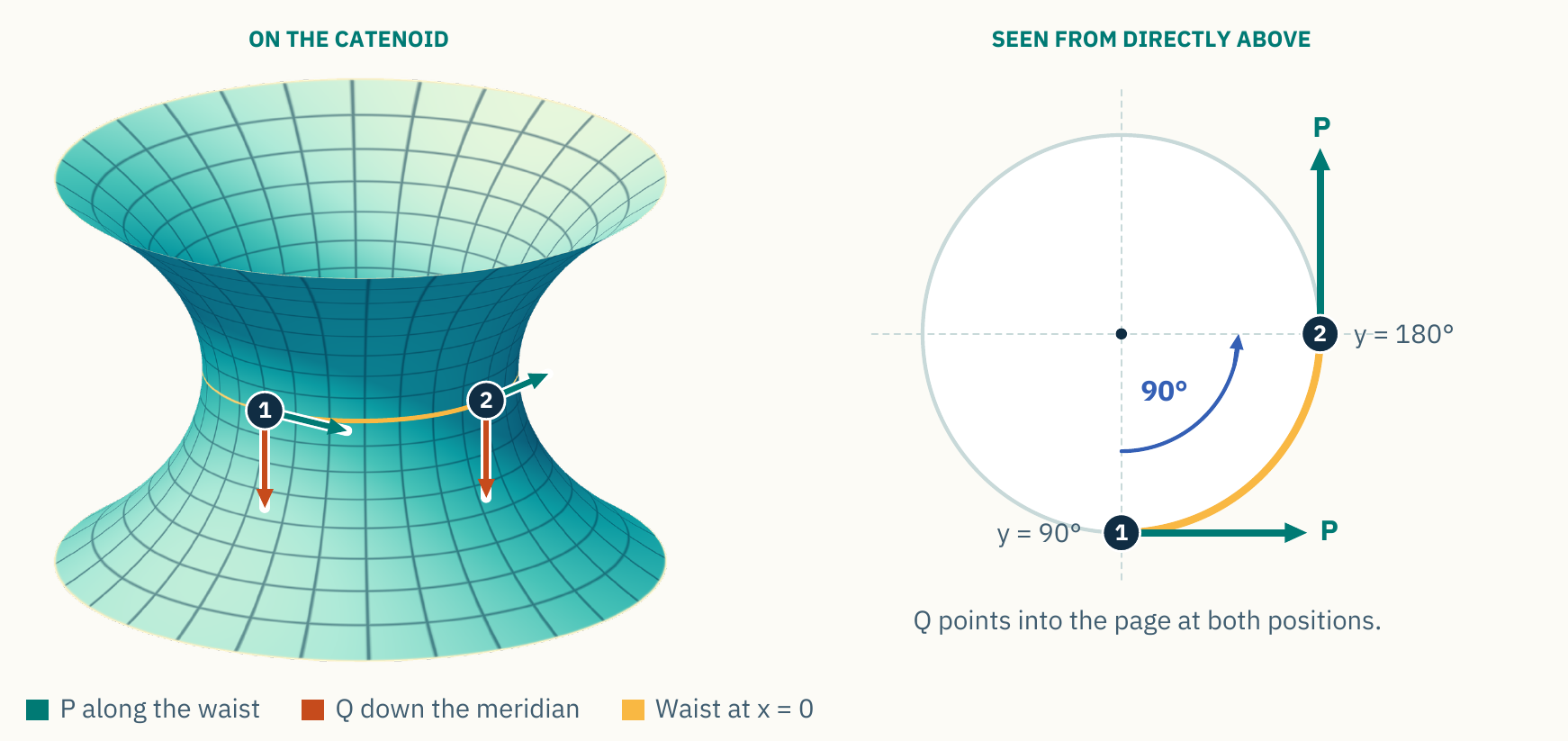}\par
\captionof{figure}{At the waist of the catenoid, $P=B$ and $Q=-A$. The quarter-turn carries the first tangent to its value at the second point and leaves the vertical tangent fixed.}\label{fig:quarterpair}
\end{illustration}

\subsection{The infinitesimal equation for the eigenline}
Write $[C,M]=CM-MC$. The axial action on the two triples has infinitesimal generator
$J_\oplus=\diag(J,J)$. Differentiating~\eqref{eigenequiv} at zero gives
$\partial_y\Pi_\lambda=[J_\oplus,\Pi_\lambda]$. Conversely the derivative
of $\mathcal D_{-\theta}\Pi_\lambda(x,y+\theta)\mathcal D_\theta$
vanishes whenever this commutator equation holds.

More precisely, $\partial_y\mathcal R=J_\oplus\mathcal R$, so orthogonal
invariance of the Frobenius norm and the one-direction calculation in
Theorem~\ref{E} give
\begin{equation}\label{eigcommutator}
 \frac12\nf{\partial_y\Pi_\lambda-[J_\oplus,\Pi_\lambda]}^2
  =\frac12\nf{\partial_y\widehat\Pi_\lambda}^2=\beta_y^2 .
\end{equation}
Thus the commutator removes exactly the motion predicted by the axial
action. In particular, vanishing of this one discrepancy throughout the
strip is sufficient by Corollary~\ref{eigrot}.

\nextleaf
\subsection{The rotation of the eigenline at fixed winding}
A full period of the projector is compatible with every integer winding
of the positive principal line. To distinguish these possibilities,
let $\mathcal D_t$ now act in the coordinates of the Gauss frame, where
its two planar blocks rotate about the third coordinate axis. Define
\begin{equation}\label{relativeprojector}
 \Pi_{\lambda,n}(x,y)=\mathcal D_{-\alpha y/2}\,
 \widehat\Pi_\lambda(x,y)\,\mathcal D_{-\alpha y/2}^{\mathsf T}.
\end{equation}
The defining line has angle $\beta-\alpha y/2$ in its first block.
Since $\alpha T/2=\pi n$, the angular increments cancel over a period.
\begin{illustration}[6pt]
\includegraphics[width=\linewidth]{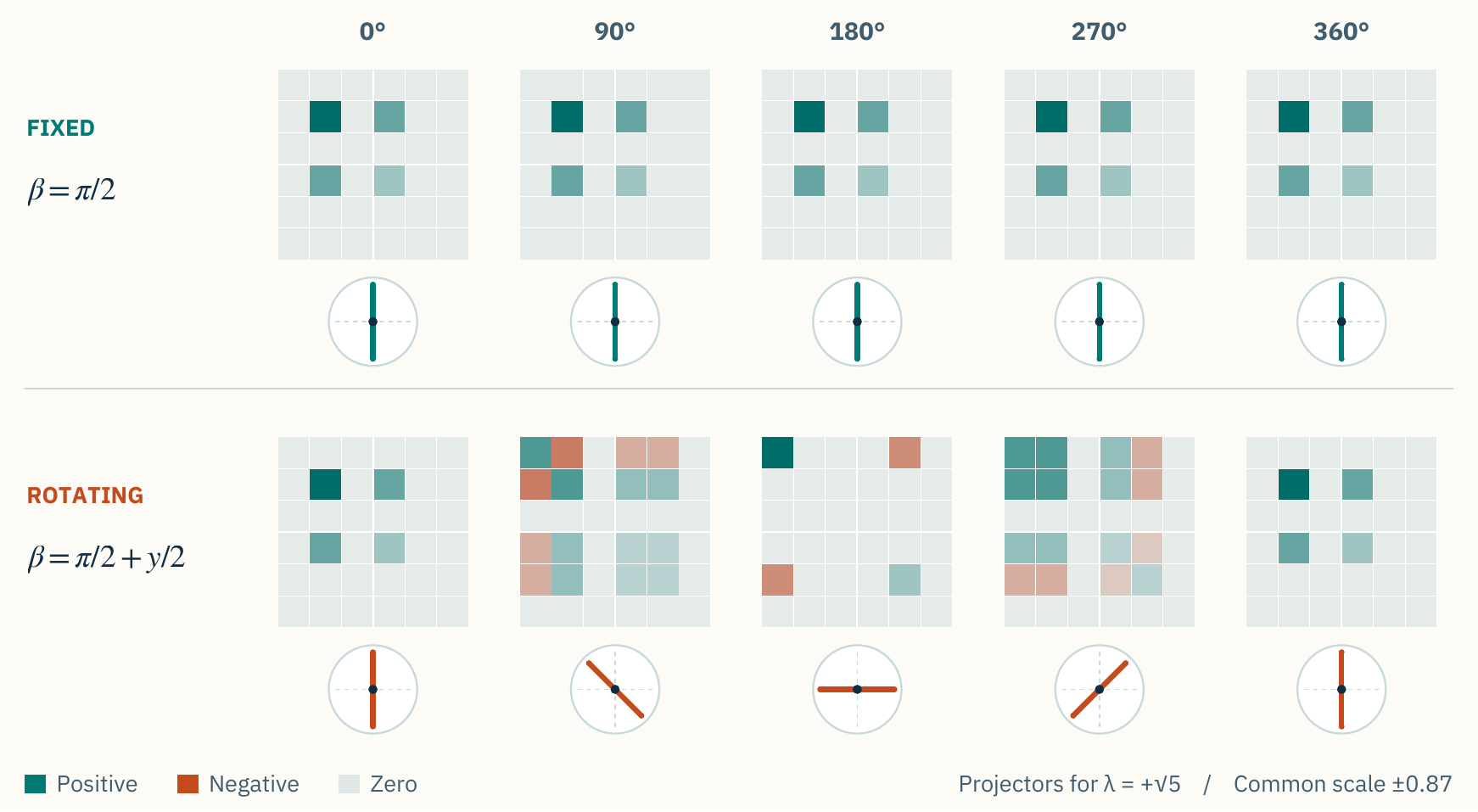}\par
\captionof{figure}{Moving projectors for $F=1$ and $F=e^\xi$ with $m=1$. The diameters represent $[P]$. Both arrays return at $2\pi$, although the lower line makes a half-turn.}\label{fig:movingreturn}
\end{illustration}
\begin{cor}\label{rotchar}
Within winding class $n$, $X$ minimizes $\E$ precisely when one
$\Pi_{\lambda,n}$ is constant. Equivalently, for all shifts,
\[
 \widehat\Pi_\lambda(x,y+\theta)=\mathcal D_{\alpha\theta/2}
 \widehat\Pi_\lambda(x,y)\mathcal D_{\alpha\theta/2}^{\mathsf T}.
\]
\end{cor}
\begin{proof}
The calculation of Theorem~\ref{E} with $\beta-\alpha y/2$ gives
\[
 \frac12\sum_j\nf{\partial_j\Pi_{\lambda,n}}^2
  =\beta_x^2+(\beta_y-\alpha/2)^2=\tfrac14|f-\alpha|^2.
\]
Use~\eqref{split} for the first equivalence. The shift condition means
that $\Pi_{\lambda,n}$ is independent of $y$. This is precisely the
equivariance of Corollary~\ref{eigrot} for the periodic datum
$F e^{-\alpha\xi}$, whose principal angle is $\beta-\alpha y/2$.
Hence $F e^{-\alpha\xi}$ is constant. The converse follows by substitution.
\end{proof}

\nextleaf
\subsection{Finite rotations and the sharp constants}
The eigenline also determines the discrepancy at every finite shift.
For rank-one orthogonal projectors $ee^{\mathsf T},gg^{\mathsf T}$
with unit representatives, half the squared Frobenius distance is
$1-\langle e,g\rangle^2$. The inner product of the moving representatives
at two points is the cosine of the difference of their angles $\beta$,
up to sign, since both blocks undergo the same change of angle.
Consequently
\begin{equation}\label{eigenfinite}
 \frac12\nf{\widehat\Pi_\lambda(x,y+\theta)-\widehat\Pi_\lambda(x,y)}^2
 =\sin^2\delta_\theta(x,y).
\end{equation}
\begin{illustration}[7pt]
\includegraphics[width=\linewidth]{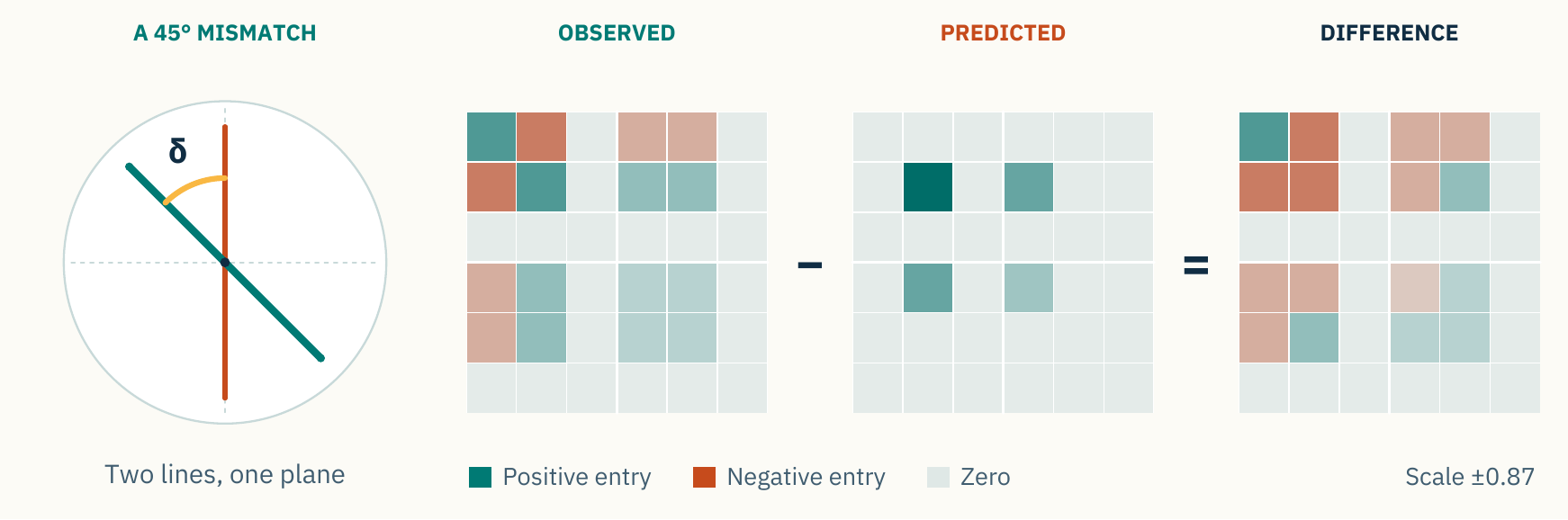}\par
\captionof{figure}{An angular difference of $\pi/4$ in moving coordinates. The sum of the squares of all entries of the difference matrix is $1$, giving $\sin^2\delta_\theta=1/2$.}\label{fig:projdiff}
\end{illustration}
Integrating~\eqref{eigenfinite} and applying Theorem~\ref{sharp} gives
\[
 \frac12\int_D\nf{\widehat\Pi_\lambda(x,y+\theta)-\widehat\Pi_\lambda(x,y)}^2\da
 \le 4m^2\sin^2\!\frac{\theta}{2m}\,(\E-4\pi ma).
\]
For $\theta\notin T\Z$ this is sharp, with equality precisely for
$F=Ce^{n\xi/m}$, $n=0,\pm1$. To obtain the fixed-winding version,
conjugate the second projector in the difference by
$\diag(R_{\alpha\theta/2},R_{\alpha\theta/2})$ in moving coordinates.
This subtracts $\alpha\theta/2$ from the angle difference, so the integral
on the left becomes $M_{\theta,n}$ in~\eqref{windingangle} and the sharp
upper bound is $C_*E_n$ by Theorem~\ref{fixed}.

\begin{illustration}
\includegraphics[width=\linewidth]{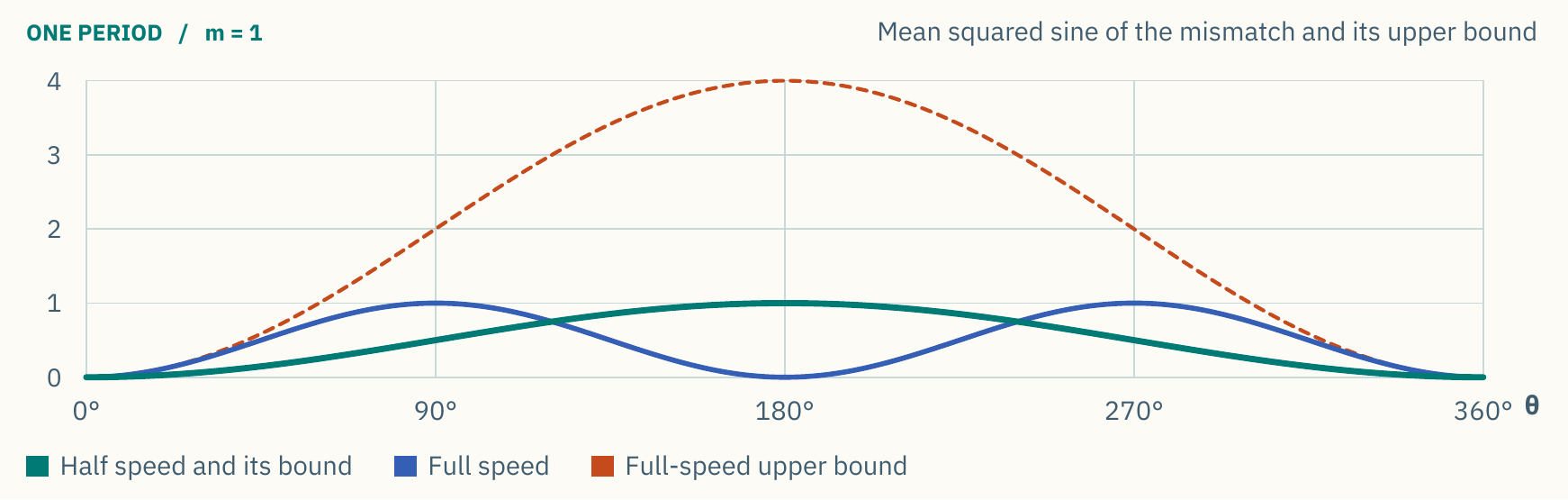}\par
\captionof{figure}{For $m=1$, divide the integral and its bound by $4\pi a$. For $F=e^\xi$ both equal $\sin^2(\theta/2)$. For $F=e^{2\xi}$ they are $\sin^2\theta$ and $4\sin^2(\theta/2)$ respectively.}\label{fig:projbound}
\end{illustration}

\nextleaf
\subsection{The connection from one column of the cofactor Jacobian}
A second consequence of the rank-one term in~\eqref{cofactor} is that
the signed derivatives of the principal angle can be obtained without
diagonalization. For real triples define
$\mathsf K(U,V_0)=(V_0,-U)$ and let $\mathbf e^{(6)}_2$ denote the
second standard vector of $\R^6$. In a regular chart put
\[
 b=(H_P-I_6)\mathbf e^{(6)}_2=\frac{SY}{P_2},
 \qquad J_6=-\mathsf K,\qquad h=N\cdot\ax.
\]
\begin{prop}[Single-column formulas]\label{columnformula}
With $b_j=\partial_j b$, the components of~\eqref{omega} satisfy
\begin{equation}\label{colident}
 \omega_j=\frac{\langle J_6 b,b_j\rangle}{|b|^2},\qquad
 B_P=\sum_{j=x,y}\frac{|b|^2|b_j|^2-\langle b,b_j\rangle^2}{|b|^4}.
\end{equation}
In particular the column determines both the density and the complex
quantity
\begin{equation}\label{signedcol}
 (\omega_y-h)+\ii\omega_x=\beta_y+\ii\beta_x=\frac{F'}{2F}.
\end{equation}
\end{prop}
\begin{proof}
Skew-symmetry of $J_6$ eliminates the derivative of the factor $1/P_2$.
Since $J_6SY=(Q,P)$, the first quotient is
$(Q\cdot P_j-P\cdot Q_j)/2=Q\cdot P_j$. Each Gram quotient equals
$|\partial_j(b/|b|)|^2$. Locally $b/|b|=\pm SY/\sqrt2$ with constant
sign, so their sum is $(B_P+B_Q)/2=B_P$. The two normalized blocks
also determine $N$ by their cross product multiplied by $-2$.
Formula~\eqref{signedcol} follows from~\eqref{omega} and holomorphy.
\end{proof}
\begin{illustration}
\includegraphics[width=\linewidth]{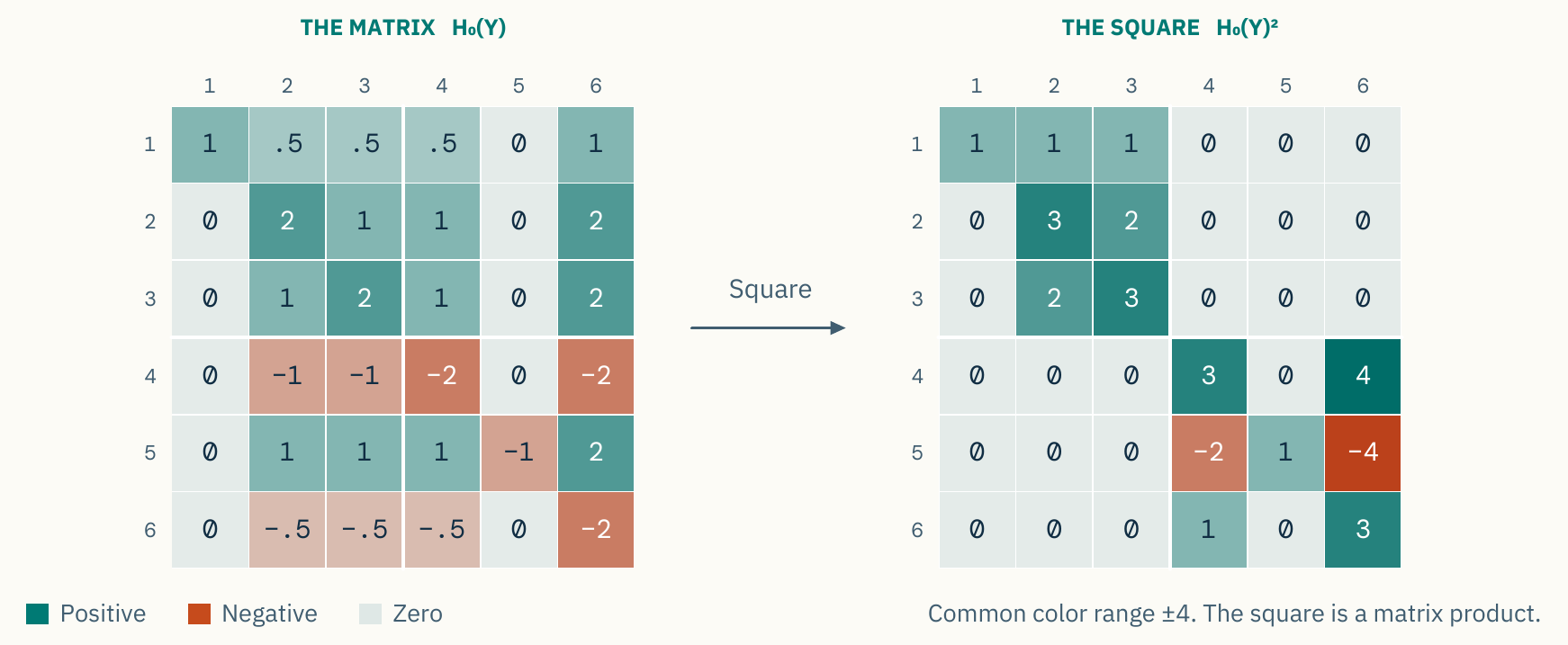}\par
\captionof{figure}{The matrix and its square at~\eqref{numericalpair}. Subtracting $\mathbf e^{(6)}_2$ from column two on the left gives $b$. On the right, $H_P^2$ acts by $5$ on the plane in Figure~\ref{fig:tangentlines}, and by $1$ on its invariant complement.}\label{fig:sqmatrix}
\end{illustration}
The connection coefficients agree across regular charts, giving
$\delta_w=\omega_x^2+(\omega_y-h)^2$ independently of the axes.

One may also use the matrix derivative directly. With
$K_0=(SY)(SY)^{\mathsf T}/2$, differentiation of~\eqref{cofactor} gives
\[
 (I_6-K_0)(\partial_j H_P)e_\lambda
  = S(\partial_j Y)\,\ell_Y e_\lambda,\qquad
 B_P=\tfrac38\sum_j\nf{(I_6-K_0)(\partial_j H_P)\Pi_\lambda}^2 .
\]
Indeed $SY\perp S(\partial_j Y)$, $|\ell_Y e_\lambda|^2=4(1-r_\lambda)^2/
(1+r_\lambda^2)=4/3$ and $\sum_j|\partial_jY|^2=2B_P$.

\nextleaf
\section{The projected acceleration-angle theorem}\label{sec:aa}
\subsection{Transport and reciprocal scaling}
Fix a base point $z=(x,y)$, a continuous local principal pair $Y=(P,Q)$
and a direction $j=x,y$ in the parameter plane. To isolate the rotation
of the eigenline, compare neighboring pairs in the Gauss frame before
changing their lengths. For small real $t$ put $z_t=z+t\mathbf e_j$ and
\begin{equation}\label{transportpair}
 O_j(t)=R(z)R(z_t)^{\mathsf T},\qquad
 (\bar P_j(t),\bar Q_j(t))=(O_j(t)P(z_t),O_j(t)Q(z_t)).
\end{equation}
By~\eqref{phase} this pair rotates through $\beta(z_t)-\beta(z)$ in the
fixed tangent plane, with initial velocity $\beta_j(Q,-P)$.
\begin{illustration}[6pt]
\includegraphics[width=\linewidth]{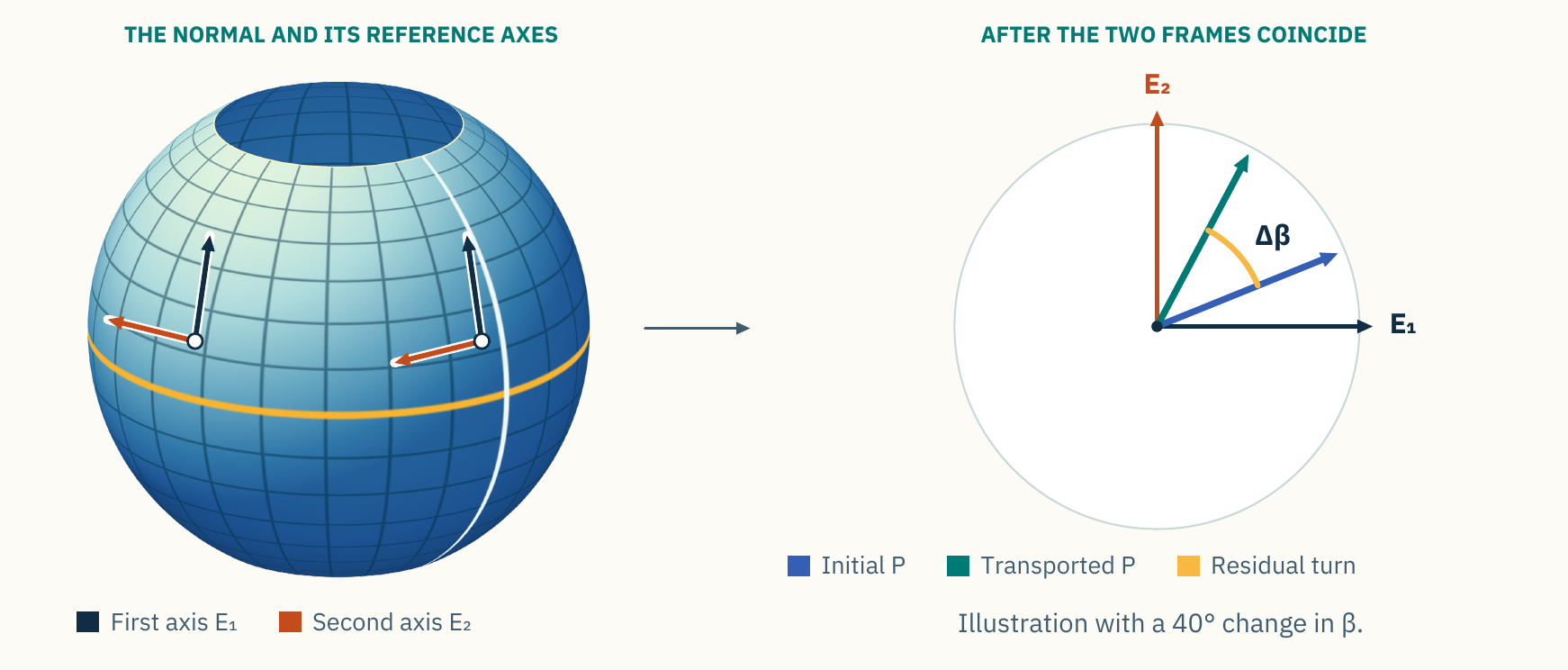}\par
\captionof{figure}{The axes $E_1=A$, $E_2=B$ and the normal determine the rotation $O_j(t)$. Once the frames coincide, the residual angle between the two positive principal tangents is $\Delta\beta$, illustrated here by $40^\circ$.}\label{fig:gaussmove}
\end{illustration}

We prescribe the path
\begin{equation}\label{realpath}
 Z_j(t)=\big(e^{5t}\bar P_j(t),\,e^{-5t}\bar Q_j(t)\big),\qquad Z_j(0)=Y .
\end{equation}
The rate $5$ is fixed by $H_0(Y)Y=5SY$. When the transported pair
is stationary to first order, $\dot Z_j(0)=H_0(Y)Y$.
\begin{illustration}[6pt]
\includegraphics[width=\linewidth]{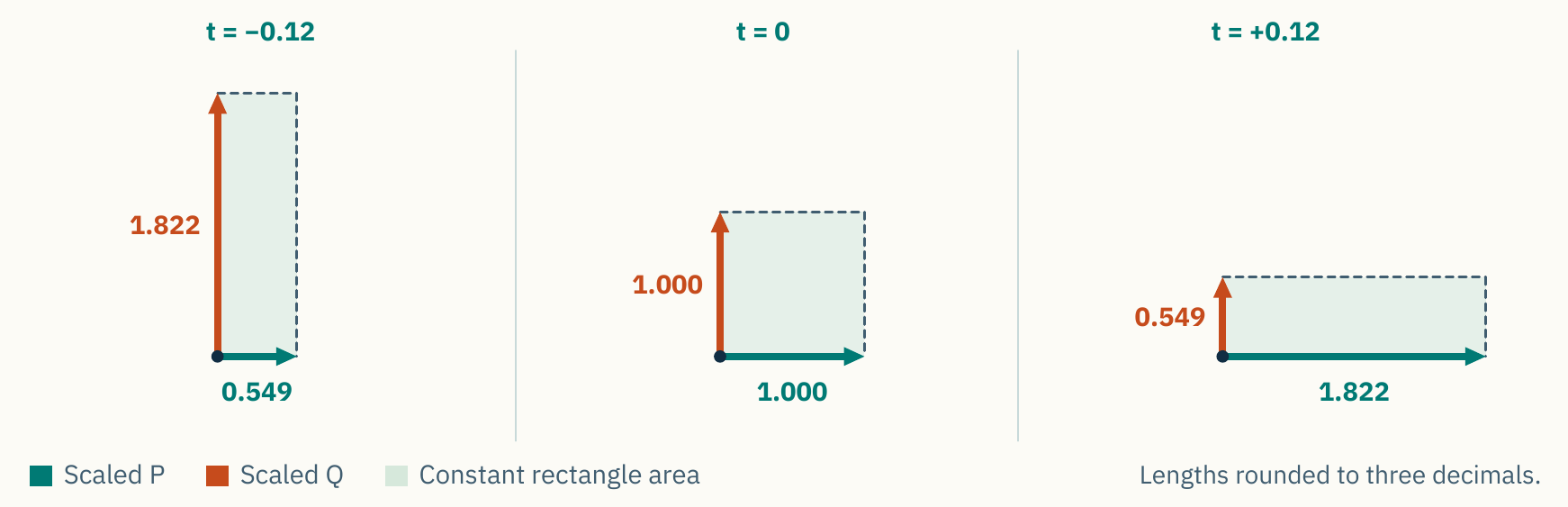}\par
\captionof{figure}{Reciprocal changes in~\eqref{realpath} preserve the product of lengths under every rotation.}\label{fig:rectangles}
\end{illustration}

\nextleaf
\subsection{The input path and the solution of the evolution equation}
Denote the real matrix along~\eqref{realpath} by $H_j(t)=H_0(Z_j(t))$.
Continuity keeps the chart regular for sufficiently small $t$. Let $w_j$
be the unique local solution of
\begin{equation}\label{realivp}
 \dot w_j(t)=H_j(t)w_j(t),\qquad w_j(0)=Y .
\end{equation}
Here $t$ is a real parameter for a separate initial value problem at
each $z$. The holomorphic coordinate in Definition~\ref{lift} plays
no role in~\eqref{realivp}. We distinguish the six-vectors
\[
 \mathbf U=S\mathsf K Y=(Q,P),\qquad
 \mathbf V=SY=(P,-Q),\qquad
 D_j=\dot Z_j(0)=5\mathbf V+\beta_j\mathsf K Y .
\]
In particular $\dot w_j(0)=5\mathbf V$, even when $\beta_j\ne0$.
Differentiating~\eqref{realivp} gives the two acceleration components
\begin{equation}\label{twoaccels}
 \ddot w_j(0)=\mathbf A_j+\mathbf B,\qquad
 \mathbf A_j=\dot H_j(0)Y,\qquad
 \mathbf B=H_P^2Y=5Y .
\end{equation}
Bold symbols distinguish the six-dimensional components from the
three-dimensional axes $A,B$. The last identity follows from
$\ell_Y Y=4$, $\ell_Y SY=0$, hence $H_P SY=Y$.

\begin{illustration}
\includegraphics[width=\linewidth]{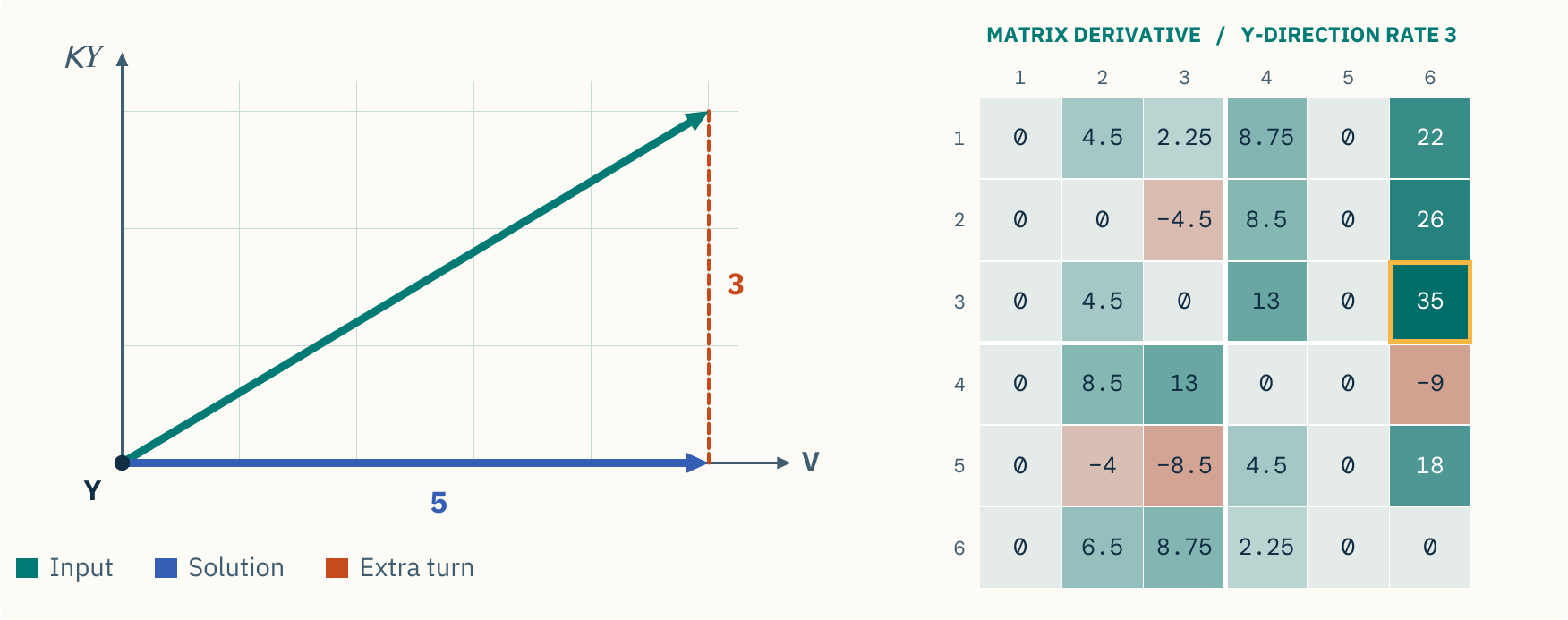}\par
\legendrow{\legdot{lineteal}{Positive entry}\quad\legdot{darkred}{Negative entry}\quad\legdot{nullcell}{Zero}\qquad
\legdot{linegold}{Entry $(3,6)$}\quad Range $[-35,35]$}
\captionof{figure}{At~\eqref{numericalpair} with $\beta_y=3$, the left panel compares $D_y$ and $\dot w_y(0)$ at the common base point. The right panel gives $\dot H_y(0)$. Its highlighted entry contributes $35/3$ to $(\mathbf A_y)_3$.}\label{fig:velocitymatrix}
\end{illustration}

For any regular $Z$ and increment $D_0$, the product rule applied to
$H_0(Z)Z=5SZ$ gives
\begin{equation}\label{derivmaster}
 (DH_0(Z)[D_0])Z=5SD_0-H_0(Z)D_0=4SD_0-(\ell_ZD_0)SZ .
\end{equation}
Had we simply used $Z_j(t)=Y(z_t)$, the right side would be perpendicular
to $\mathbf B$, since $P\cdot P_j=Q\cdot Q_j=0$ and $|P|=|Q|$.
The resulting angle would be $\pi/2$ wherever defined.

In fact the direct derivative $C_j=(\partial_jH_P)Y$ still recovers
the signed connection. Taking the inner product in~\eqref{derivmaster}
with $S\mathsf K\mathbf B$ eliminates the $\ell_Y$ term and yields
\[
 \langle S\mathsf K\mathbf B,C_j\rangle
 =20\langle\mathsf K Y,\partial_jY\rangle=40\omega_j.
\]
Transport and scaling serve a different purpose, namely to represent the
residual turn by the angle between the acceleration components themselves.

\nextleaf
\subsection{The orthogonal decomposition and the two angles}
Put
\begin{equation}\label{chartk}
 k=\ell_Y\mathsf K Y
 =\frac{Q_2}{P_2}+\frac{Q_3}{P_3}-\frac{P_1}{Q_1}-\frac{P_3}{Q_3}.
\end{equation}
The scalar $k$ depends on the choice of Cartesian axes. Since
$\ell_Y\mathbf V=0$ and $S\mathbf V=Y$, substitution of $D_j$ into
\eqref{derivmaster} gives
\begin{equation}\label{orthodec}
 \mathbf A_j=20Y+4\beta_j\mathbf U-k\beta_j\mathbf V .
\end{equation}
The vectors $Y,\mathbf U,\mathbf V$ are pairwise orthogonal and have
length $\sqrt2$, by orthonormality of $P,Q$.

\begin{illustration}[6pt]
\includegraphics[width=\linewidth]{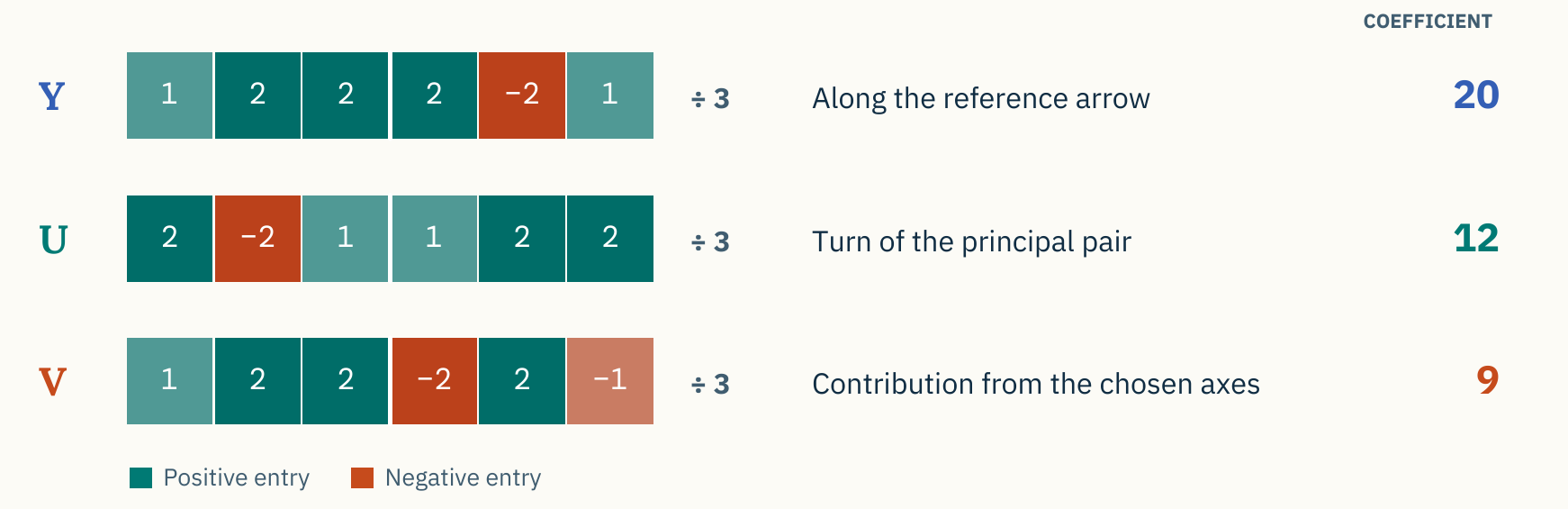}\par
\captionof{figure}{For the pair~\eqref{numericalpair}, $k=-3$. With $\beta_y=3$ the three coefficients in~\eqref{orthodec} are $20,12,9$. Multiplication of the matrix in Figure~\ref{fig:velocitymatrix} by $Y$ gives the same vector $(53,34,70,34,2,35)^{\mathsf T}/3$.}\label{fig:triples}
\end{illustration}

\begin{defn}[Acceleration angle and projected acceleration angle]\label{anglesdef}
For nonzero real vectors put $\angle(a,b)=\arccos(\langle a,b\rangle/(|a||b|))$.
For the prescribed tests~\eqref{realpath}--\eqref{realivp}, set
\[
 \mathcal P=I_6-\frac{(S\mathbf B)(S\mathbf B)^{\mathsf T}}{|\mathbf B|^2}=I_6-K_0.
\]
We call $\theta_j^{\rm raw}=\angle(\mathbf A_j,\mathbf B)$ the
\emph{acceleration angle} and
$\widetilde\theta_j=\angle(\mathcal P\mathbf A_j,\mathbf B)$ the
\emph{projected acceleration angle} in direction $j$.
\end{defn}

\begin{illustration}[6pt]
\includegraphics[width=\linewidth]{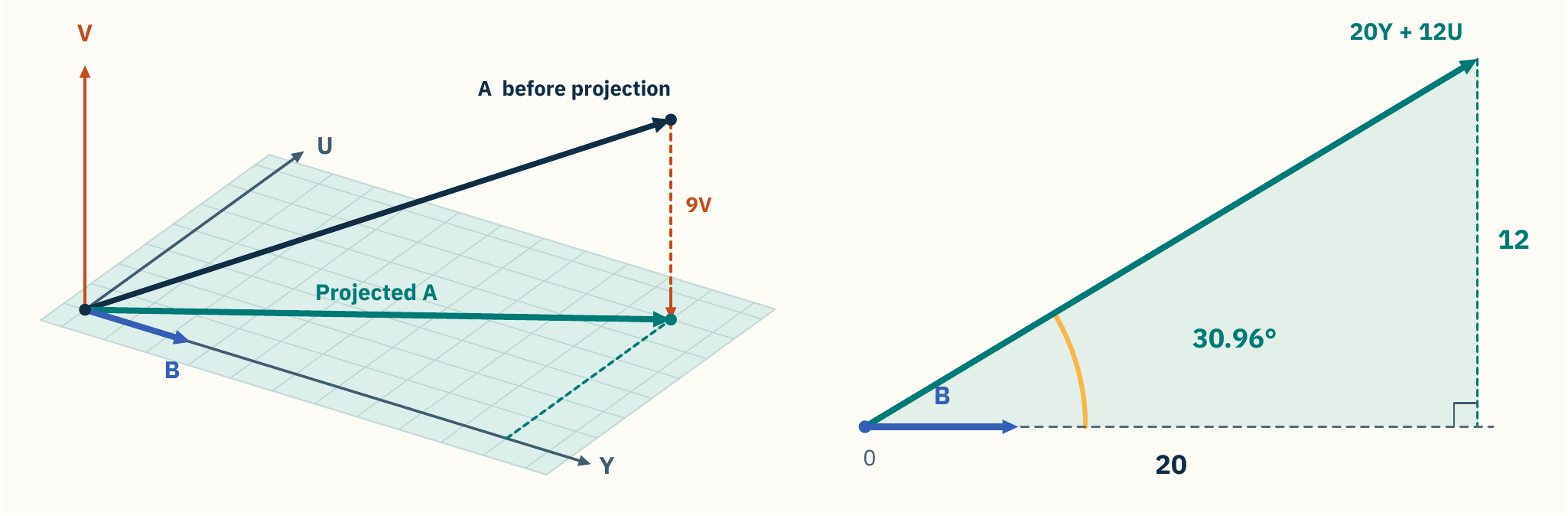}\par
\legendrow{\legline{navy}{$\mathbf A_y$}\quad\legline{lineteal}{$\mathcal P\mathbf A_y$}\quad
\legline{midblue}{$\mathbf B$}\quad\legdash{darkred}{Removed component $9\mathbf V$}}
\captionof{figure}{Orthogonal projection onto $(S\mathbf B)^\perp$ and a view in the plane of $Y,\mathbf U$. The base is $4\mathbf B=20Y$, so the projected angle has tangent $12/20$. Lengths are given in units of $|Y|$.}\label{fig:drop}
\end{illustration}

\nextleaf
\subsection{The pointwise formula and the sharp minimum}
\begin{mainthm}[Projected acceleration angles]\label{F}
Both angles in Definition~\ref{anglesdef} lie in $[0,\pi/2)$. In each
regular Cartesian frame,
\begin{equation}\label{aaangles}
 \tan^2\theta_j^{\rm raw}
 =\left(1+\frac{k^2}{16}\right)\frac{\beta_j^2}{25},\qquad
 \tan^2\widetilde\theta_j=\frac{\beta_j^2}{25}.
\end{equation}
The projected angles are independent of the regular axes and descend
to the quotient cylinder. For either simple eigenvalue,
\begin{equation}\label{tangentenergy}
 25\sum_{j=x,y}\tan^2\widetilde\theta_j
 =\frac12\sum_{j=x,y}\nf{\partial_j\widehat\Pi_\lambda}^2
 =\frac{\nm{\A w}^2}{\nm w^2}=\frac14\left|\frac{F'}{F}\right|^2 ,
\end{equation}
where $w$ is the prescribed field~\eqref{trial}. Consequently
\begin{equation}\label{angleintegral}
 \boxed{\displaystyle \E(X)-4\pi ma=
 25\int_D\big(\tan^2\widetilde\theta_x+
               \tan^2\widetilde\theta_y\big)\da\ \geq\ 0 .}
\end{equation}
Equality holds precisely for the associates~\eqref{family}. Joint
vanishing of the two projected angles on any set with an accumulation
point in the strip already characterizes this equality class.
\end{mainthm}
\begin{proof}
Since $S\mathbf B=5\mathbf V$, the projection fixes $\mathbf B$ and
sends~\eqref{orthodec} to $20Y+4\beta_j\mathbf U$. Both vectors being
compared with $\mathbf B$ have component $20Y$ along it. Their squared
transverse lengths, divided by $|Y|^2$, are $(16+k^2)\beta_j^2$ and
$16\beta_j^2$. Division by $20^2$ gives~\eqref{aaangles}. The second
formula is unchanged by a simultaneous sign reversal or a change of
regular axes. Since $\dd\beta$ is periodic, it defines the angles
globally. Equations~\eqref{bothenergies} and~\eqref{densitydual} yield
\eqref{tangentenergy}, and~\eqref{split} gives~\eqref{angleintegral}.
Continuity turns zero integral into pointwise vanishing. The identity
theorem applied to $F'/F$ proves the final assertion, and conversely
constant $F$ makes both angles zero.
\end{proof}
\begin{illustration}[6pt]
\includegraphics[width=\linewidth]{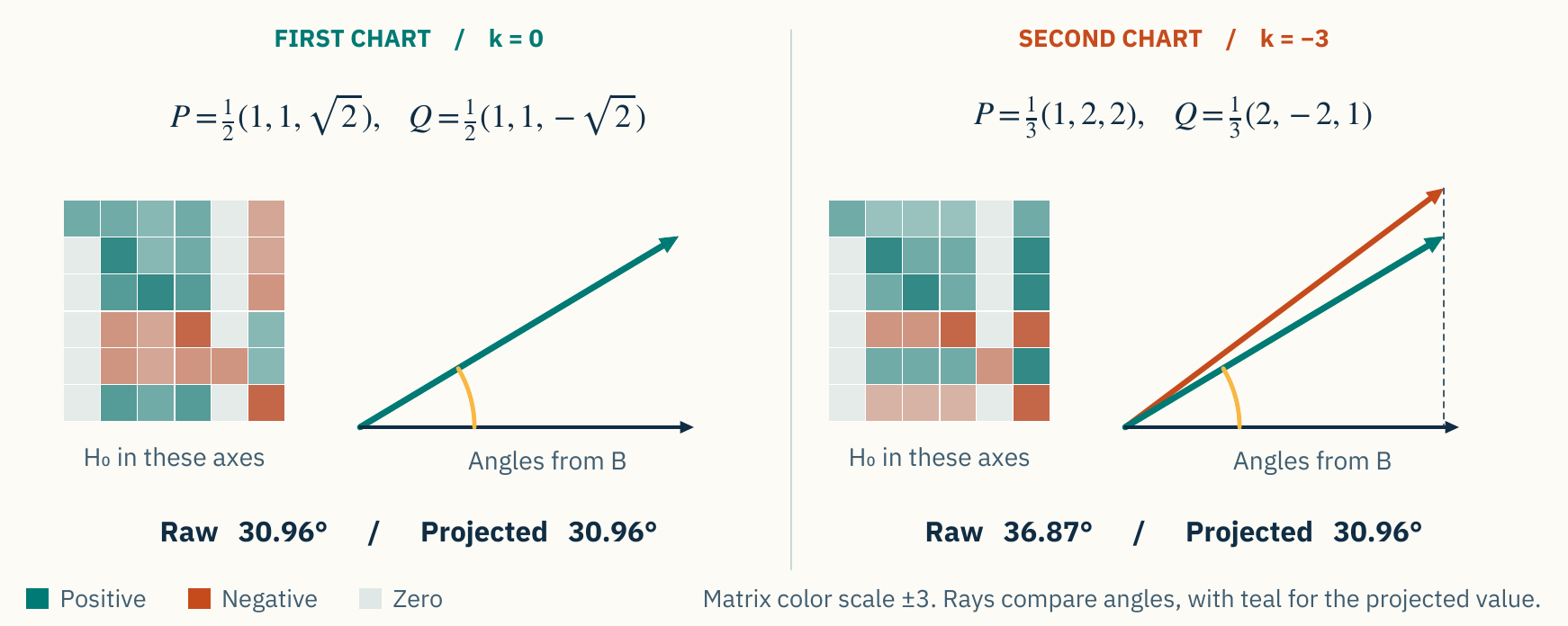}\par
\captionof{figure}{For $F=e^{6\xi}$, $\beta_y=3$. The unprojected angle (orange when distinct) changes from $30.96^\circ$ to $36.87^\circ$ when the axes change. The projected angle is $\arctan(3/5)$ in both frames.}\label{fig:chartangle}
\end{illustration}
At each point the projected angle is the minimum of the unprojected
angle over regular Cartesian frames. Indeed~\eqref{aaangles} gives the
bound, and a constant rotation taking the pair to the first pair of
Figure~\ref{fig:chartangle} makes $k=0$ for both directions simultaneously.

\nextleaf
\subsection{Signed rotation rates and the prescribed winding class}
While an ordinary angle determines the magnitude of the transverse
component, its sign can also be retained. For the orientation
$Q=N\times P$, define
\begin{equation}\label{signedangles}
 t_j=\frac{\langle\mathcal P\mathbf A_j,S\mathsf K\mathbf B\rangle}
               {\langle\mathcal P\mathbf A_j,\mathbf B\rangle}
      =\frac{\beta_j}{5},\qquad |t_j|=\tan\widetilde\theta_j .
\end{equation}
Indeed, $S\mathsf K\mathbf B=5\mathbf U$, and the numerator and
denominator are respectively $40\beta_j$ and $200$. Combining the
two real measurements with~\eqref{signedcol} yields
\begin{equation}\label{complexrecovery}
 \boxed{\quad 5(t_y+\ii t_x)=(\omega_y-h)+\ii\omega_x
       =\frac{F'}{2F},\qquad \A w=5\ii(t_y+\ii t_x)w .\quad}
\end{equation}
Thus the signed components recover the complex coefficient of the
infinitesimal generator on~\eqref{trial}, even though the two real
initial value problems use only the principal frame and its transport.

\begin{illustration}
\includegraphics[width=\linewidth]{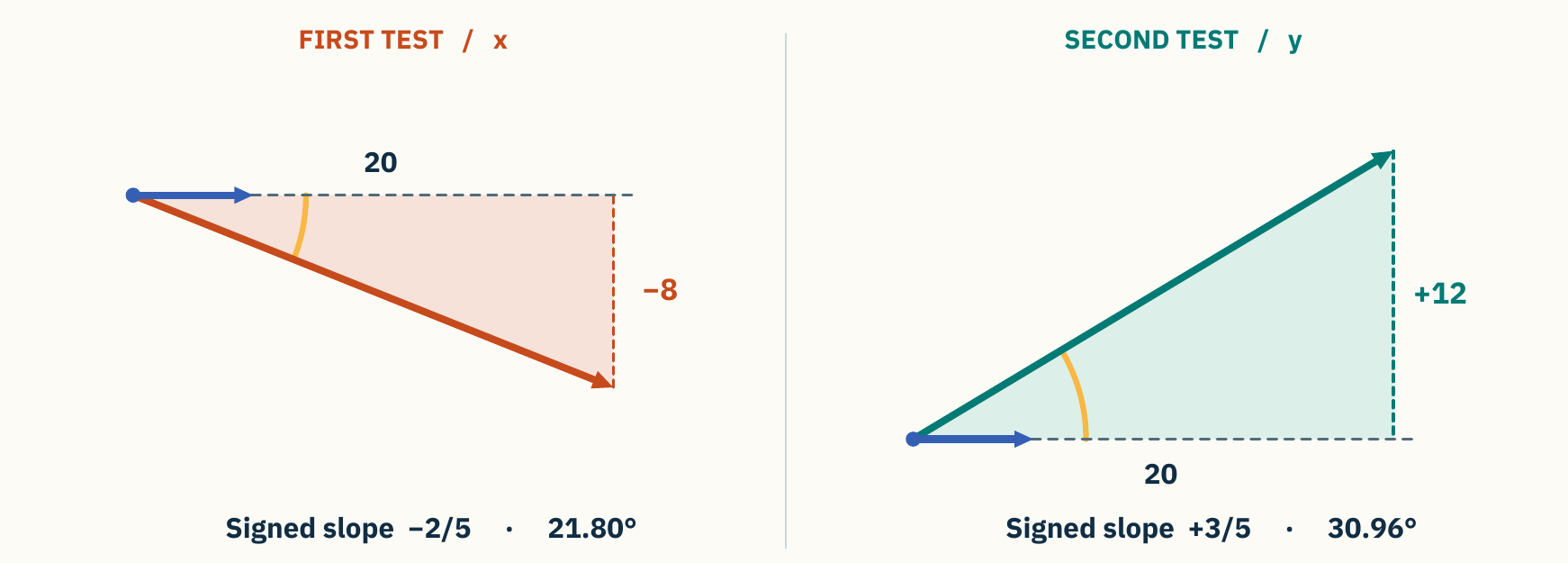}\par
\legendrow{\legline{darkred}{Negative slope}\qquad\legline{lineteal}{Positive slope}\qquad\legline{midblue}{Direction of $\mathbf B$}}
\captionof{figure}{At $\xi=\ii\pi$ for $F=\exp(6\xi+4\ii\sinh\xi)$ one has $F'/(2F)=3-2\ii$. The two slopes recover the signs of both derivatives. The squared contributions to the excess density are $4$ and $9$.}\label{fig:slopes}
\end{illustration}

\begin{cor}[Signed slopes at fixed winding]\label{fixedangles}
For each $x$, $5\int_0^T t_y(x,y)\,\dd y=\pi n$, and
\begin{equation}\label{signedfixed}
 \E-4\pi ma-\frac{\pi a n^2}{m}
 =25\int_D\left[t_x^2+\left(t_y-\frac{n}{10m}\right)^2\right]\da .
\end{equation}
The right side vanishes precisely for $F=Ce^{n\xi/m}$ with $C\ne0$.
\end{cor}
\begin{proof}
The first identity is the period increment of $\beta$.
Substituting~\eqref{complexrecovery} into the fixed-winding
decomposition~\eqref{split} proves the assertion, including equality.
\end{proof}
\begin{rem}[Normalization of the coefficient]
If $5$ in the two exponents of~\eqref{realpath} is replaced by $b>0$,
then $\mathbf A_j$ has longitudinal component $4bY$, while its two
transverse components are unchanged by~\eqref{derivmaster}.
The projected tangent becomes $|\beta_j|/b$, and the coefficient in
\eqref{angleintegral} becomes $b^2$. The choice $b=5$ is uniquely
specified by agreement of the two initial velocities when $\beta_j=0$.
\end{rem}

\nextleaf
\subsection{Angular equivariance, local zeros and integration on a sector}
Equations~\eqref{eigcommutator} and~\eqref{aaangles} identify the part
of the angular energy measured by the infinitesimal axial action,
\begin{equation}\label{rotationangle}
 25\tan^2\widetilde\theta_y
 =\tfrac12\nf{\partial_y\Pi_\lambda-[J_\oplus,\Pi_\lambda]}^2 .
\end{equation}
By Corollary~\ref{eigrot}, vanishing of this one angle \emph{throughout
the strip} suffices to characterize the associates. Both angles enter
the energy formula for general competitors.

The nonnegative density in~\eqref{tangentenergy} vanishes at a point
exactly when the transported projector has zero differential there.
This pointwise statement is weaker than constancy on a neighborhood.
For instance, on the band $a=m=1$, take
\[
 F=\exp(0.8\sinh\xi),\qquad
 \beta_x=0.4\sinh x\sin y,\qquad \beta_y=0.4\cosh x\cos y .
\]
The two projected angles vanish together at $(0,\pi/2)$ and
$(0,3\pi/2)$, whereas the excess is strictly positive,
\[
 \E-4\pi=0.16\int_D(\sinh^2x+\cos^2y)\da
         =0.16\pi\sinh 2.
\]

\begin{illustration}
\includegraphics[width=\linewidth]{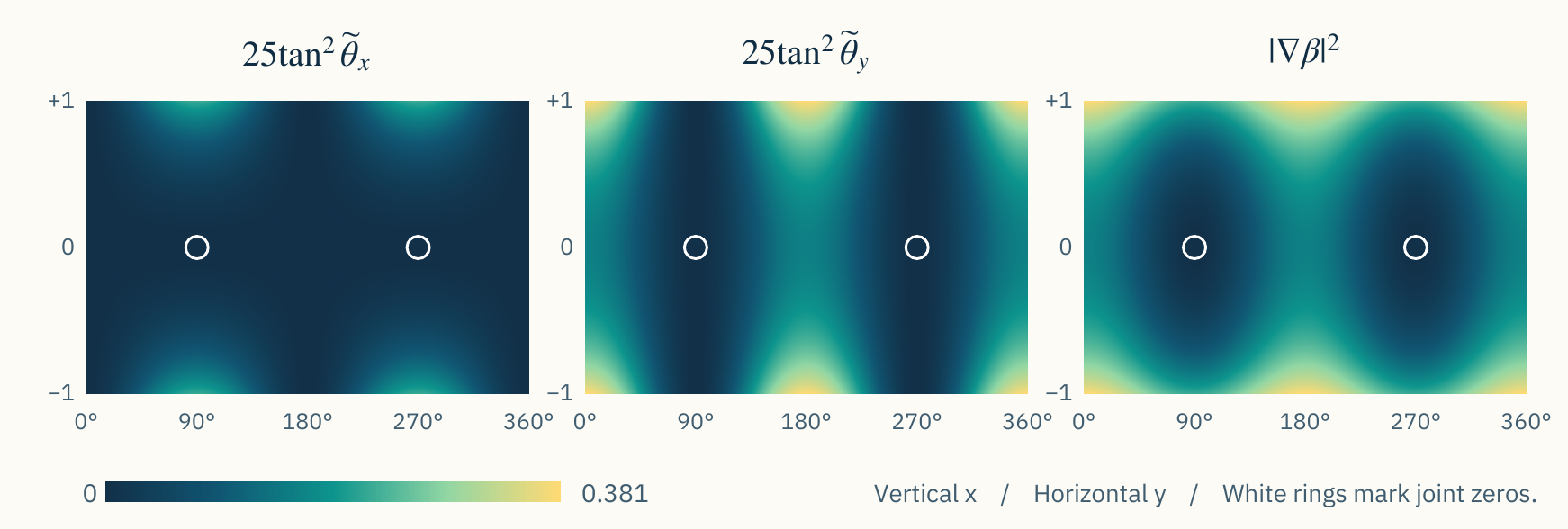}\par
\captionof{figure}{The two angular contributions and their sum share a color scale extending from zero to $0.16\cosh^2 1$. Rings mark the isolated joint zeros.}\label{fig:angularmap}
\end{illustration}

The distinction between the integral and differential principles persists
in the real representation. Substituting~\eqref{signedangles} into
\eqref{density} and using~\eqref{angleintegral} gives the local identity
\begin{equation}\label{aatrue}
 B_P-1=25\big(\tan^2\widetilde\theta_x+\tan^2\widetilde\theta_y\big)
           +10h\,t_y .
\end{equation}
The last term integrates to zero on $D$ by Corollary~\ref{fixedangles}
and oddness of $h$. On the sector of Section~\ref{sec:sector}, however,
\begin{equation}\label{anglesector}
 \E_{c,L}-2aL=
 25\int_{D_{c,L}}\big(\tan^2\widetilde\theta_x+
               \tan^2\widetilde\theta_y\big)\da+\mathcal B_{c,L}.
\end{equation}
Indeed $10h\,t_y=h v_y$, whose integral is exactly the trace term
in~\eqref{sectorbalance}. For the perturbations~\eqref{sectorvar}
this term is negative and linear in the positive parameter, whereas
the squared tangents contribute only at second order. This explains
why the angles characterize equality locally while the uncorrected
sector minimum requires the maximization in Theorem~\ref{D}.

\nextleaf
\subsection{Equality and the two acceleration components}
\begin{cor}[Alignment in the real evolution]\label{realaligned}
For an admissible immersion, the following conditions are equivalent.
\begin{enumerate}
\setlength{\itemsep}{1pt}
\item The immersion attains $\E=4\pi ma$.
\item In the Gauss frame either one of the two eigenline projectors
is constant.
\item Both projected acceleration angles vanish identically.
\item In each real test the solution $w_j$ coincides with the input
$Z_j$ near $t=0$ at every base point. In particular
\begin{equation}\label{alignedpair}
 \dot H_j(0)Y=20Y,\qquad H_j(0)^2Y=5Y,\qquad \ddot w_j(0)=25Y .
\end{equation}
\end{enumerate}
\end{cor}
\begin{proof}
Theorems~\ref{E} and~\ref{F} give the first three equivalences. When
$\beta$ is constant modulo $\pi$, continuity of the local representatives
gives $Z_j(t)=e^{5tS}Y$. Since $H_0(Z)Z=5SZ$, this path solves
\eqref{realivp}. Uniqueness gives $w_j=Z_j$, and~\eqref{orthodec} gives
\eqref{alignedpair}. Conversely, equality of the two paths implies
$D_j=5\mathbf V$. The nonzero vector $\mathsf K Y$ then forces
$\beta_j=0$ in both directions.
\end{proof}

\begin{illustration}[6pt]
\includegraphics[width=\linewidth]{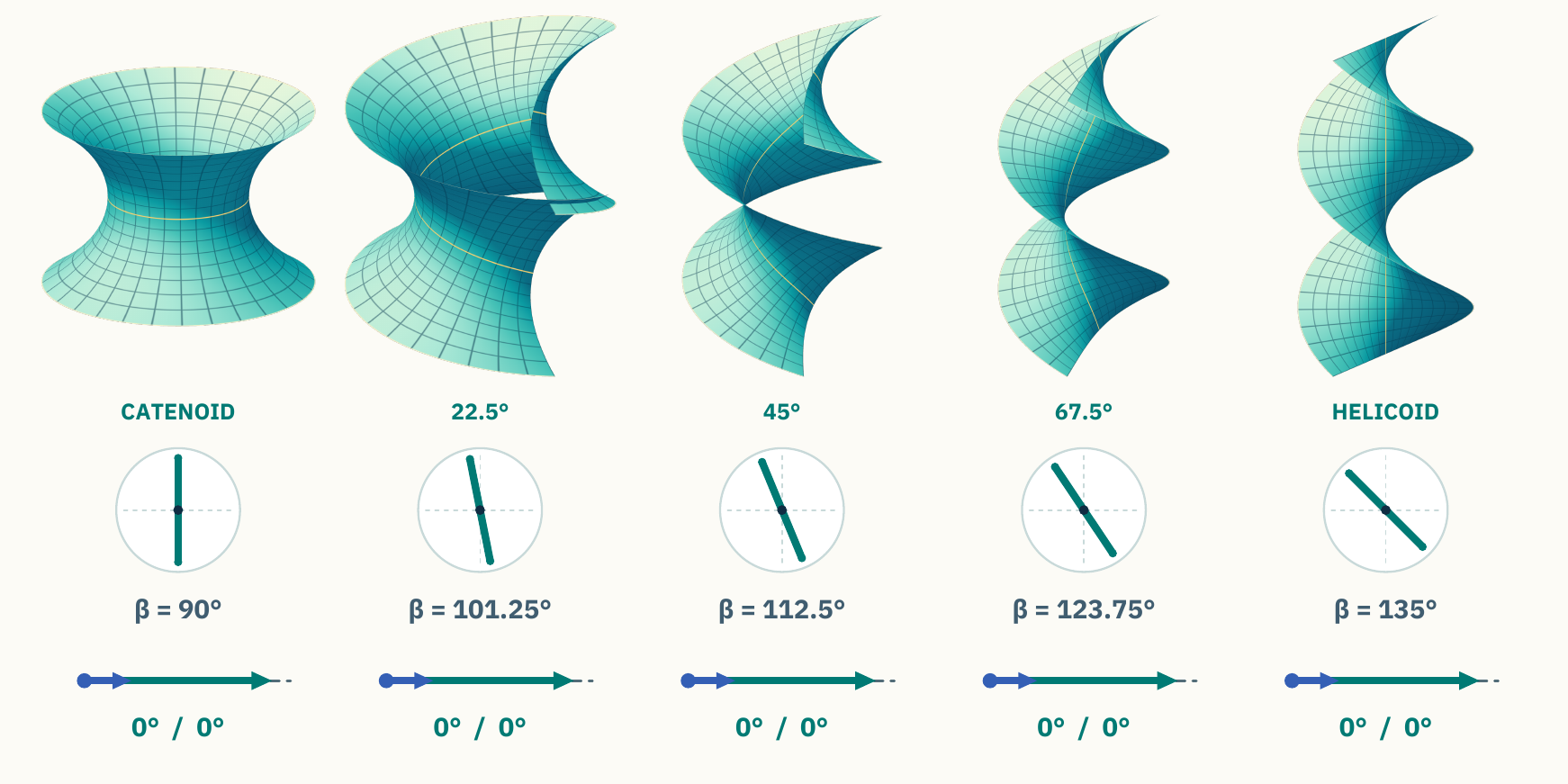}\par
\legendrow{\legline{lineteal}{Principal line in the Gauss frame}\qquad
\legline{midblue}{Reference direction}\quad\legline{darkteal}{Projected direction}}
\captionof{figure}{For five phases of $C$ in~\eqref{family}, the diameters give the constant values of $\beta$ modulo $\pi$. Below, the projected directions coincide with the reference direction for both tests. The last row gives $(\widetilde\theta_x,\widetilde\theta_y)$. Surface patches are rescaled separately.}\label{fig:twocriteria}
\end{illustration}

The real tests recover the eigenvalues $20$ and $5$, hence the
acceleration multiplier $25$ of the $\gamma=5$ branch in Proposition~\ref{strict}. The same immersion also admits the
$\gamma=1$ branch, and Example~\ref{orthogonal} exhibits holomorphic
lifts with nonparallel acceleration components. The real criterion
concerns the paths~\eqref{realpath}, while Theorem~\ref{B} concerns
the \emph{existence} of a strictly aligned holomorphic lift.

\nextleaf
\section*{Acknowledgements}
\addcontentsline{toc}{section}{Acknowledgements}
The author's original six-dimensional cofactor operator $H_0$ served
as a discovery tool for the characterization of minimal surfaces and
the investigation of their geometry. In particular, the simultaneous
eigenvector relations for $H_t$ and $H^2$ motivated the search for
a variational characterization of the entire catenoid--helicoid
associate family. The existence of holomorphic lifts of these same
immersions without strict alignment led to the classification of the
rotational weights of the matrix field. Evaluating $H_0$ on the principal
frame then suggested studying the motion of its simple eigenlines
and the projected angles between the two acceleration components.

The author acknowledges assistance from OpenAI's ChatGPT in developing
and checking the arguments, consulting the literature, drafting the text
and preparing the illustrations.
The surfaces are parametrized renderings of the displayed data, and
the matrices, phases and plots were computed from the formulas in
the text. Symbolic and numerical checks supplemented the proofs.

\phantomsection

\end{document}